\documentclass[11pt,a4paper]{amsart}

\usepackage[utf8]{inputenc}
\usepackage[T1]{fontenc}
\usepackage{amsmath,amssymb,amsthm}
\usepackage{geometry}
\usepackage[numbers,sort&compress]{natbib}
\usepackage{enumitem}
\usepackage{booktabs}
\usepackage{graphicx}

\usepackage{setspace}

\usepackage{color}
\usepackage{comment}

\usepackage[hidelinks]{hyperref}
\definecolor{blue}{rgb}{0,0,0}

\newtheorem{theorem}{Theorem}[section]
\newtheorem{corollary}[theorem]{Corollary}
\newtheorem{lemma}[theorem]{Lemma}

\newtheorem{proposition}[theorem]{Proposition}
\newtheorem{definition}[theorem]{Definition}
\newtheorem{notation}[theorem]{Notation}
\newtheorem{remark}[theorem]{Remark}

\newcommand{\R}{\mathbb R}

\DeclareMathOperator{\Ai}{Ai}

\numberwithin{equation}{section}

\title[Asymptotic Behaviour of the Time-Discrete Airy Kernel]{Sharp $L^p$ Asymptotics, Critical Phase Transition, and Large-Time Profiles for the Time-Discrete Airy Kernel}
\author{Edgardo Alvarez \and Fernando A. Gallego \and Marina Murillo-Arcila}
\thanks{Corresponding author: \texttt{marina.murillo@gm.uca.es}}
\date{}


\begin{document}

	\begin{abstract}
		{\color{blue}The backward Euler time discretization of the Airy equation $u_t+u_{xxx}=0$ on the real line is a contraction in $L^2(\R)$; after $n$ steps of size $h$ its solution operator is the convolution with the kernel $K_{n,h}$ whose Fourier multiplier is $(1-ih\xi^3)^{-n}$. Unlike the fundamental solution $K_t$ of the Airy equation, which belongs to $L^p(\R)$ only for $p>4$, the kernel $K_{n,h}$ belongs to $L^p(\R)$ for every $1\le p\le\infty$. We compute the exact asymptotics of $\|K_{n,h}\|_p$ as $n\to\infty$, with explicit constants, and show that the behavior changes at $p=4$. For $p>4$, $\|K_{n,h}\|_p\sim\|K_t\|_p$ with $t=nh$. For $p=4$ there is a logarithmic correction, $\|K_{n,h}\|_4^4=\frac{\log n}{24\pi^2hn}+O\big(\frac1{hn}\big)$. For $1\le p<4$, $\|K_{n,h}\|_p\sim c_p\,(nh)^{-\frac13(1-\frac1p)}\,n^{\frac{4-p}{12p}}$; in particular $\|K_{n,h}\|_1=c_1n^{1/4}+O(1)$ with $c_1\approx0.894$ independent of $h$, so the scheme is not power bounded in $L^1(\R)$. At a fixed time $t=nh$, $K_{n,t/n}\to K_t$ in $L^p(\R)$ for $p>4$ at the exact rate $n^{-\frac{p-4}{12p}}$, while $\|K_{n,t/n}\|_p\to\infty$ for $p\le4$. The proofs use a representation of $K_{n,h}$ as an average of the kernels $K_t$ against a Gamma density, an expansion with integrable remainder in the oscillatory region, and Carlson--Beurling inequalities. As consequences we obtain $L^q$--$L^p$ decay estimates for the homogeneous and forced problems and the large-time profile of the solutions in every $L^p(\R)$, $1\le p\le\infty$.}
	\end{abstract}
	
	\maketitle
	
	
	\section{Introduction}
	
	The Airy equation
	\begin{equation}\label{airy}
		\begin{cases}
			u_t+u_{xxx}=0, & t>0,\ x\in\R,\\
			u(0,x)=u_0(x), & x\in\R,
		\end{cases}
	\end{equation}
	is the linear part of the Korteweg--de Vries (KdV) equation and governs, at leading order, the propagation of small-amplitude long waves; see \cite{Whitham1974,DrazinJohnson1989} and the monographs \cite{Tao2006,LinaresPonce2015}. Its unitary group is one of the basic examples in the theory of dispersive estimates, oscillatory integrals, local smoothing and low-regularity well-posedness \cite{Kato1983,KenigPonceVega1991,KenigPonceVega1993,KenigPonceVega1996,Bourgain1993}. 	With the Fourier convention fixed in Section~\ref{sec:prelim}, the solution of \eqref{airy} reads
	$$
	\widehat u(t,\xi)=e^{it\xi^3}\widehat u_0(\xi),
	\qquad u(t,\cdot)=K_t*u_0,
	$$
	where $K_t=\mathcal F^{-1}(e^{it\xi^3})$ is the continuous Airy kernel:
	$$
	K_t(x)=\frac1{(3t)^{1/3}}\Ai\left(\frac{x}{(3t)^{1/3}}\right),\qquad t>0.
	$$
	The self-similar scaling $K_t(x)=t^{-1/3}K_1(t^{-1/3}x)$ reflects the dispersive decay $$\|K_t\|_\infty = 3^{-1/3}\|\Ai\|_\infty t^{-1/3},$$ while the classical asymptotics of the Airy function $\Ai(z)$ (super-exponential decay as $z\to+\infty$ and oscillatory algebraic decay of order $|z|^{-1/4}$ as $z\to-\infty$; see \cite[\S9.7]{DLMF}) imply that $K_t\in L^p(\R)$ if and only if $4<p\le\infty$. In particular, $K_t\notin L^1(\R)$, so the continuous propagator is not given by convolution with a finite measure.
	
		In this paper we study the forced backward-Euler time discretization of the Airy equation:
	\begin{equation}\label{eqdis}
		\begin{cases}
			d_hu(nh,x)=-\partial_x^3u(nh,x)+g(nh,x), & n\in\mathbb N,\ x\in\R,\\
			u(0,x)=f(x), & x\in\R,
		\end{cases}
	\end{equation}
	where
	\begin{equation*}
	 d_hu(nh):=\frac{u(nh)-u((n-1)h)}{h},\qquad h>0.
	\end{equation*}
	
	For $h>0$, the homogeneous propagator at discrete time $n$ is the $n$th power of the resolvent of $-\partial_x^3$, with Fourier multiplier $(1-ih\xi^3)^{-n}$. Its inverse Fourier transform defines the discrete fundamental solution
	$$
	K_{n,h}(x)=\frac1{2\pi}\int_{\R}e^{ix\xi}(1-ih\xi^3)^{-n}\,d\xi.
	$$
	{\color{blue}The integral converges absolutely, and $K_{n,h}\in L^1(\R)\cap L^\infty(\R)$ for every $n\ge1$ (Proposition~\ref{estimates}). For small frequencies the multiplier behaves like $$e^{(inh\xi^3 - \frac12 nh^2\xi^6 + O(nh^3\xi^9))}.$$}
	
	\subsection{State of the art}
	
	{\color{blue}Implicit one-step time discretizations of evolution equations are rational approximations of $C_0$-semigroups \cite{Pazy1983,HairerWanner1996,Thomee2006}; for dispersive waves they have been analyzed mainly with respect to convergence and stiffness \cite{FornbergWhitham1978,Trefethen2000,CoxMatthews2002,KassamTrefethen2005}. The $L^p$ analysis of the resolvent powers $(I-hA)^{-n}$ has dealt mostly with parabolic generators \cite{Thomee2006,LubichOstermann1995}, for which the kernel is bounded in $L^1$ uniformly in $n$ and $h$; see \cite{AbadiasAlvarez2022} for the time-discrete heat equation. For $A=-\partial_x^3$ the scheme is stable in $L^2$, because $|(1-ih\xi^3)^{-n}|\le1$, but in $L^p(\R)$, $p\ne2$, the kernel behaves differently: cubic dispersion is combined with a numerical dissipation that acts only at high frequencies. Brenner and Thom\'ee \cite{BrennerThomee1979} proved that if $A$ generates a bounded $C_0$-semigroup on a Banach space and $r$ is a rational function with $|r(z)|\le1$ for $\mathrm{Re}\,z\le0$, then $\|r(hA)^n\|\le Cn^{1/2}$, and that the exponent improves to $\frac12\big(1-\frac{q+1}{p}\big)$ if $|r(i\xi)|<1$ for $\xi\ne0$, $|r(\infty)|<1$ and $r(i\xi)=\exp(i\xi+\psi(\xi))$ with $\psi(\xi)=O(|\xi|^{q+1})$ and $\mathrm{Re}\,\psi(\xi)\le-\gamma\xi^{p}$ near the origin; the proofs estimate an $L^1$ Fourier multiplier norm by Carlson's inequality. For the backward Euler method, $r(z)=(1-z)^{-1}$, these powers are uniformly bounded. The Airy group is not bounded on $L^p(\R)$ for $p\ne2$: $e^{it\xi^3}$ is not a Fourier multiplier of $L^p(\R)$ (\cite[Theorem~1.14]{Hormander1960}, \cite[Lemma~2.3]{BrennerThomee1970}). Hence these results do not apply to $A=-\partial_x^3$. A bounded translation invariant operator on $L^1(\R)$ is the convolution with a finite measure, with equality of norms \cite[Theorem~1.4]{Hormander1960}, so the $L^1\to L^1$ norm of $(I+h\partial_x^3)^{-n}$ is $\|K_{n,h}\|_1$. For finite difference operators whose characteristic function has the form $\exp\big(i\alpha y+i\beta y^{r}(1+o(1))-\gamma y^{s}(1+o(1))\big)$, $\beta\ne0$, $\gamma>0$, $1<r<s$, at the points where it has modulus one, Brenner and Thom\'ee \cite[Theorems~1.1 and~4.2]{BrennerThomee1970} proved that the norm of the $n$th power on $L^p$ is bounded above and below by constant multiples of $n^{|\frac12-\frac1p|(1-\frac rs)}$; see also \cite{BrennerThomeeWahlbin1975}. The multiplier $(1-ih\xi^3)^{-1}$ has this form at $\xi=0$ with $r=3$ and $s=6$, which gives the order $n^{1/4}$ for $p=1$. Theorem~\ref{thm:main_sharp}(d) below gives the constant and a bounded remainder: $\|K_{n,h}\|_1=c_1n^{1/4}+O(1)$.}
	
{\color{blue}Which dispersive properties survive a discretization has been studied mainly for the Schr\"odinger equation. Ignat and Zuazua \cite{IgnatZuazua2005,IgnatZuazua2009,IgnatZuazua2012} showed that conservative finite-difference schemes do not satisfy Strichartz or local smoothing estimates uniformly in the mesh size, and that the uniform estimates are recovered with numerical viscosity, a Fourier filter or a two-grid preconditioner; see also \cite{Ignat2007,Ignat2011,OstermannRoussetSchratz2021,OstermannRoussetSchratz2023}. For equations of KdV type, discrete smoothing estimates and convergence results can be found in \cite{Nixon2003,Audiard2013,AmorimFigueira2013,HoldenKoleyRisebro2015,RoussetSchratz2022}. The backward Euler discretization of the Airy equation needs no filtering: its homogeneous $L^2$-based Strichartz, smoothing and maximal estimates hold with the constants of the Airy group, uniformly in $h$ (Section~\ref{sec:conclusions}), and the pointwise decay rate $(nh)^{-1/3}$ is preserved. The effect of the discretization is seen in the norms $\|K_{n,h}\|_p$ with $p\le4$.}

	{\color{blue}The kernel $K_{n,h}$ is the $n$th convolution power of $K_{1,h}$, a real integrable function with integral one which changes sign. The convolution powers $\phi^{(n)}$ of a finitely supported complex function $\phi$ on $\mathbb Z$ are the kernels of the powers of a finite difference operator. If the Fourier series of $\phi$ is $\exp\big(i\alpha\theta+i\beta\theta^{r}(1+o(1))-\gamma\theta^{s}(1+o(1))\big)$, $\beta\ne0$, $\gamma>0$, $1<r<s$, $s$ even, near its points of modulus one, then $\|\phi^{(n)}\|_{\ell^1}\simeq n^{\frac12(1-\frac rs)}$ (Hedstrom \cite{Hedstrom1965} for $(r,s)=(2N-1,2N)$, by the saddle point method, and \cite[Theorem, case~(ii)]{Hedstrom1966} for integers $2\le r<s$; see also \cite{BrennerThomee1970}), $\|\phi^{(n)}\|_\infty\simeq n^{-1/r}$ and, for $r>2$, $\phi^{(n)}$ is approximated with an error $o(n^{-1/r})$, uniformly on $\mathbb Z$, by rescaled copies of a function $H_r$, which is the Airy function for $r=3$ \cite{RandlesSaloffCoste2015}. For $(r,s)=(3,4)$ and a single point of modulus one, which includes the Lax--Wendroff and Beam--Warming schemes, Coulombel \cite{Coulombel2022} proved pointwise bounds for $\phi^{(n)}$, with an explicit oscillatory approximation damped at $|j-\alpha n|\sim n^{1/2}$, and computed $\lim_{n\to\infty}n^{-1/8}\|\phi^{(n)}\|_{\ell^1}$. Expansions of any order with sharp pointwise remainders are known in the parabolic case and are open in the dispersive case \cite{CoulombelFaye2024}. The kernel $K_{n,h}$ is a continuous analogue with $(r,s)=(3,6)$. Theorem~\ref{thm:main_sharp}(d) is the counterpart of \cite[Corollary~4.1]{Coulombel2022}, with a bounded remainder, and Proposition~\ref{prop:sp_uniform} is the counterpart of the oscillatory approximation, with damping at $|x|\sim n^{2/3}$ for $h=1$; the proofs here use the Gamma--Airy representation. In addition, Theorem~\ref{thm:main_sharp} gives the $L^p$ norms for $1\le p\le\infty$, with the change of behavior at $p=4$, and Theorem~\ref{thm:continuum} with $t=n$, $h=1$ gives $\sup_{x}\big|K_{n,1}(x)-(3n)^{-1/3}\Ai\big(x/(3n)^{1/3}\big)\big|\simeq n^{-1/3-1/12}$.}

	\subsection{Main results and methodology}
	
Our goal is to describe the large-$n$ behavior of $K_{n,h}$, of its spatial derivatives, and of the solutions of the homogeneous and forced discrete problem \eqref{eqdis}. {\color{blue}The results are organized in five groups:
	\begin{enumerate}[label=\textbf{\arabic*.}]
		\item Exact $L^p$ asymptotics of the kernel for $1\le p\le\infty$ and the phase transition at $p=4$ (Theorem~\ref{thm:main_sharp}).
		\item Bounds for the kernel and its derivatives, valid for every $n\ge1$ (Theorem~\ref{bounds}).
		\item $L^q$--$L^p$ decay estimates and large-time asymptotic profiles for $1\le p\le\infty$ (Theorems~\ref{thm:homdecay}--\ref{thm:forcedprofile} and Corollary~\ref{cor:totalmass}).
		\item The $L^1$ growth law and its consequence for the continuum limit: convergence to the Airy kernel with exact rate (Theorem~\ref{thm:continuum}, Corollary~\ref{thm:L1_continuum} and Corollary~\ref{cor:continuum}).
	\end{enumerate}
	We state the results of each group in turn; after each statement we indicate the method of proof.
		
		\medskip\noindent\textbf{1. Exact $L^p$ asymptotics and the phase transition at $p=4$.}
		Define the piecewise exponent
		\begin{equation}\label{eq:sigmastar_intro}
			\sigma_*(p)=\begin{cases}
				\displaystyle\frac5{12}-\frac{2}{3p},&1\le p\le4,\\[1.5ex]
				\displaystyle\frac13\left(1-\frac1p\right),&4\le p\le\infty.
			\end{cases}
		\end{equation}
		Our first result gives the exact large-$n$ behavior of $\|K_n\|_p$ for every $1\le p\le\infty$, where $K_n:=K_{n,1}$ is the unit-step kernel. By the scaling \eqref{eq:escala}, $\|K_{n,h}\|_p=h^{-\frac13(1-\frac1p)}\|K_n\|_p$, so it suffices to consider $h=1$.
	}
	
	{\color{blue}
		\begin{theorem}[Exact $L^p$ asymptotics across $1\le p\le\infty$]\label{thm:main_sharp}
			The unit-step discrete Airy kernel $K_n=K_{n,1}$ satisfies the following exact large-$n$ asymptotics:
			\begin{enumerate}[label=\textnormal{(\alph*)}]
				\item \textbf{Supercritical Airy regime ($4<p\le\infty$):}
				\begin{equation}\label{eq:asymp_p_gt_4}
					\lim_{n\to\infty}n^{\frac13(1-\frac1p)}\|K_n\|_p=3^{-\frac13(1-\frac1p)}\|\Ai\|_p\in(0,\infty).
				\end{equation}
				\item \textbf{Critical logarithmic threshold ($p=4$):}
				\begin{equation}\label{eq:asymp_p_eq_4}
					\|K_n\|_4^4=\frac{\log n}{24\pi^2\,n}+O\left(\frac1n\right)\qquad(n\to\infty).
				\end{equation}
				\item \textbf{Subcritical oscillatory-tail regime ($1<p<4$):}
				\begin{equation}\label{eq:asymp_p_lt_4}
					\lim_{n\to\infty}n^{\sigma_*(p)}\|K_n\|_p = c_p\in(0,\infty),\qquad \sigma_*(p)=\frac5{12}-\frac2{3p},
				\end{equation}
				where $c_p=C_p^{1/p}$ with
				\begin{equation}\label{eq:cp}
					C_p = \kappa_p\left(\frac{1}{3\pi}\right)^{p/2}\left(\frac p2\right)^{-\frac{4-p}{12}}\Gamma\left(\frac{4-p}{12}\right),\qquad
					\kappa_p=\frac{\Gamma(\frac{p+1}2)}{\sqrt\pi\,\Gamma(\frac p2+1)}.
				\end{equation}
				\item \textbf{Endpoint $L^1$ growth ($p=1$):}
				\begin{equation}\label{eq:asymp_p_eq_1}
					\|K_{n,h}\|_1 = \|K_n\|_1 = c_1 n^{1/4} + O(1),\qquad
					c_1
= \frac{2^{5/4}\Gamma(1/4)}{\sqrt{3}\,\pi^{3/2}}\approx 0.894094.
				\end{equation}
			\end{enumerate}
		\end{theorem}
	}
	
	{\color{blue}
		In terms of $K_{n,h}$, the three regimes are the following.
		\begin{itemize}
			\item For $4<p\le\infty$, the rescaled kernel $(3nh)^{1/3}K_{n,h}((3nh)^{1/3}z)$ converges to $\Ai(z)$ in $L^p(\R)$, which gives the exact Airy asymptotic
			$$
			\|K_{n,h}\|_p \sim 3^{-\frac13(1-\frac1p)}\|\Ai\|_p\,(nh)^{-\frac13(1-\frac1p)}\qquad (n\to\infty).
			$$
			\item At $p=4$, where $\Ai$ fails to belong to $L^4(\R)$ only by a logarithm, the numerical damping cuts off the divergence at $|x|\sim h^{1/3}n^{2/3}$:
			$$
			\|K_{n,h}\|_4^4 = \frac{\log n}{24\pi^2 h n} + O\left(\frac{1}{hn}\right)\qquad (n\to\infty).
			$$
			\item For $1\le p<4$ the norm comes from the region $|x|\sim h^{1/3}n^{2/3}$:
			$$
			\|K_{n,h}\|_p \sim c_p\,h^{-\frac13(1-\frac1p)}\,n^{-\sigma_*(p)}\qquad (n\to\infty),
			$$
			with $c_p>0$ given in \eqref{eq:cp}. The exponent $\sigma_*(p)$ is smaller than the Airy exponent $\frac13(1-\frac1p)$ by $\frac{4-p}{12p}$, and $\|K_{n,h}\|_p$ grows with $n$ if $p<\frac85$.
		\end{itemize}
		
		\smallskip\noindent\emph{Methodology.}
		{\color{blue}The proof (Section~\ref{sec:sharp}) starts from the Gamma--Airy mixture $K_n=\int_0^\infty\rho_n(t)K_t\,dt$, $\rho_n(t)=t^{n-1}e^{-t}/\Gamma(n)$ (Lemma~\ref{lem:mix}). It combines the pointwise bounds of Lemma~\ref{lem:vdC}, the expansion $K_n(x)=A_0(x)\cos\theta_n(x)+R_n(x)$ in the region $M_0n^{1/3}\le|x|\le n^{11/16}$ (Proposition~\ref{prop:sp_uniform}), and the replacement of $|\cos\theta_n|^p$ by its mean $\kappa_p$ (Lemma~\ref{lem:averaging}).}

	}

		\medskip\noindent\textbf{2. Kernel and derivative bounds for every $n$.}
		{\color{blue}The next theorem gives bounds valid for every $n\ge1$, for the kernel and for the two derivatives used below: $\partial_xK_{n,h}$, which controls the distance to the asymptotic profile, and $\partial_x^3K_{n,h}=-(K_{n,h}-K_{n-1,h})/h$ (Proposition~\ref{estimates}). Here $\ell_*(n,p)$ is the logarithmic factor of \eqref{eq:sigmastar}.}
	
	{\color{blue}
		\begin{theorem}[Kernel bounds and derivative estimates across $1\le p\le\infty$]\label{bounds}
			
			For $h>0$ and integer time indices $n\ge1$, the
			following statements hold with constants independent
			of $n$ and $h$.
			\begin{enumerate}[label=\textnormal{(\roman*)}]
				\item For every $n\ge1$, $K_{n,h}\in L^\infty(\R)$ satisfies
				$$
				|K_{n,h}(x)|\le\frac{h^{-1/3}}{6\pi}
				\mathbf B\left(\frac16,\frac n2-\frac16\right),\quad x\in\R,\qquad\text{and}\qquad
				\|K_{n,h}\|_\infty\le C h^{-1/3}n^{-1/3}.
				$$
				\item For every $1\le p\le\infty$ and $n\ge1$,
				\begin{equation}\label{estK}
					\|K_{n,h}\|_p\le C_p h^{-\frac13(1-\frac1p)}n^{-\sigma_*(p)}\ell_*(n,p).
				\end{equation}
				\item For every $n\ge1$, $\partial_xK_{n,h}\in L^\infty(\R)$ satisfies
				$$
				|\partial_xK_{n,h}(x)|\le\frac{h^{-2/3}}{6\pi}
				\mathbf B\left(\frac13,\frac n2-\frac13\right),\quad x\in\R,\qquad\text{and}\qquad
				\|\partial_xK_{n,h}\|_\infty\le C h^{-2/3}n^{-7/12}.
				$$
				\item For every $1\le p\le\infty$ and $n\ge1$, $\partial_x K_{n,h}$ satisfies the  $L^p$ bound
				\begin{equation}\label{estder}
					\|\partial_xK_{n,h}\|_p
					\le C_p h^{-\frac23+\frac1{3p}}n^{-\sigma_*(p)-1/6}.
				\end{equation}
				\item For every $n\ge2$, $\partial_x^3K_{n,h}\in L^\infty(\R)$ and
				$$
				|\partial_x^3K_{n,h}(x)|\le\frac{h^{-4/3}}{6\pi}
				\mathbf B\left(\frac23,\frac n2-\frac23\right)\le C h^{-4/3}n^{-2/3},\qquad x\in\R.
				$$
				\item For every $1\le p\le\infty$ and $n\ge2$,
				\begin{equation}\label{eq:third}
					\|\partial_x^3K_{n,h}\|_p
					\le C_p h^{-\frac43+\frac1{3p}}n^{-\sigma_*(p)-1/3}.
				\end{equation}
			\end{enumerate}
		\end{theorem}
	}
	
	{\color{blue}
		\smallskip\noindent\emph{Methodology.}
		The $L^2$ and $L^\infty$ bounds are Beta-function identities (Plancherel's theorem and absolute Fourier integrals), the $L^1$ bounds come from the Carlson--Beurling inequality (Lemma~\ref{lem:weightedL2}), and the exponent $\sigma_*(p)$ for $\partial_xK_{n,h}$ and $\partial_x^3K_{n,h}$ uses in addition the pointwise bounds of Lemma~\ref{lem:vdC}. The proof is given in Section~\ref{sec:kernel}, together with bounds for derivatives of arbitrary order (Theorem~\ref{thm:higher-order}).
		
		\medskip\noindent\textbf{3. $L^q$--$L^p$ decay and large-time asymptotic profiles across $1\le p\le\infty$.}
		{\color{blue}By the discrete Duhamel formula \eqref{sol}, the solution of \eqref{eqdis} is $u(nh)=u_c(nh)+u_p(nh)$ with $$u_c(nh)=K_{n,h}*f, \quad u_p(nh)=h\sum_{j=1}^nK_{n-j+1,h}*g_j, \text{ and $g_j:=g(jh,\cdot)$}.$$ The exponent $\rho_*(\delta)$ and the factor $\widetilde\ell_*(n,\delta)$ are defined in \eqref{eq:rho}.}
	}
	
	{\color{blue}
		\begin{theorem}[$L^q$--$L^p$ estimates for the homogeneous evolution]\label{thm:homdecay}
			Let $1\le q\le p\le\infty$, $f\in L^q(\R)$, and set $\delta=\frac1q-\frac1p$ and $\frac1r=1-\delta$. Then for every $n\ge1$,
			\begin{equation}\label{eq:hommain}
				\|u_c(nh)\|_p\le C_{p,q}h^{-\delta/3}n^{-\rho_*(\delta)}\widetilde{\ell}_*(n,\delta)\|f\|_q.
			\end{equation}
			Furthermore:
			\begin{enumerate}[label=\textnormal{(\roman*)}]
				\item For every $n\ge1$, $\|\partial_xu_c(nh)\|_p\le C_{p,q}h^{-(1+\delta)/3}n^{-\rho_*(\delta)-1/6}\|f\|_q$.
				\item For every $n\ge2$, $\|u_c(nh)-u_c((n-1)h)\|_p\le C_{p,q}h^{-\delta/3}n^{-\rho_*(\delta)-1/3}\|f\|_q$.
			\end{enumerate}
		\end{theorem}
	}
	
	{\color{blue}
		\begin{theorem}[$L^q$--$L^p$ estimates for the forced evolution]\label{thm:forceddecay}
			Let $1\le q\le p\le\infty$, $\delta=1/q-1/p$, and suppose $g_j\in L^q(\R)$ satisfies $\|g_j\|_q\le C_0 j^{-\gamma}$ ($j\ge1$) for some $\gamma>0$. Define $\|g\|_{\gamma,q}=\sup_{j\ge1}j^\gamma\|g_j\|_q$. Then for every $n\ge1$:
			\begin{enumerate}[label=\textnormal{(\roman*)}]
				\item If $\gamma\ne1$, $\|u_p(nh)\|_p\le C h^{1-\delta/3}n^{1-\min\{1,\gamma\}-\rho_*(\delta)}\widetilde{\ell}_*(n,\delta)\|g\|_{\gamma,q}$.
				\item If $\gamma=1$, $\|u_p(nh)\|_p\le C h^{1-\delta/3}\log(1+n)n^{-\rho_*(\delta)}\widetilde{\ell}_*(n,\delta)\|g\|_{1,q}$.
			\end{enumerate}
		\end{theorem}
	}
	
	{\color{blue}
		{\color{blue}For fixed $h>0$ and sources with $\|g_j\|_1\le Cj^{-\gamma}$, $\gamma>1$, the large-time profile of $u(nh)$ is $(M_c+M)K_{n,h}$ in every $L^p(\R)$, $1\le p\le\infty$. The weight $W_{n,h,p}^*=h^{\frac13(1-\frac1p)}n^{\sigma_*(p)}\big(\ell_*(n,p)\big)^{-1}$ of \eqref{eq:weights} normalizes the profile: by Theorem~\ref{thm:main_sharp}, $W_{n,h,p}^*\|K_{n,h}\|_p$ is bounded above and below.}
	}
	
	{\color{blue}
		\begin{theorem}[Homogeneous asymptotic profile]\label{thm:homprofile}
			Let $f\in L^1(\R)$ and $M_c=\int_{\R}f(x)\,dx$. For every $1\le p\le\infty$ and fixed $h>0$,
			\begin{equation}\label{eq:homprofile}
				W_{n,h,p}^*\|u_c(nh)-M_cK_{n,h}\|_p\longrightarrow0
				\qquad(n\to\infty).
			\end{equation}
			If in addition $|x|f\in L^1(\R)$, then for every $n\ge1$ and every $1\le p\le\infty$,
			\begin{equation}\label{normaest}
				\|u_c(nh)-M_cK_{n,h}\|_p
				\le C_p\||x|f\|_1
				h^{-2/3+1/(3p)}n^{-\sigma_*(p)-1/6},
			\end{equation}
			and consequently
			\begin{equation}\label{eq:momentweighted}
				W_{n,h,p}^*\|u_c(nh)-M_cK_{n,h}\|_p
				\le C_p\||x|f\|_1 h^{-1/3}n^{-1/6}\big(\ell_*(n,p)\big)^{-1}\longrightarrow 0.
			\end{equation}
		\end{theorem}
	}
	
	{\color{blue}
		\begin{theorem}[Forced asymptotic profile]\label{thm:forcedprofile}
			Fix $h>0$. Suppose $g_j\in L^1(\R)$ satisfies $\|g_j\|_1\le C_0j^{-\gamma}$ ($j\ge1$) for some $\gamma>1$. Define $G_j=\int_{\R}g_j(x)\,dx$ and $M=h\sum_{j=1}^\infty G_j$. Then $M$ converges absolutely and, for every $1\le p\le\infty$,
			\begin{equation}\label{eq:forcedprofile_lim}
				W_{n,h,p}^*\|u_p(nh)-MK_{n,h}\|_p\longrightarrow0
				\qquad(n\to\infty).
			\end{equation}
		\end{theorem}
	}
	
	{\color{blue}
		\begin{corollary}[Total mass asymptotic profile]\label{cor:totalmass}
			Under the hypotheses of Theorems~\ref{thm:homprofile} and \ref{thm:forcedprofile}, for every $1\le p\le\infty$,
			$$
			W_{n,h,p}^*\|u(nh)-(M_c+M)K_{n,h}\|_p\longrightarrow0\qquad (n\to\infty).
			$$
		\end{corollary}
	}
	
	{\color{blue}
		\smallskip\noindent\emph{Methodology.}
		The decay estimates follow from Young's inequality, Theorem~\ref{bounds} and Proposition~\ref{sumaserie2}. The homogeneous profile uses the decomposition $f=M_c\delta_0+\partial_xF$ (Lemma~\ref{lem:decomposition_1d}) and the derivative bound \eqref{estder}; the forced profile, a splitting of the source indices and the bound \eqref{eq:third} for the time shifts $K_{n-j+1,h}-K_{n,h}$. The proofs are given in Section~\ref{sec:profiles}.
	}
	
	{\color{blue}
		\medskip\noindent\textbf{4. The $L^1$ growth law and its consequence for the continuum limit: convergence to the Airy kernel with exact rate.}
		Finally we fix $t>0$ and let $n\to\infty$ with $h=t/n$. The exponent $p=4$ is also the threshold for this limit: $K_{n,t/n}\to K_t$ in $L^p(\R)$ with an exact algebraic rate if $p>4$, while $\|K_{n,t/n}\|_p\to\infty$ if $p\le4$.
	}
	
	{\color{blue}
		\begin{theorem}[Continuum limit of the kernel]\label{thm:continuum}
			Let $t>0$ and $h=t/n$.
			\begin{enumerate}[label=\textnormal{(\roman*)}]
				\item \textbf{Convergence with exact rate ($4<p\le\infty$).} There are constants $0<c_p'\le C_p'$ and $n_0\ge1$, independent of $t$, such that
				\begin{equation}\label{eq:cl_rate}
					c_p'\,t^{-\frac13(1-\frac1p)}\,n^{-\frac{p-4}{12p}}\le\|K_{n,t/n}-K_t\|_p\le C_p'\,t^{-\frac13(1-\frac1p)}\,n^{-\frac{p-4}{12p}},
				\end{equation}
				where the upper bound holds for all $n\ge1$ and the lower bound for $n\ge n_0$. In particular, $\|K_{n,t/n}-K_t\|_\infty\simeq t^{-1/3}n^{-1/12}$.
				\item \textbf{Blow-up ($1\le p\le4$).} As $n\to\infty$,
				\begin{equation}\label{eq:cl_blowup}
					\|K_{n,t/n}\|_4^4=\frac{\log n}{24\pi^2\,t}+O\Big(\frac1t\Big),\qquad
					\|K_{n,t/n}\|_p\sim c_p\,t^{-\frac13(1-\frac1p)}\,n^{\frac{4-p}{12p}}\quad(1\le p<4),
				\end{equation}
				with the constants $c_p$ of Theorem~\ref{thm:main_sharp}.
				\item \textbf{Derivative.} For every $1\le p\le\infty$ and $n\ge1$, $\|\partial_xK_{n,t/n}\|_p\le C_p\,t^{-\frac23+\frac1{3p}}\,n^{\frac1{12}+\frac1{3p}}$, and
				$$
				\|\partial_xK_{n,t/n}\|_2^2=\frac{n}{6\pi t}\,\mathbf B\Big(\frac12,n-\frac12\Big)\sim\frac{n^{1/2}}{6\sqrt\pi\,t}\longrightarrow\infty .
				$$
			\end{enumerate}
		\end{theorem}
	}
	
	{\color{blue}
		The exponents in \eqref{eq:cl_rate} and \eqref{eq:cl_blowup} are $\mp\frac{|p-4|}{12p}$. The next corollary gives the consequences for the scheme \eqref{eqdis}.
	}
	
	 \begin{corollary}\label{thm:L1_continuum}
			\begin{enumerate}[label=\textnormal{(\roman*)}]
				\item For every $h>0$ and integer $n\ge1$, the scaling identity gives
\[
\|K_{n,h}\|_1=\|K_n\|_1=c_1n^{1/4}+R_n,
\qquad |R_n|\le C,
\]
where $R_n$ is independent of $h$ and $C$ is independent of
both $n$ and $h$.
				\item Fix $t>0$ and set $h=t/n$. As $n\to\infty$ ($h\to 0^+$), $K_{n,t/n}\to K_t$ in $\mathcal S'(\R)$, while
				\begin{equation}\label{eq:L1_blowup}
					\|K_{n,t/n}\|_1 = c_1\,t^{1/4}h^{-1/4} + O(1) \longrightarrow \infty\qquad (h=t/n\to 0^+).
				\end{equation}
			\end{enumerate}
		\end{corollary}

	Hence $K_{n,t/n}\to K_t$ in $\mathcal S'(\R)$ while its $L^1$ norm grows like $c_1t^{1/4}h^{-1/4}$: the continuous propagator is not a convolution with a finite measure.
		
		\smallskip\noindent\emph{Methodology.}
		{\color{blue}Corollary~\ref{thm:L1_continuum} follows from Theorem~\ref{thm:main_sharp}(d) and Theorem \ref{thm:continuum} (ii); see Section~\ref{sec:sharp}.

    {\color{blue}
		Let $(U(t))_{t\in\mathbb R}$ be the unitary group on $L^2(\R)$
generated by $-\partial_x^3$. With our Fourier convention,
it is defined by
\begin{equation*}
\widehat{U(t)f}(\xi)
=
e^{it\xi^3}\widehat f(\xi),
\qquad t\in\mathbb R,\quad f\in L^2(\R).
\end{equation*}
Thus $U(t)f$ is the solution of \eqref{airy} with initial
datum $f$. For $t>0$, the Airy kernel satisfies
$\widehat K_t(\xi)=e^{it\xi^3}$ in $\mathcal S'(\R)$.
For $f\in L^1(\R)$, we use the notation $U(t)f=K_t*f$.
This convolution is well defined since $K_t$ is bounded,
and the two definitions agree on $L^1(\R)\cap L^2(\R)$.

\begin{corollary}[Convergence of the scheme and uniform dispersive estimate]
\label{cor:continuum}
Let $t>0$.
\begin{enumerate}[label=\textnormal{(\roman*)}]
    \item If $f\in L^1(\R)$ and $4<p\le\infty$, then for every
    integer $n\ge1$,
    \begin{equation*}
    \|K_{n,t/n}*f-U(t)f\|_p
    \le C_p'\,t^{-\frac13(1-\frac1p)}
    n^{-\frac{p-4}{12p}}\,\|f\|_1,
    \end{equation*}
    where $C_p'$ is the constant in \eqref{eq:cl_rate}.

    \item If $f\in H^6(\R)$, then for every integer $n\ge1$,
    with $h=t/n$,
    \begin{equation*}
    \|K_{n,t/n}*f-U(t)f\|_2
    \le \frac{t^2}{2n}\,\|\partial_x^6f\|_2
    =\frac{th}{2}\,\|\partial_x^6f\|_2.
    \end{equation*}

    \item Let $2\le p\le\infty$ and let $p'$ be its conjugate
    exponent, so that $1/p+1/p'=1$. For every $h>0$,
    integer $n\ge1$, and $f\in L^{p'}(\R)$,
    \begin{equation}\label{eq:cl_disp}
    \|K_{n,h}*f\|_p
    \le C\,(nh)^{-\frac13(1-\frac2p)}\,\|f\|_{p'},
    \end{equation}
    with $C$ independent of $n$, $h$, and $p$.
    Letting $n\to\infty$ with $h=t/n$ gives
    \begin{equation*}
    \|U(t)f\|_p
    \le C\,t^{-\frac13(1-\frac2p)}\,\|f\|_{p'},
    \qquad f\in L^2(\R)\cap L^{p'}(\R).
    \end{equation*}
\end{enumerate}
\end{corollary}
}
	
	{\color{blue}
		\smallskip\noindent\emph{Methodology.}
		After scaling to $t=1$, the symbol estimate $|e^{-i\xi^3}(1-i\xi^3/n)^{-n}-1|\le\xi^6/(2n)$ and van der Corput's lemma, applied below and above the dissipation scale $|\xi|\sim n^{1/6}$, give the rate $n^{-1/12}$ in $L^\infty$. The lower bound comes from the cut-off of the oscillatory tail of $K_{n,1/n}$ at $|x|\sim n^{1/3}$ (Lemma~\ref{lem:vdC}), and \eqref{eq:cl_disp} from interpolation between $L^1\to L^\infty$ and $L^2\to L^2$. The proofs are given in Section~\ref{sec:continuum}.
	}

	{\color{blue}The paper is organized as follows. Section~\ref{sec:prelim}: preliminaries. Section~\ref{sec:kernel}: contour representation, Gamma--Airy bounds and $L^p$ estimates for $K_{n,h}$ and its derivatives. Section~\ref{sec:sharp}: Gamma--Airy expansion and exact $L^p$ asymptotics. Section~\ref{sec:profiles}: $L^q$--$L^p$ bounds and asymptotic profiles. Section~\ref{sec:continuum}: continuum limit. Section~\ref{sec:conclusions}: concluding remarks. Appendix~\ref{app:airy}: the continuous Airy kernel.}

	\section{Preliminaries}\label{sec:prelim}
	
	{\color{blue} This section fixes the Fourier convention and the decay exponents $\sigma_*$, $\sigma$ and $\rho_*$ (Notation~\ref{not:exponents}), and collects the auxiliary tools used in the proofs: a first-moment decomposition of $L^1$ data (Lemma~\ref{lem:decomposition_1d}), which produces the derivative needed for the asymptotic profiles; the asymptotics of the Beta function, which evaluate the Plancherel identities; the Carlson--Beurling inequality (Lemma~\ref{lem:weightedL2}), which gives the $L^1$ bounds; and two elementary estimates for discrete convolution sums (Propositions~\ref{sumaserie} and~\ref{sumaserie2}), used for the forced problem.}
	
	\begin{definition}
		For $f\in L^1(\R)$, its Fourier transform is $\widehat f(\xi)=\int_{\R}e^{-i\xi x}f(x)\,dx$. For $g\in L^1(\R)$, its inverse Fourier transform is $\mathcal F^{-1}g(x)=\frac1{2\pi}\int_{\R}e^{ix\xi}g(\xi)\,d\xi$. Both extend continuously to tempered distributions $\mathcal S'(\R)$. We set $\mathbb N=\{1,2,\ldots\}$, $\mathbb N_0=\{0,1,\ldots\}$, and $1/\infty=0$. Generic constants $C$ are independent of $n$ and $h$.
	\end{definition}
	
	\begin{lemma}[First-moment distributional decomposition]\label{lem:decomposition_1d}
		Let $f\in L^1(\R)$ satisfy $\int_{\R}|x||f(x)|\,dx<\infty$. Then there exists $F\in L^1(\R)$ such that
		$$
		f=\left(\int_{\R}f(x)\,dx\right)\delta_0+\partial_xF\quad\text{in }\mathcal S'(\R),\qquad
		\|F\|_1\le \int_{\R}|x||f(x)|\,dx.
		$$
	\end{lemma}
	\begin{proof}
		Set $F(x)=\int_{-\infty}^x f(y)\,dy$ for $x<0$ and $F(x)=-\int_x^\infty f(y)\,dy$ for $x>0$. Integration by parts against a test function $\varphi\in\mathcal S(\R)$ shows that $\langle \partial_x F,\varphi\rangle = \langle f,\varphi\rangle - (\int_{\R}f)\varphi(0)$. Applying Tonelli's theorem on $(-\infty,0)$ and $(0,\infty)$ yields $\|F\|_1\le \int_{\R}|y||f(y)|\,dy$.
	\end{proof}
	
	\begin{definition}
		For $x,y>0$, the Gamma and Beta functions are defined by
		$$
		\Gamma(x)=\int_0^\infty t^{x-1}e^{-t}\,dt,\qquad
		\mathbf B(x,y)=\int_0^1 t^{x-1}(1-t)^{y-1}\,dt=\int_0^\infty t^{x-1}(1+t)^{-(x+y)}\,dt=\frac{\Gamma(x)\Gamma(y)}{\Gamma(x+y)}.
		$$
	\end{definition}
	
	By Stirling's formula $\Gamma(x)\sim\sqrt{2\pi}\,x^{x-1/2}e^{-x}$ ($x\to\infty$), the Beta function satisfies:
	\begin{enumerate}[label=\textnormal{(B\arabic*)}]
		\item\label{B1} For fixed $y>0$, $\mathbf B(x,y)\sim\Gamma(y)x^{-y}$ as $x\to\infty$.
		\item\label{B2} For fixed $x>0$, $\mathbf B(x,y)\sim\Gamma(x)y^{-x}$ as $y\to\infty$.
	\end{enumerate}
	
	\begin{lemma}[Carlson--Beurling weighted-$L^2$ estimate]\label{lem:weightedL2}
		If $v\in L^2(\R)$ and $xv\in L^2(\R)$, then $v\in L^1(\R)$ and
		$$
		\|v\|_1\le 2\sqrt2\,\|v\|_2^{1/2}\|xv\|_2^{1/2}.
		$$
	\end{lemma}
	\begin{proof}
		For any $R>0$, Cauchy--Schwarz gives $\int_{|x|\le R}|v|\,dx\le (2R)^{1/2}\|v\|_2$ and $\int_{|x|>R}|v|\,dx\le (2/R)^{1/2}\|xv\|_2$. Choosing $R=\|xv\|_2/\|v\|_2$ when both norms are non-zero yields the inequality.
	\end{proof}
	
	{\color{blue}Lemma~\ref{lem:weightedL2} is Carlson's inequality; applied to $v=\mathcal F^{-1}m$, it is the estimate of the $L^1$ Fourier multiplier norm of $m$ by $\|m\|_2^{1/2}\|m'\|_2^{1/2}$ used in \cite[Lemma~2]{BrennerThomee1979}.}
	
	\begin{notation}[Time-decay exponents and logarithmic factors]\label{not:exponents}
		For $1\le p\le\infty$, we define:
		\begin{enumerate}[label=\textnormal{(\roman*)}]
			\item The \emph{sharp kernel exponent} $\sigma_*(p)$ and critical logarithmic factor $\ell_*(n,p)$:
			\begin{equation}\label{eq:sigmastar}
				\sigma_*(p)=\begin{cases}
					\displaystyle\frac5{12}-\frac{2}{3p},&1\le p\le4,\\[1.5ex]
					\displaystyle\frac13\left(1-\frac1p\right),&4\le p\le\infty,
				\end{cases}
				\qquad
				\ell_*(n,p)=\begin{cases}
					(\log(2+n))^{1/4}, & p=4,\\
					1, & p\ne 4.
				\end{cases}
			\end{equation}
			Here $\sigma_*(1)=-1/4$, $\sigma_*(2)=1/12$, $\sigma_*(4)=1/4$, and $\sigma_*(\infty)=1/3$.
			\item The \emph{Fourier-interpolation exponent} $\sigma(p)$:
			\begin{equation}\label{eq:sigma}
				\sigma(p)=\begin{cases}
					\displaystyle\frac5{12}-\frac{2}{3p},&1\le p\le2,\\[1.5ex]
					\displaystyle\frac16\left(1-\frac1p\right),&2\le p\le\infty.
				\end{cases}
			\end{equation}
			\item For $0\le\delta\le1$ and $1/r=1-\delta$, we set
			\begin{equation}\label{eq:rho}
				\rho_*(\delta)=\sigma_*(r)=\begin{cases}
					\displaystyle\frac{2\delta}{3}-\frac14,&0\le\delta\le\frac34,\\[1.5ex]
					\displaystyle\frac\delta3,&\frac34\le\delta\le1,
				\end{cases}
				\qquad
				\widetilde{\ell}_*(n,\delta)=\ell_*(n,r)=\begin{cases}
					(\log(2+n))^{1/4}, & \delta=\frac34,\\
					1, & \delta\ne\frac34.
				\end{cases}
			\end{equation}
		\end{enumerate}
	\end{notation}
	
	\begin{proposition}\label{sumaserie}
		For $m\in\mathbb N$ and $\gamma>0$, there exists $C_\gamma>0$ depending only on $\gamma$ such that
		$$
		\sum_{j=1}^m j^{-\gamma}\le C_\gamma
		\begin{cases}
			m^{1-\gamma},&0<\gamma<1,\\
			\log(1+m),&\gamma=1,\\
			1,&\gamma>1.
		\end{cases}
		$$
	\end{proposition}
	\begin{proof}
		Since $x\mapsto x^{-\gamma}$ is positive and decreasing on $(0,\infty)$, $\sum_{j=1}^m j^{-\gamma}\le 1+\int_1^m x^{-\gamma}\,dx$, which evaluates to the stated bounds in each regime of $\gamma$.
	\end{proof}
	
	\begin{proposition}\label{sumaserie2}
		For every real $a<1$, every $\gamma>0$, every $\beta\ge 0$, and every $n\in\mathbb N$,
		$$
		\sum_{j=1}^n(n-j+1)^{-a}\big(\log(2+n-j+1)\big)^\beta j^{-\gamma}\le C_{a,\beta,\gamma}\big(\log(2+n)\big)^\beta
		\begin{cases}
			n^{1-a-\gamma},&0<\gamma<1,\\
			n^{-a}\log(1+n),&\gamma=1,\\
			n^{-a},&\gamma>1,
		\end{cases}
		$$
		where $C_{a,\beta,\gamma}$ depends only on $a,\beta,\gamma$.
	\end{proposition}
	\begin{proof}
		Since $1\le n-j+1\le n$, we have $0<\log 3\le \log(2+n-j+1)\le \log(2+n)$, so we may factor out $(\log(2+n))^\beta$ and set $\beta=0$. First, we verify that for any $a<1$ and integer $m\ge 1$,
		\begin{equation}\label{eq:aux_sum_a}
			\sum_{k=1}^m k^{-a}\le C_a m^{1-a}.
		\end{equation}
		Indeed, for $0<a<1$ this is Proposition~\ref{sumaserie}; for $a=0$ the sum equals $m$; and for $a<0$ we have $-a=|a|>0$, so $k\mapsto k^{-a}=k^{|a|}$ is increasing, each summand satisfies $k^{-a}\le m^{-a}$, and the sum is at most $m\cdot m^{-a}=m^{1-a}$.
		
		For $n=1$ the proposition holds trivially. For $n\ge 2$, split the sum into $S_{n,1}$ ($1\le j\le\lfloor n/2\rfloor$) and $S_{n,2}$ ($\lfloor n/2\rfloor+1\le j\le n$). In $S_{n,1}$, we have $n/2 < n-j+1\le n$, which implies $(n-j+1)^{-a}\le \max\{1,2^a\}n^{-a}$ regardless of the sign of $a$; applying Proposition~\ref{sumaserie} to $\sum_{j=1}^{\lfloor n/2\rfloor}j^{-\gamma}$ bounds $S_{n,1}$. In $S_{n,2}$, $j>n/2$ implies $j^{-\gamma}\le 2^\gamma n^{-\gamma}$; changing variables to $k=n-j+1\in\{1,\ldots,n-\lfloor n/2\rfloor\}$ and applying \eqref{eq:aux_sum_a} gives $S_{n,2}\le 2^\gamma n^{-\gamma}C_a n^{1-a}=C_{a,\gamma}n^{1-a-\gamma}$. Since $n^{1-a-\gamma}\le n^{-a}$ for $\gamma>1$ and $n^{-a}\le (\log 2)^{-1}n^{-a}\log(1+n)$ for $\gamma=1$, combining $S_{n,1}$ and $S_{n,2}$ completes the proof.
	\end{proof}
	
	\section{The Discrete Fundamental Solution and Uniform Kernel Bounds}\label{sec:kernel}
	
	For the homogeneous part of \eqref{eqdis}, taking the Fourier transform yields $\widehat u_c(nh,\xi)=(1-ih\xi^3)^{-n}\widehat f(\xi)$, so $u_c(nh)=K_{n,h}*f$ with
	\begin{equation}\label{formulageneral}
		K_{n,h}(x)=\frac1{2\pi}\int_{\R}e^{ix\xi}(1-ih\xi^3)^{-n}\,d\xi,
		\qquad n\in\mathbb N. 
	\end{equation}\footnote{\color{blue} The integral in \eqref{formulageneral} converges absolutely, because
		$|1-ih\xi^3|^{-n}=(1+h^2\xi^6)^{-n/2}\le \min\{1,\,h^{-n}|\xi|^{-3n}\},\qquad 3n\ge3>1 .
		$}
	We use the notation $K_{n,1}=K_n$. 	The substitution $\eta=h^{1/3}\xi$ gives the exact scaling relation
	\begin{equation}\label{eq:escala}
		K_{n,h}(x)=h^{-1/3}K_n(x/h^{1/3}),
		\qquad
		\partial_x^k K_{n,h}(x)=h^{-\frac{k+1}3}(\partial_x^k K_n)(x/h^{1/3}),
	\end{equation}
	and {\color{blue}$$\|\partial_x^k K_{n,h}\|_p^p = h^{-\frac{(k+1)p}3}\int_{\R}\big|(\partial_x^kK_n)(x/h^{1/3})\big|^p\,dx= h^{-\frac{(k+1)p}3+\frac13}\|\partial_x^k K_n\|_p^p,$$ that is,} $$\|\partial_x^k K_{n,h}\|_p = h^{-\frac{k+1}3+\frac1{3p}}\|\partial_x^k K_n\|_p,$$ where $K_n:=K_{n,1}=\mathcal F^{-1}\big((1-i\xi^3)^{-n}\big)$.

	\subsection{Contour integration and structural properties}
	
	{\color{blue} We begin by computing $K_{n,h}$ with the residue theorem. The position of the three poles of the multiplier explains the asymmetry of the kernel (pure exponential decay for $x>0$, damped oscillations for $x<0$), and for $n=1$ it gives a closed formula, which is used as the base case in Lemma~\ref{lem:vdC}.}
	
	\begin{proposition}[Residue representation and explicit form of $K_{1,h}$]\label{prop:residues}
		For every $n\ge1$ and $h>0$, the rational function $\xi\mapsto (1-ih\xi^3)^{-n}$ has three poles of order $n$ at the roots of $\xi^3=-i/h$:
		$$
		\lambda_1=h^{-1/3}e^{-i\pi/6},\qquad
		\lambda_2=h^{-1/3}e^{-i5\pi/6}\quad(\text{in }\operatorname{Im}\xi<0),\qquad
		\lambda_3=ih^{-1/3}\quad(\text{in }\operatorname{Im}\xi>0).
		$$
		For $x\ne 0$, $K_{n,h}(x)$ is given by
		\begin{equation}\label{eq:res_formula}
			K_{n,h}(x)=\begin{cases}
				-i\displaystyle\sum_{j=1}^2\operatorname{Res}_{\xi=\lambda_j}
				\big(e^{ix\xi}(1-ih\xi^3)^{-n}\big),&x<0,\\[1.5ex]
				i\operatorname{Res}_{\xi=\lambda_3}
				\big(e^{ix\xi}(1-ih\xi^3)^{-n}\big),&x>0,
			\end{cases}
		\end{equation}
		where
		$$
		\operatorname{Res}_{\xi=\lambda_j}
		\big(e^{ix\xi}(1-ih\xi^3)^{-n}\big)
		=\frac1{(n-1)!}\left.
		\frac{d^{n-1}}{d\xi^{n-1}}
		\left[e^{ix\xi}\frac{(\xi-\lambda_j)^n}{(-ih)^n(\xi-\lambda_1)^n(\xi-\lambda_2)^n(\xi-\lambda_3)^n}\right]
		\right|_{\xi=\lambda_j}.
		$$
		In particular, for $n=1$,
		\begin{equation}\label{eq:K1}
			K_{1,h}(x)=\begin{cases}
				\displaystyle\frac23h^{-1/3}e^{x/(2h^{1/3})}
				\sin\left(\frac\pi6-\frac{\sqrt3x}{2h^{1/3}}\right),&x<0,\\[1.5ex]
				\displaystyle\frac13h^{-1/3}e^{-x/h^{1/3}},&x\ge 0.
			\end{cases}
		\end{equation}
		Moreover, $K_{1,h}\in C^1(\R)$ with $K_{1,h}(0)=\frac13 h^{-1/3}$ and $K_{1,h}'(0)=-\frac13 h^{-2/3}$, while $K_{1,h}''$ has a jump discontinuity $$K_{1,h}''(0^+)-K_{1,h}''(0^-)=h^{-1}.$$
	\end{proposition}
	\begin{proof}
		
		{\color{blue} The cube roots are $\xi=h^{-1/3}e^{i(-\pi/6+2\pi k/3)}$ with $k=0,1,-1$, that is,
			\begin{gather*}
				\lambda_1=h^{-1/3}e^{-i\pi/6}=h^{-1/3}\frac{\sqrt3-i}2,\quad
				\lambda_2=h^{-1/3}e^{-i5\pi/6}=h^{-1/3}\frac{-\sqrt3-i}2, \\
				\lambda_3=h^{-1/3}e^{i\pi/2}=ih^{-1/3} .
			\end{gather*}
			Hence $|\lambda_j|=h^{-1/3}$, $\operatorname{Im}\lambda_1=\operatorname{Im}\lambda_2=-\tfrac12h^{-1/3}<0$ and $\operatorname{Im}\lambda_3=h^{-1/3}>0$. Moreover, 
			$$
			1-ih\xi^3=-ih\Big(\xi^3+\frac ih\Big)=-ih(\xi-\lambda_1)(\xi-\lambda_2)(\xi-\lambda_3),
			$$
			which explains the factor $(-ih)^n$ in the residue formula of the statement. Throughout the proof we write $f(\xi)=e^{ix\xi}(1-ih\xi^3)^{-n}$.}  Fix $R>2h^{-1/3}$. On the upper semicircle $\Gamma_R^+=\{\xi=Re^{i\theta}:0\le\theta\le\pi\}$, when $x>0$ we have $|e^{ix\xi}|=e^{-xR\sin\theta}\le 1$, and $|1-ih\xi^3|^{-n}\le (hR^3-1)^{-n}\le 2^n h^{-n}R^{-3n}$. Thus
		$$
		\left|\int_{\Gamma_R^+}e^{ix\xi}(1-ih\xi^3)^{-n}\,d\xi\right|\le \pi R\cdot 2^n h^{-n}R^{-3n} = O(R^{1-3n})\xrightarrow[R\to\infty]{}0
		$$
		by the fact that $3n\ge 3>1$. 	{\color{blue} Since $\operatorname{Im}\lambda_{1},\operatorname{Im}\lambda_2<0$ and $|\lambda_3|<R$, the closed contour $[-R,R]\cup\Gamma_R^+$ is traversed counterclockwise and encloses only $\lambda_3$.} By Cauchy's residue theorem (counterclockwise orientation), $$\color{blue} \frac{1}{2\pi}\int_{-R}^Rf(\xi)\,d\xi+\frac{1}{2\pi}\int_{\Gamma_R^+}f(\xi)\,d\xi= i\operatorname{Res}_{\xi=\lambda_3} e^{ix\xi}(1-ih\xi^3)^{-n} \qquad\text{for every $R>2h^{-1/3}$,}$$ {\color{blue}and letting $R\to\infty$ gives $K_{n,h}(x)=i\operatorname{Res}_{\xi=\lambda_3} e^{ix\xi}(1-ih\xi^3)^{-n}$ for $x>0$.} Similarly, for $x<0$ {\color{blue}we use} the lower semicircle $\Gamma_R^-=\{\xi=Re^{i\theta}:-\pi\le\theta\le0\}$: {\color{blue} the contour $[-R,R]\cup\Gamma_R^-$ runs from $-R$ to $R$ along the real axis and comes back through $-iR$, i.e.\ clockwise; this produces the minus sign, and both $\lambda_1,\lambda_2$ are enclosed.} {\color{blue}Here} $|e^{ix\xi}|=e^{-|x|R|\sin\theta|}\le 1$, so the arc integral vanishes as $R\to\infty$.  Cauchy's residue theorem yields $$K_{n,h}(x)=-i\sum_{j=1}^2\operatorname{Res}_{\xi=\lambda_j}e^{ix\xi}(1-ih\xi^3)^{-n} \text{ for $x<0$,}$$ proving \eqref{eq:res_formula}.
		
		{\color{blue} For the residues, fix $j$ and set
			$$
			g_j(\xi):=(\xi-\lambda_j)^nf(\xi)=e^{ix\xi}G_j(\xi),\qquad
			G_j(\xi):=\frac{1}{(-ih)^n\prod_{k\ne j}(\xi-\lambda_k)^n},
			$$
			which is holomorphic near $\lambda_j$. Since $f(\xi)=g_j(\xi)(\xi-\lambda_j)^{-n}$, the coefficient of $(\xi-\lambda_j)^{-1}$ in the Laurent expansion of $f$ is the Taylor coefficient of order $n-1$ of $g_j$:
			$$
			\operatorname{Res}_{\xi=\lambda_j}f=\frac{g_j^{(n-1)}(\lambda_j)}{(n-1)!},
			$$
			which is the formula in the statement. By the Leibniz rule, every derivative falling on $e^{ix\xi}$ brings down a factor $ix$:
			\begin{equation}\label{leibniz}
				\frac{d^{n-1}}{d\xi^{n-1}}\big[e^{ix\xi}G_j(\xi)\big]_{\xi=\lambda_j}
				=e^{ix\lambda_j}\sum_{m=0}^{n-1}\binom{n-1}{m}(ix)^m\,G_j^{(n-1-m)}(\lambda_j).
			\end{equation}
			Thus $\operatorname{Res}_{\xi=\lambda_j}f=e^{ix\lambda_j}P_{n,j}(x)$ with $P_{n,j}$ a polynomial of degree $\le n-1$ whose coefficients depend on $n$ and $h$.} 	For $n=1$ and $h=1$, at each simple pole $\lambda_j$ (where $\lambda_j^3=-i$), L'H\^opital's rule gives
		$$
		\operatorname{Res}_{\xi=\lambda_j}\frac{e^{ix\xi}}{1-i\xi^3} = \frac{e^{ix\lambda_j}}{-3i\lambda_j^2} = -\frac13\lambda_j e^{ix\lambda_j}.
		$$
		
		For $x>0$, $i\operatorname{Res}_{\xi=i} = i(-\frac13 i e^{-x}) = \frac13 e^{-x}$. For $x<0$, with $\lambda_1=\frac{\sqrt3-i}{2}=e^{-i\pi/6}$ and $\lambda_2=\frac{-\sqrt3-i}{2}=-e^{i\pi/6}$, we have
		$$
		-i\sum_{j=1}^2\operatorname{Res}_{\xi=\lambda_j} = \frac{i}{3}e^{x/2}\left(e^{-i\frac\pi6}e^{i\frac{\sqrt3 x}{2}} - e^{i\frac\pi6}e^{-i\frac{\sqrt3 x}{2}}\right) = \frac23 e^{x/2}\sin\left(\frac\pi6-\frac{\sqrt3 x}{2}\right).
		$$

		{\color{blue}By \eqref{eq:escala}, $K_{1,h}(x)=h^{-1/3}K_1(x/h^{1/3})$; replacing $x$ by $x/h^{1/3}$ in the two formulas for $K_1$ and multiplying by $h^{-1/3}$ gives \eqref{eq:K1}.} {\color{blue}Direct} differentiation of \eqref{eq:K1} for $h=1$ gives $$K_1(0^+)=\frac13=K_1(0^-),\quad  K_1'(0^+)=-\frac13, \quad  K_1'(0^-)=\frac13\sin\frac\pi6-\frac{\sqrt3}{3}\cos\frac\pi6=-\frac13$$ and 
		$$K_1''(0^+)=\frac13 \quad  \text{whereas} \quad K_1''(0^-)=-\frac13\sin\frac\pi6-\frac{\sqrt3}{3}\cos\frac\pi6=-\frac23,$$ so $K_1''(0^+)-K_1''(0^-)=1$.

	\end{proof}
	
	{\color{blue} The next result collects the structural properties of the kernel: integrability, mass conservation, the semigroup law and the discrete resolvent equation. Property (ii) is the backward Euler scheme satisfied by the kernel itself; it converts bounds for $\partial_x^3K_{n,h}$ into bounds for the time increment $K_{n,h}-K_{n-1,h}$, which is used in Section~\ref{sec:profiles}.}
	
	\begin{proposition}\label{estimates}
		For every {\color{blue}$n,m\ge1$} and $h>0$, $$K_{n,h}\in L^1(\R), \quad K_{n,h}*K_{m,h}=K_{n+m,h}.$$ Moreover, 
		\begin{enumerate}[label=\textnormal{(\roman*)}]
			\item $\displaystyle \int_{\R}K_{n,h}(x)\,dx=1$.
			\item $-h\,\partial_x^3K_{n,h} = K_{1,h}-\delta_0$ in $\mathcal S'(\R)$ for $n=1$, and $-h\,\partial_x^3K_{n,h} = K_{n,h}-K_{n-1,h}$ pointwise, with $K_{n,h}\in C^3(\R)$, for $n\ge2$.
		\end{enumerate}
	\end{proposition}
	\begin{proof}
		{\color{blue}  
			Since $|e^{ix\lambda}|=e^{-x\operatorname{Im}\lambda}$,
			$$
			|e^{ix\lambda_3}|=e^{-x/h^{1/3}}\quad(x>0),\qquad |e^{ix\lambda_1}|=|e^{ix\lambda_2}|=e^{x/(2h^{1/3})}=e^{-|x|/(2h^{1/3})}\quad(x<0),
			$$
			and by using \eqref{eq:res_formula} and the Leibniz computation \eqref{leibniz}, it follows that
			$$
			|K_{n,h}(x)|\le C_{n,h}(1+|x|)^{n-1}e^{-|x|/(2h^{1/3})},\qquad x\ne0 .
			$$
			Continuity on $\R$ follows from $(1-ih\xi^3)^{-n}\in L^1(\R)$ and dominated convergence in \eqref{formulageneral}. Hence $K_{n,h}\in L^1(\R)$.  For the mass, note that $m_n(\xi):=(1-ih\xi^3)^{-n}\in L^1(\R)$ and $K_{n,h}=\mathcal F^{-1}m_n\in L^1(\R)$, so the Fourier inversion theorem gives $\widehat K_{n,h}=m_n$ almost everywhere, hence everywhere because both sides are continuous. Evaluating at $\xi=0$,
			$$
			\int_{\R}K_{n,h}(x)\,dx=\int_{\R}e^{-i\cdot0\cdot x}K_{n,h}(x)\,dx=\widehat K_{n,h}(0)=m_n(0)=1 .
			$$}
		
		The convolution identity follows by multiplying the Fourier multipliers and using injectivity of the Fourier transform on $L^1$. Indeed, 	{\color{blue} by Young's inequality $K_{n,h}*K_{m,h}\in L^1(\R)$, and
			$$
			\widehat{K_{n,h}*K_{m,h}}(\xi)=\widehat K_{n,h}(\xi)\,\widehat K_{m,h}(\xi)=(1-ih\xi^3)^{-n}(1-ih\xi^3)^{-m}=(1-ih\xi^3)^{-(n+m)}=\widehat K_{n+m,h}(\xi).
			$$
			Two $L^1$ functions with the same Fourier transform coincide, so $K_{n,h}*K_{m,h}=K_{n+m,h}$.} Finally, in Fourier variables, $ih\xi^3(1-ih\xi^3)^{-n}=(1-ih\xi^3)^{-n}-(1-ih\xi^3)^{-(n-1)}$, which gives (ii) in $\mathcal S'(\R)$ (with $K_{0,h}=\delta_0$), and as an equality of continuous functions with $K_{n,h}\in C^3(\R)$ for $n\ge 2$ since $\xi^r(1-ih\xi^3)^{-n}\in L^1(\R)$ for $0\le r\le 3$.
		
	\end{proof}
	
	\subsection{Gamma--Airy mixture and uniform oscillatory bounds}
	
	{\color{blue} The next lemma is the main identity of the paper: the discrete kernel is an average of continuous Airy kernels $K_t$ with respect to a Gamma density concentrated around $t=nh$. It transfers information from the Airy function to $K_{n,h}$ and gives at once the sharp $L^\infty$ decay. For the generator $A$ of a bounded $C_0$-semigroup the operator identity $(I-hA)^{-n}=\int_0^\infty\rho_{n,h}(t)e^{tA}\,dt$ is classical \cite{Pazy1983}; it is the case $r(z)=(1-z)^{-1}$ of the representation of $r(hA)^n$ used in \cite{BrennerThomee1979}.}
	
	\begin{lemma}[Gamma--Airy mixture representation]\label{lem:mix}
		For every $n\ge1$ and $h>0$,
		\begin{equation}\label{eq:gammamix}
			K_{n,h}(x)=\int_0^\infty\rho_{n,h}(t)K_t(x)\,dt,\qquad \rho_{n,h}(t)=\frac{t^{n-1}e^{-t/h}}{h^n\Gamma(n)},\qquad K_t(x)=\frac1{(3t)^{1/3}}\Ai\Big(\frac x{(3t)^{1/3}}\Big),
		\end{equation}
		where the integral converges absolutely and uniformly in $x\in\R$. Consequently,
		\begin{equation}\label{eq:sharpLinf}
			\|K_{n,h}\|_\infty \le 3^{-1/3}\|\Ai\|_\infty\,h^{-1/3}\frac{\Gamma(n-1/3)}{\Gamma(n)} \le C h^{-1/3}n^{-1/3}.
		\end{equation}
	\end{lemma}
	\begin{proof}
		{\color{blue} Recall that, for $\operatorname{Re}z>0$, $\displaystyle\int_0^\infty t^{n-1}e^{-zt}\,dt=\Gamma(n)z^{-n}$. If  $z=\frac1h-i\xi^3=\frac{1-ih\xi^3}{h}$, then $(1-ih\xi^3)^{-n}=\displaystyle\int_0^\infty\rho_{n,h}(t)e^{it\xi^3}\,dt$.}
		For $\epsilon>0$, set $K_{n,h}^\epsilon(x)=\frac1{2\pi}\displaystyle\int_{\R}e^{ix\xi-\epsilon\xi^2}(1-ih\xi^3)^{-n}\,d\xi$. {\color{blue}Since} $\displaystyle\int_0^\infty\int_{\R}\rho_{n,h}(t)e^{-\epsilon\xi^2}\,d\xi\,dt{\color{blue} =\sqrt{\pi/\epsilon}}<\infty$, Fubini's theorem gives $K_{n,h}^\epsilon(x)=\displaystyle\int_0^\infty\rho_{n,h}(t)K_t^\epsilon(x)\,dt$, where $K_t^\epsilon(x)=\frac1{2\pi}\displaystyle\int_{\R}e^{ix\xi+it\xi^3-\epsilon\xi^2}\,d\xi$. {\color{blue} Indeed,
			$$
			\int_0^\infty\rho_{n,h}(t)e^{it\xi^3}\,dt=\frac1{h^n\Gamma(n)}\int_0^\infty t^{n-1}e^{-(\frac1h-i\xi^3)t}\,dt=\frac1{h^n\Gamma(n)}\,\Gamma(n)\,\frac{h^n}{(1-ih\xi^3)^n},
			$$
			and therefore
			$$
			K_{n,h}^\epsilon(x)=\frac1{2\pi}\int_{\R}e^{ix\xi-\epsilon\xi^2}\Big(\int_0^\infty\rho_{n,h}(t)e^{it\xi^3}\,dt\Big)d\xi
			=\int_0^\infty\rho_{n,h}(t)\Big(\frac1{2\pi}\int_{\R}e^{ix\xi+it\xi^3-\epsilon\xi^2}\,d\xi\Big)dt .
			$$
            As $\epsilon\to0^+$, $K_{n,h}^\epsilon(x)\to K_{n,h}(x)$ by dominated convergence, because $|e^{ix\xi-\epsilon\xi^2}(1-ih\xi^3)^{-n}|\le(1+h^2\xi^6)^{-n/2}\in L^1(\R)$.}
		{\color{blue} We have $\widehat{K_t}(\xi)=e^{it\xi^3}$ and $e^{-\epsilon\xi^2}=\widehat{G_\epsilon}(\xi)$ with $G_\epsilon(x)=(4\pi\epsilon)^{-1/2}e^{-x^2/(4\epsilon)}$, $\|G_\epsilon\|_1=1$, so
			$$
			K_t^\epsilon=K_t*G_\epsilon,\qquad \|K_t^\epsilon\|_\infty\le\|K_t\|_\infty\|G_\epsilon\|_1=(3t)^{-1/3}\|\Ai\|_\infty .
			$$
			Since $K_t$ is bounded and continuous, $K_t*G_\epsilon\to K_t$ pointwise as $\epsilon\to0^+$.}
		The approximate-identity property gives local uniform convergence to $K_t$; in particular, $\sup_{x\in\R,\epsilon\in(0,1)}|K_t^\epsilon(x)|\le C t^{-1/3}$ and $K_t^\epsilon(x)\to K_t(x)$ as $\epsilon\to 0^+$. {\color{blue} Note that 
			$$
			\int_0^\infty\rho_{n,h}(t)t^{-a}\,dt=\frac{h^{n-a}}{h^n\Gamma(n)}\int_0^\infty s^{n-a-1}e^{-s}\,ds=h^{-a}\frac{\Gamma(n-a)}{\Gamma(n)}, \qquad\text{for every $n\ge1$ and $a<n$.}
			$$}
		Thus,  $\displaystyle\int_0^\infty\rho_{n,h}(t)t^{-1/3}\,dt=h^{-1/3}\Gamma(n-1/3)/\Gamma(n)<\infty$ for all $n\ge 1$
		and dominated convergence yields \eqref{eq:gammamix} and \eqref{eq:sharpLinf}. {\color{blue} More precisely, $|\rho_{n,h}(t)K_t^\epsilon(x)|\le C\rho_{n,h}(t)t^{-1/3}$, which is integrable and independent of $x$ and $\epsilon$. Letting $\epsilon\to0^+$ in the identity for $K_{n,h}^\epsilon$ gives \eqref{eq:gammamix}, and then
			$$
			|K_{n,h}(x)|\le\int_0^\infty\rho_{n,h}(t)(3t)^{-1/3}\|\Ai\|_\infty\,dt=3^{-1/3}\|\Ai\|_\infty\,h^{-1/3}\frac{\Gamma(n-1/3)}{\Gamma(n)} .
			$$
			The last inequality in \eqref{eq:sharpLinf} is $\Gamma(n-a)/\Gamma(n)\le C_an^{-a}$ for fixed $0<a<1$ (Stirling's formula).}
	\end{proof}
	
	{\color{blue} From now on we write $\rho_n:=\rho_{n,1}$, that is, $\rho_n(t)=t^{n-1}e^{-t}/\Gamma(n)$.}
	
	We use the Gamma--Airy representation to control oscillations without treating the moving frequency $n^{-1/6}$ as a fixed-frequency exponential cutoff. The symbol estimates used below are recorded in Appendix~\ref{app:airy}.
	
	{\color{blue} Lemma~\ref{lem:vdC} gives pointwise bounds for $K_n$ and $K'_n$ on the whole line, in three regions: exponential decay for $x>0$, Airy-size bounds in the core $-n^{1/3}\le x\le0$, and oscillatory decay with the dissipative factor $(1+|x|^{3/2}/n)^{-N}$ for $x\le-n^{1/3}$. These bounds are the input for the sharp exponent $\sigma_*(p)$ in Theorem~\ref{bounds} and for all the error terms of Section~\ref{sec:sharp}.}

	\begin{lemma}[Global contour and Gamma--Airy bounds]
		\label{lem:vdC}
		Let
		$$
		K_n(x)=\frac1{2\pi}\int_{\mathbb R}
		e^{ix\xi}(1-i\xi^3)^{-n}\,d\xi,
		\qquad n\ge1.
		$$
		There exist absolute constants $C,c>0$, independent
		of $n$, such that the following estimates hold:
		\begin{enumerate}[label=\textnormal{(\roman*)}]
			\item For every $x>0$ and $k\in\{0,1\}$,
			\begin{equation}\label{eq:vdC_pos}
				|\partial_x^kK_n(x)|
				\le
				C n^{-(k+1)/3}
				e^{-cx/n^{1/3}}.
			\end{equation}
			
			\item For every $-n^{1/3}\le x\le0$,
			$$
			|K_n(x)|\le Cn^{-1/3},
			\qquad
			|\partial_xK_n(x)|\le Cn^{-2/3}.
			$$
			
			\item For every integer $N\ge0$, there exists
			$C_N>0$, depending only on $N$, such that for every
			$n\ge1$ and $x\le -n^{1/3}$,
			\begin{align}
				|K_n(x)|
				&\le
				C_N n^{-1/4}|x|^{-1/4}
				\left(1+\frac{|x|^{3/2}}{n}\right)^{-N},
				\label{eq:vdC_neg}\\
				|\partial_xK_n(x)|
				&\le
				C_N n^{-3/4}|x|^{1/4}
				\left(1+\frac{|x|^{3/2}}{n}\right)^{-N}.
				\label{eq:vdC_der}
			\end{align}
		\end{enumerate}
		
		The constants $C,c$ in \textnormal{(i)} and
		\textnormal{(ii)} do not depend on $N$.
		The constants $C_N$ in \textnormal{(iii)} are
		independent of $n$ and $x$.
		
		In particular, there exists an absolute constant
		$C>0$ such that
		$$
		\|\partial_xK_n\|_{L^\infty(\mathbb R)}
		\le Cn^{-7/12},
		\qquad n\ge1.
		$$
	\end{lemma}

	\begin{proof}
		For (i), fix $n\ge1$, $x>0$, and $k\in\{0,1\}$.
			Set $\eta=\tfrac12n^{-1/3}$. We shift the line of
			integration from $\mathbb R$ to $\mathbb R+i\eta$,
			parametrized by $\xi=u+i\eta$, $u\in\mathbb R$.
			This shift crosses no pole: the only pole of the
			multiplier in the upper half-plane is at $\xi=i$,
			whereas $0<\eta\le1/2$.
		Indeed, note that  {\color{blue}
			$$
			\partial_x^kK_n(x)=\frac1{2\pi}\int_{\R}F(\xi)\,d\xi,
			\qquad F(\xi)=(i\xi)^ke^{ix\xi}(1-i\xi^3)^{-n}
			=O(|\xi|^{k-3n}),\qquad 3n-k\ge2.
			$$ By Cauchy's theorem on the rectangle with vertices $-R$, $R$, $R+i\eta$, $-R+i\eta$,
			$$
			\int_{-R}^{R}F(u)\,du=\int_{-R}^{R}F(u+i\eta)\,du-i\int_0^\eta F(R+is)\,ds+i\int_0^\eta F(-R+is)\,ds .
			$$
			On the vertical sides $|e^{ix(\pm R+is)}|=e^{-xs}\le1$ (here $x>0$, $s\ge0$) and $|F(\pm R+is)|\le C_nR^{k-3n}$, so the last two integrals tend to $0$ as $R\to\infty$. On the upper side $e^{ix(u+i\eta)}=e^{-x\eta}e^{ixu}$: the shift produces the exponential factor $e^{-x\eta}$.}

		Put $a=1-\eta^3$ and $b=3\eta$. Then
		$$
		|1-i(u+i\eta)^3|
		\ge \operatorname{Re}(1-i(u+i\eta)^3)
		=a+bu^2.
		$$

		The contour shift gives, for $x>0$ and $k\in\{0,1\}$,
		$$
		\partial_x^kK_n(x)
		=
		\frac{e^{-x\eta}}{2\pi}
		\int_{\R}
		e^{ixu}(i(u+i\eta))^k
		(1-i(u+i\eta)^3)^{-n}\,du.
		$$
		Taking absolute values and using the preceding
		lower bound for the denominator, we obtain
		$$
		|\partial_x^kK_n(x)|
		\le
		\frac{e^{-x\eta}}{2\pi}
		\int_{\R}|u+i\eta|^k(a+bu^2)^{-n}\,du.
		$$
		
		For $n\ge2$, define
		$$
		I_j:=\int_{\R}|u|^j(a+bu^2)^{-n}\,du,
		\qquad j=0,1.
		$$
		The integral in the preceding estimate equals
		$I_0$ when $k=0$ and is bounded by $I_1+\eta I_0$
		when $k=1$, since $|u+i\eta|\le|u|+\eta$.
		
		The substitution $v=(b/a)^{1/2}u$, followed by
		$s=v^2$ and the beta integral, yields
		\begin{align*}
			I_j
			&\color{blue}=2\int_0^\infty\frac{u^j\,du}{(a+bu^2)^{n}}=2a^{-n}\Big(\frac ab\Big)^{\frac{j+1}2}\int_0^\infty\frac{v^j\,dv}{(1+v^2)^n}
			=a^{-n}\Big(\frac ab\Big)^{\frac{j+1}2}\int_0^\infty\frac{s^{\frac{j+1}2-1}}{(1+s)^n}\,ds \\
			&=
			a^{-n+(j+1)/2}b^{-(j+1)/2}
			\mathbf B\left(\frac{j+1}{2},
			n-\frac{j+1}{2}\right).
		\end{align*}
		{\color{blue}  For $j=1$ the previous identity requires that $n\ge2$.}
		Set $q=(j+1)/2\in\{1/2,1\}$. Since $a=1-1/(8n)$ {\color{blue} and  $-\log(1-y)\le\frac y{1-y}$ for $0<y<1$, we have $$a^{-n}=\exp\big(-n\log(1-\tfrac1{8n})\big)\le\exp\big(\tfrac{1}{8-1/n}\big)\le e^{1/7}.$$ Here $b=3\eta=\frac32n^{-1/3}$. This explains the choice $\eta\sim n^{-1/3}$: it is the largest shift for which $(1-\eta^3)^{-n}$ remains bounded. Thus} 		the factor $a^{-n}$ is uniformly bounded and
		$a^q\le1$. Moreover,
		$$
		b^{-q}=\left(\frac32\right)^{-q}n^{q/3}.
		$$
		The Gamma--Beta identity and Stirling's formula yield
		$$
		\mathbf B(q,n-q)
		=
		\Gamma(q)\frac{\Gamma(n-q)}{\Gamma(n)}
		\sim\Gamma(q)n^{-q}.
		$$
		Thus, after increasing the constant to include the
		finitely many initial values, we have
		$\mathbf B(q,n-q)\le Cn^{-q}$ for every $n\ge2$,
		with a common constant for $q=1/2$ and $q=1$. 	Consequently,
		$$
		I_j
		\le Cn^{(j+1)/6}n^{-(j+1)/2}
		= Cn^{-(j+1)/3},
		\qquad j=0,1.
		$$
		
		Using $\eta=\tfrac12n^{-1/3}$, we conclude that
		$$
		|K_n(x)|
		\le \frac{e^{-x\eta}}{2\pi}I_0
		\le Cn^{-1/3}e^{-x/(2n^{1/3})},
		$$
		and
		$$
		|K_n'(x)|
		\le \frac{e^{-x\eta}}{2\pi}(I_1+\eta I_0)
		\le Cn^{-2/3}e^{-x/(2n^{1/3})}.
		$$
		{\color{blue} Here $I_1+\eta I_0\le Cn^{-2/3}+\frac12n^{-1/3}\cdot Cn^{-1/3}$.}
		This proves (i) for $n\ge2$, with $c=1/2$. 	For $n=1$ and $x>0$, the explicit formula
		$K_1(x)=\frac13e^{-x}$ gives the same estimates,
		after increasing $C$ if necessary.
		{\color{blue} Indeed, $|K_1(x)|=|K_1'(x)|=\frac13e^{-x}\le\frac13e^{-x/2}$ for $x>0$.}

		\vglue 0.2cm
		Let $x\le0$.  {\color{blue} Recall that $|K_t(x)|\le(3t)^{-1/3}\|\Ai\|_\infty$ and that $\int_0^\infty\rho_n(t)t^{-a}\,dt=\Gamma(n-a)/\Gamma(n)$ for $a<n$. Hence}  the Gamma--Airy representation and
		boundedness of $\Ai$ give
		$$
		|K_n(x)|
		\le C\int_0^\infty \rho_n(t)t^{-1/3}\,dt
		=
		C\frac{\Gamma(n-1/3)}{\Gamma(n)}
		\le Cn^{-1/3}.
		$$
		
		Moreover, using
		$|\Ai'(-z)|\le C(1+z)^{1/4}$ and
		$(1+z)^{1/4}\le1+z^{1/4}$, we obtain
		$$
		\left|
		(3t)^{-2/3}\Ai'\left(\frac{x}{(3t)^{1/3}}\right)
		\right|
		\le C\left(t^{-2/3}+|x|^{1/4}t^{-3/4}\right).
		$$
		On each compact interval of $x\le0$, the right-hand
		side is integrable against $\rho_n(t)\,dt$ for
		every $n\ge1$. Thus differentiation under the
		integral is justified, and
		$$
		|K_n'(x)|
		\le C\left[
		\frac{\Gamma(n-2/3)}{\Gamma(n)}
		+
		|x|^{1/4}\frac{\Gamma(n-3/4)}{\Gamma(n)}
		\right]
		\le C\left(n^{-2/3}+|x|^{1/4}n^{-3/4}\right).
		$$
		Here we used
		$\Gamma(n-a)/\Gamma(n)\le C_a n^{-a}$
		for fixed $0<a<1$ and all $n\ge1$. 	Consequently, for $-n^{1/3}\le x\le0$,
		$$
		|K_n(x)|\le Cn^{-1/3},
		\qquad
		|\partial_xK_n(x)|\le Cn^{-2/3},
		$$
		which proves (ii).\footnote{{\color{blue} Here we used that $|x|^{1/4}n^{-3/4}\le n^{\frac1{12}-\frac34}=n^{-2/3}$ for $|x|\le n^{1/3}$.}}
		\vglue 0.2cm
		Moreover, using $|\Ai(-z)|\le Cz^{-1/4}$ for $z>0$,
		we obtain, for $x\le-n^{1/3}$,
		$$
		|K_n(x)|\le Cn^{-1/4}|x|^{-1/4},
		\qquad
		|\partial_xK_n(x)|
		\le Cn^{-3/4}|x|^{1/4}.
		$$
		These are the estimates in (iii) with $N=0$.
		{\color{blue} Indeed, for $x<0$ and $z=|x|/(3t)^{1/3}$,
			$$
			|K_t(x)|\le C(3t)^{-1/3}z^{-1/4}=C(3t)^{-1/3}|x|^{-1/4}(3t)^{1/12}=C|x|^{-1/4}(3t)^{-1/4},
			$$
			so $|K_n(x)|\le C|x|^{-1/4}\,\Gamma(n-\frac14)/\Gamma(n)\le C|x|^{-1/4}n^{-1/4}$. For the derivative, $n^{-2/3}=n^{1/12}n^{-3/4}\le|x|^{1/4}n^{-3/4}$ when $|x|\ge n^{1/3}$.}
		On the interval
		$$
		-4n^{1/3}\le x\le-n^{1/3},
		$$
		we have
		$$
		1+\frac{|x|^{3/2}}n
		\le1+8n^{-1/2}\le9.
		$$
		{\color{blue} since $|x|^{3/2}\le(4n^{1/3})^{3/2}=8n^{1/2}$.}
		Thus the estimates in (iii) hold on this interval
		after increasing the constant by a factor $9^N$.
		
		It remains to prove (iii) for $N\ge1$ and
		$x\le-4n^{1/3}$. Fix $N$ and initially take $n$
		sufficiently large in terms of $N$.
		
		Choose a fixed smooth function $\chi:[0,\infty)\to[0,1]$
		equal to one on $[0,1/24]$ and zero on
		$[1/12,\infty)$. Split the Gamma--Airy mixture using
		$$
		1=\chi(t/|x|^3)+\bigl(1-\chi(t/|x|^3)\bigr).
		$$
		On the support of the first term,
		$$
		t\le |x|^3/12,
		\qquad
		z:=\frac{|x|}{(3t)^{1/3}}\ge4^{1/3}>1.
		$$
		{\color{blue} because $z^3=|x|^3/(3t)\ge|x|^3/(|x|^3/4)=4$.}
		Thus the exact Airy symbol representations in
		Appendix~\ref{app:airy} apply.
		After differentiating the Gamma--Airy mixture,
		the cutoff contribution to $\partial_x^kK_n(x)$ is
		$$
		J_{k,\chi}(x)
		:=
		\int_0^\infty
		\rho_n(t)(3t)^{-(k+1)/3}
		\Ai^{(k)}(-z)\chi(t/|x|^3)\,dt,
		\qquad k=0,1.
		$$
		Here the cutoff is inserted after differentiation,
		so no spatial derivatives of $\chi$ occur.
		
		The exact symbol representations in
		Appendix~\ref{app:airy} give
		$$
		\Ai^{(k)}(-z)
		=
		z^{\beta_k}
		\sum_{\pm}e^{\pm i\phi(z)}b_{k,\pm}(z),
		\qquad
		\phi(z)=\frac23z^{3/2},
		$$
		where $\beta_0=-1/4$ and $\beta_1=1/4$.
		The prefactors simplify as
		$$
		(3t)^{-1/3}z^{-1/4}
		=
		3^{-1/4}|x|^{-1/4}t^{-1/4},
		\qquad
		(3t)^{-2/3}z^{1/4}
		=
		3^{-3/4}|x|^{1/4}t^{-3/4},
		$$
		while the phase satisfies
		$$
		\phi(z)
		=
		\frac2{3\sqrt3}|x|^{3/2}t^{-1/2}
		=
		\lambda t^{-1/2},
		\qquad
		\lambda:=\frac2{3\sqrt3}|x|^{3/2}.
		$$
		{\color{blue} Indeed, $z^{\mp1/4}=|x|^{\mp1/4}(3t)^{\pm1/12}$ and $z^{3/2}=|x|^{3/2}(3t)^{-1/2}$, so that
			$$
			(3t)^{-\frac13+\frac1{12}}=(3t)^{-1/4},\qquad(3t)^{-\frac23-\frac1{12}}=(3t)^{-3/4},\qquad\frac23z^{3/2}=\frac23\cdot\frac{|x|^{3/2}}{\sqrt3\,t^{1/2}} .
			$$}
		Consequently,
		$$
		J_{k,\chi}(x)
		=
		|x|^{\beta_k}\sum_{\pm}
		\int_0^\infty
		\rho_n(t)t^{-\alpha_k}B_{k,\pm}(t,x)
		e^{\pm i\lambda t^{-1/2}}\,dt,
		$$
		with
		$$
		(\alpha_0,\beta_0)=\left(\frac14,-\frac14\right),
		\qquad
		(\alpha_1,\beta_1)=\left(\frac34,\frac14\right),
		$$
		and
		$$
		B_{k,\pm}(t,x)
		=
		3^{-\alpha_k}\chi(t/|x|^3)
		b_{k,\pm}\left(\frac{|x|}{(3t)^{1/3}}\right).
		$$
		
		The symbol bounds and the identity
		$t\,\partial_t z=-z/3$ imply
		$$
		|\partial_t^rB_{k,\pm}(t,x)|\le C_rt^{-r}.
		$$
		This also includes derivatives of the cutoff,
		which are supported where $t\asymp|x|^3$.
		{\color{blue} Indeed, $z=|x|(3t)^{-1/3}$ gives $\partial_tz=-\frac z{3t}$, hence
			$$
			t\,\partial_t\big[b_{k,\pm}(z)\big]=-\tfrac13\,z\,b_{k,\pm}'(z),\qquad
			t\,\partial_t\big[\chi(t/|x|^3)\big]=\big(s\chi'(s)\big)\big|_{s=t/|x|^3}.
			$$
			By the symbol bounds $|\partial_z^jb_{k,\pm}(z)|\le C_jz^{-j}$ of Appendix~\ref{app:airy}, the function $zb_{k,\pm}'(z)$ satisfies the same bounds, and $s\chi'(s)$ is again smooth with compact support. Iterating, $|(t\partial_t)^mB_{k,\pm}|\le C_m$ for every $m$, and the claim follows from $t^r\partial_t^r=\prod_{m=0}^{r-1}(t\partial_t-m)$.}
		
		We next estimate these oscillatory integrals.
		Fix one sign, write
		$$
		f(t)=\rho_n(t)t^{-\alpha_k}B_{k,\pm}(t,x),
		\qquad
		Df=\partial_t(t^{3/2}f),
		$$
		and use
		$$
		e^{\pm i\lambda t^{-1/2}}
		=
		\frac{\mp2t^{3/2}}{i\lambda}
		\partial_t e^{\pm i\lambda t^{-1/2}}.
		$$
		{\color{blue} This holds because $\partial_te^{\pm i\lambda t^{-1/2}}=\mp\frac{i\lambda}2t^{-3/2}e^{\pm i\lambda t^{-1/2}}$; the phase $\lambda t^{-1/2}$ has no stationary point in the mixture variable $t$. One integration by parts gives
			$$
			\int_0^\infty f(t)e^{\pm i\lambda t^{-1/2}}\,dt=\mp\frac{2}{i\lambda}\int_0^\infty t^{3/2}f(t)\,\partial_te^{\pm i\lambda t^{-1/2}}\,dt
			=\pm\frac2{i\lambda}\int_0^\infty Df(t)\,e^{\pm i\lambda t^{-1/2}}\,dt ,
			$$
			and $N$ iterations produce the factor $(2/\lambda)^N$.}
		After $N$ integrations by parts,
		$$
		\left|\int_0^\infty
		f(t)e^{\pm i\lambda t^{-1/2}}\,dt\right|
		\le C_N\lambda^{-N}\int_0^\infty|D^Nf(t)|\,dt.
		$$
		Indeed, repeated application of the product rule gives
		$$
		D^rf=\sum_{j=0}^r a_{r,j}(t,x)\rho_n^{(j)}(t),
		\qquad
		|\partial_t^\ell a_{r,j}(t,x)|
		\le C_{r,\ell}t^{r/2+j-\alpha_k-\ell}.
		$$
		These bounds follow inductively from
		$a_{0,0}=t^{-\alpha_k}B_{k,\pm}$ and
		$$
		a_{r+1,j}
		=
		\partial_t(t^{3/2}a_{r,j})
		+t^{3/2}a_{r,j-1},
		$$
		with out-of-range coefficients set equal to zero.
		{\color{blue} Indeed, $D\big(a\,\rho_n^{(j)}\big)=\partial_t(t^{3/2}a)\,\rho_n^{(j)}+t^{3/2}a\,\rho_n^{(j+1)}$, and the exponents match: if $|\partial_t^\ell a_{r,j}|\le Ct^{r/2+j-\alpha_k-\ell}$, then
			$$
			\partial_t(t^{3/2}a_{r,j})=O\big(t^{\frac32+\frac r2+j-\alpha_k-1}\big),\qquad t^{3/2}a_{r,j-1}=O\big(t^{\frac32+\frac r2+(j-1)-\alpha_k}\big),
			$$
			and both are $O\big(t^{\frac{r+1}2+j-\alpha_k}\big)$. The case $r=0$ is $|\partial_t^\ell(t^{-\alpha_k}B_{k,\pm})|\le C_\ell t^{-\alpha_k-\ell}$.}
		
		The integrations by parts have no boundary
		contributions. At infinity this follows from the
		cutoff. At zero,
		$\rho_n^{(j)}(t)=O_{n,j}(t^{n-1-j})$ {\color{blue}and each term of $t^{3/2}D^rf$ is $t^{3/2}a_{r,j}\,\rho_n^{(j)}=O\big(t^{\frac32+\frac r2+j-\alpha_k}\,t^{n-1-j}\big)$}, so
		$$
		t^{3/2}D^rf(t)
		=
		O_{n,r}(t^{n+1/2+r/2-\alpha_k})
		\longrightarrow0,
		$$
		since $n\ge1$ and $\alpha_k\le3/4$. 		Applying Lemma~\ref{lem:gamma_weighted} with
$d=N/2+j-\alpha_k$, we obtain
$$
\int_0^\infty
t^{N/2+j-\alpha_k}|\rho_n^{(j)}(t)|\,dt
\le C_N n^{N/2+j/2-\alpha_k}
\le C_N n^{N-\alpha_k},
\qquad 0\le j\le N.
$$
Since $N$ is fixed and there are only finitely many
choices of $(j,k)$, a single threshold $n_0(N)$
and a common constant $C_N$ suffice.
Substituting this bound into the preceding
integration-by-parts estimate and restoring the
factor $|x|^{\beta_k}$, we obtain
$$
|J_{k,\chi}(x)|
\le C_N |x|^{\beta_k}|x|^{-3N/2}n^{N-\alpha_k}
=
C_N |x|^{\beta_k}n^{-\alpha_k}
\left(\frac{n}{|x|^{3/2}}\right)^N.
$$
		For the complementary cutoff contribution,
		$$
		t\ge R:=|x|^3/24\ge(8/3)n.
		$$
		{\color{blue} Here $1-\chi(t/|x|^3)$ vanishes for $t\le|x|^3/24$, and $|x|\ge4n^{1/3}$ gives $|x|^3\ge64n$, so $R\ge\frac{64}{24}n=\frac83n$.}
		For fixed $d$, the weighted Gamma-tail bound is
		$$
		\int_R^\infty t^d\rho_n(t)\,dt
		\le C_dn^de^{-cR}.
		$$
		It follows, for example, by multiplying the
		integrand by $e^{t/4-R/4}$ and using the Gamma
		moment formula. {\color{blue} Indeed, since $e^{(t-R)/4}\ge1$ for $t\ge R$,
			$$
			\int_R^\infty t^d\rho_n(t)\,dt\le e^{-R/4}\int_0^\infty t^de^{t/4}\rho_n(t)\,dt=\frac{e^{-R/4}}{\Gamma(n)}\int_0^\infty t^{n+d-1}e^{-3t/4}\,dt=e^{-R/4}\Big(\frac43\Big)^{n+d}\frac{\Gamma(n+d)}{\Gamma(n)} ,
			$$
			and $n\le\frac38R$ gives $\big(\frac43\big)^n\le e^{\frac38\log(\frac43)R}$. Thus the bound holds with $c=\frac14-\frac38\log\frac43\approx0.142>0$.}
		The nonoscillatory Airy bounds
		therefore give
		$$
		|J_{0,\mathrm{comp}}|
		\le C|x|^{-1/4}n^{-1/4}e^{-c|x|^3},
		$$
		and
		$$
		|J_{1,\mathrm{comp}}|
		\le
		C\left(n^{-2/3}+|x|^{1/4}n^{-3/4}\right)e^{-c|x|^3}
		\le C|x|^{1/4}n^{-3/4}e^{-c|x|^3}.
		$$
		{\color{blue} Here we used $|K_t(x)|\le C|x|^{-1/4}t^{-1/4}$ and $|\partial_xK_t(x)|\le C(t^{-2/3}+|x|^{1/4}t^{-3/4})$, the tail bound with $d=-\frac14,-\frac23,-\frac34$, and $e^{-cR}=e^{-c|x|^3/24}$ (renaming $c$).}
		Since
		$$
		e^{-c|x|^3}
		\le C_N\left(\frac n{|x|^{3/2}}\right)^N,
		$$
		{\color{blue} (because $n\ge1$ and $\sup_{r>0}r^{3N/2}e^{-cr^3}<\infty$)}
		the complementary term satisfies the same bound
		as the cutoff term.
		
		Combining this result with the estimate for $N=0$
		and using
		$$
		\min\{1,s^{-N}\}\le2^N(1+s)^{-N},
		\qquad s>0,
		$$
		{\color{blue} (with $s=|x|^{3/2}/n$: if $s\le1$ then $(1+s)^N\le2^N$, and if $s\ge1$ then $(1+s)^N\le(2s)^N$)}
		we obtain
		$$
		|\partial_x^kK_n(x)|
		\le
		C_N|x|^{\beta_k}n^{-\alpha_k}
		\left(1+\frac{|x|^{3/2}}n\right)^{-N}.
		$$
		This proves the required estimates for sufficiently
		large $n$. For fixed $N$, the remaining values of
		$n$ form a finite set. The residue formulas yield
		$$
		|\partial_x^kK_n(x)|
		\le A_n(1+|x|)^{n-1}e^{x/2},
		\qquad x<0,\quad k=0,1.
		$$
		{\color{blue} (by \eqref{eq:res_formula} and \eqref{leibniz} with $h=1$, where $|e^{ix\lambda_1}|=|e^{ix\lambda_2}|=e^{x/2}$).}
		Exponential decay dominates every fixed polynomial,
		so these finitely many cases are included by
		increasing $C_N$. Together with the intermediate
		interval treated earlier, this proves (iii).
		
		Finally, choose $N=1$ and set $y=|x|/n^{2/3}$.
		For $x\le-n^{1/3}$,
		$$
		|K_n'(x)|
		\le C_1n^{-7/12}
		\frac{y^{1/4}}{1+y^{3/2}}
		\le Cn^{-7/12}.
		$$
		{\color{blue} Indeed, $|x|^{1/4}=y^{1/4}n^{1/6}$ and $|x|^{3/2}/n=y^{3/2}$, so $n^{-3/4}|x|^{1/4}=n^{-7/12}y^{1/4}$, and $\sup_{y>0}\frac{y^{1/4}}{1+y^{3/2}}<\infty$.}
		On the positive half-line and in the core region,
		the previous estimates give
		$|K_n'(x)|\le Cn^{-2/3}\le Cn^{-7/12}$.
		Hence
		$$
		\|K_n'\|_{L^\infty(\R)}\le Cn^{-7/12}.
		$$
		This completes the proof.
	\end{proof}

	\subsection{Full $L^p$ estimates for the kernel and its derivatives}
	
	{\color{blue} We now prove Theorem~\ref{bounds}. The argument combines four ingredients: absolute Fourier integrals for the $L^\infty$ bounds (Step~1), exact Plancherel--Beta identities in $L^2$ (Step~2), the Carlson--Beurling inequality of Lemma~\ref{lem:weightedL2} at $p=1$ (Step~3), and interpolation together with the pointwise bounds of Lemma~\ref{lem:vdC} for $p>2$ (Steps~4 and~5).}

	\begin{proof}[{\color{blue}\normalfont\bfseries Proof of Theorem~\ref{bounds}}]
		\textbf{Step 1: Absolute Fourier integrals for $L^\infty$.}
		For $k\in\mathbb N_0$ and $n>(k+1)/3$, $(i\xi)^k(1-ih\xi^3)^{-n}\in L^1(\R)$ and substituting $s=h^2\xi^6$ gives
		\begin{equation}\label{eq:basic-beta}
			\begin{aligned}
				\|\partial_x^kK_{n,h}\|_\infty
				&\le\frac1{2\pi}\int_{\R}|\xi|^k(1+h^2\xi^6)^{-n/2}\,d\xi
				=\frac{h^{-(k+1)/3}}{6\pi}
				\mathbf B\left(\frac{k+1}{6},\frac n2-\frac{k+1}{6}\right)\\
				&\le C_k h^{-(k+1)/3}n^{-(k+1)/6}.
			\end{aligned}
		\end{equation}
		{\color{blue} Indeed, $|(i\xi)^k(1-ih\xi^3)^{-n}|=|\xi|^k(1+h^2\xi^6)^{-n/2}$ and, with $s=h^2\xi^6$, that is, $\xi=h^{-1/3}s^{1/6}$ and $d\xi=\frac16h^{-1/3}s^{-5/6}\,ds$,
			$$
			\frac1{2\pi}\int_{\R}\frac{|\xi|^k\,d\xi}{(1+h^2\xi^6)^{n/2}}=\frac1\pi\int_0^\infty\frac{\xi^k\,d\xi}{(1+h^2\xi^6)^{n/2}}
			=\frac{h^{-(k+1)/3}}{6\pi}\int_0^\infty\frac{s^{\frac{k+1}6-1}}{(1+s)^{n/2}}\,ds ,
			$$
			which is $\mathbf B(x,y)$ with $x=\frac{k+1}6$ and $x+y=\frac n2$; it converges if and only if $n>\frac{k+1}3$. The last inequality is \ref{B2}.}
		Combined with Lemma~\ref{lem:mix} and the
		$L^\infty$ derivative estimate in
		Lemma~\ref{lem:vdC}, these bounds prove
		(i), (iii), and (v). {\color{blue} More precisely: for $k=0$, \eqref{eq:basic-beta} gives the explicit bound in (i) but only the rate $n^{-1/6}$, and the rate $n^{-1/3}$ is \eqref{eq:sharpLinf}. For $k=1$ ($n\ge1$), \eqref{eq:basic-beta} gives the explicit bound in (iii) with the rate $n^{-1/3}$, and the rate $n^{-7/12}$ follows from Lemma~\ref{lem:vdC} and the scaling $\partial_xK_{n,h}(x)=h^{-2/3}K_n'(x/h^{1/3})$. For $k=3$, the condition $n>\frac43$ means $n\ge2$ and \eqref{eq:basic-beta} is exactly (v), since $\frac{k+1}6=\frac23$. The absolute Fourier integral discards the oscillation of the multiplier, which is why it is not sharp for $k=0,1$.}

		\medskip\noindent\textbf{Step 2: Exact Plancherel identities in $L^2$.}
		For $k\in\mathbb N_0$ and $n>(2k+1)/6$, Plancherel's theorem and $s=h^2\xi^6$ yield
		\begin{multline}\label{eq:L2step}
			\|\partial_x^kK_{n,h}\|_2^2
			=\frac1{2\pi}\int_{\R}|\xi|^{2k}(1+h^2\xi^6)^{-n}\,d\xi
			=\color{blue}\frac1\pi\int_0^\infty\frac{\xi^{2k}\,d\xi}{(1+h^2\xi^6)^{n}} 
			=\frac{h^{-(2k+1)/3}}{6\pi}\int_0^\infty\frac{s^{\frac{2k+1}6-1}}{(1+s)^{n}}\,ds \\
			=\frac{h^{-(2k+1)/3}}{6\pi}
			\mathbf B\left(\frac{2k+1}{6},n-\frac{2k+1}{6}\right)
			\le C_k^2 h^{-\frac{2k+1}3}n^{-\frac{2k+1}6}.
		\end{multline}

		\medskip\noindent\textbf{Step 3: Weighted-$L^2$ Carlson--Beurling estimate at $p=1$.}
		Set $h=1$, $v=\partial_x^kK_n$, and $m_k(\xi)=(i\xi)^k(1-i\xi^3)^{-n}$. Assuming $n>(k+1)/3$, we compute
		\begin{equation}\label{eq:multder}
			m_k'(\xi)=i^k k\xi^{k-1}(1-i\xi^3)^{-n}
			+3i^{k+1}n\xi^{k+2}(1-i\xi^3)^{-n-1},
		\end{equation}
		where the first term is zero for $k=0$. Let us verify the $L^2$ integrability of both terms in \eqref{eq:multder}:
		\begin{itemize}
			\item For $k\ge 1$, the first term has modulus $k|\xi|^{k-1}(1+\xi^6)^{-n/2}$, which is locally bounded at $\xi=0$ and decays like $|\xi|^{k-1-3n}$ as $|\xi|\to\infty$. Since $n>(k+1)/3 > (2k-1)/6$, its $L^2$ norm squared equals $\frac{k^2}{3}\mathbf B(\frac{2k-1}{6}, n-\frac{2k-1}{6})\le C_k^2 n^{-(2k-1)/6}$.
			\item The second term has modulus $3n|\xi|^{k+2}(1+\xi^6)^{-(n+1)/2}$. It belongs to $L^2(\R)$ whenever $n+1>(2k+5)/6$, i.e., $n>(2k-1)/6$, which follows from $n>(k+1)/3>(2k-1)/6$ for every $k\ge0$. Its $L^2$ norm is bounded by $3n\big[\frac13\mathbf B(\frac{2k+5}{6},n+1-\frac{2k+5}{6})\big]^{1/2} \le C_k n(n+1)^{-(2k+5)/12}\le C_k n^{(7-2k)/12}$.
		\end{itemize}
		{\color{blue} Both norms follow from the substitution $s=\xi^6$,
			$$
			\int_{\R}\frac{|\xi|^{a}\,d\xi}{(1+\xi^6)^{b}}=\frac13\int_0^\infty\frac{s^{\frac{a+1}6-1}}{(1+s)^b}\,ds=\frac13\,\mathbf B\Big(\frac{a+1}6,\,b-\frac{a+1}6\Big),\qquad -1<a<6b-1,
			$$
			with $(a,b)=(2k-2,n)$ and $(a,b)=(2k+4,n+1)$, and from \ref{B2}.}
		From the fact that $m_k,m_k'\in L^2(\mathbb R)$, the distributional
		identity
		$$
		xv=\mathcal F^{-1}(i m_k')
		$$
		shows that $xv\in L^2(\mathbb R)$ and
		$$
		\|xv\|_2=(2\pi)^{-1/2}\|m_k'\|_2.
		$$
		Since $-(2k-1)/12 < (7-2k)/12$,  $\|xv\|_2  \le C_k n^{(7-2k)/12}$. Applying Lemma~\ref{lem:weightedL2} and using
		the exact scaling in $h$, we obtain, whenever
		$n>(k+1)/3$,
		\begin{equation}\label{eq:L1correct}
			\|\partial_x^kK_{n,h}\|_1
			\le C_k h^{-k/3}n^{1/4-k/6}.
		\end{equation}
		
		\medskip\noindent\textbf{Step 4: Proof of (ii) and (iv) across $1\le p\le\infty$.}
		For $1\le p\le 2$, interpolating between \eqref{eq:L1correct} ($p=1$) and \eqref{eq:L2step} ($p=2$) with $1/p=(1-\theta)+\theta/2$ ($\theta=2(1-1/p)$) gives
		$$
		\|\partial_x^k K_{n,h}\|_p \le C_{k,p} h^{-\frac{k+1}3+\frac1{3p}} n^{(\frac14-\frac k6)(1-\theta)-\frac{2k+1}{12}\theta} = C_{k,p} h^{-\frac{k+1}3+\frac1{3p}} n^{-\sigma_*(p)-k/6},
		$$
		which establishes both (ii) ($k=0$) and (iv) ($k=1$) for $1\le p\le 2$. {\color{blue} Here we used H\"older's inequality in the form $\|v\|_p\le\|v\|_1^{1-\theta}\|v\|_2^{\theta}$. With $1-\theta=\frac2p-1$ and $\theta=2-\frac2p$, the exponent of $n$ is
			$$
			\Big(\frac14-\frac k6\Big)\Big(\frac2p-1\Big)-\frac{2k+1}{12}\Big(2-\frac2p\Big)
			=\frac2{3p}-\frac5{12}-\frac k6 ,
			$$
			and the exponent of $h$ is $-\frac k3(1-\theta)-\frac{2k+1}6\theta=-\frac k3-\frac\theta6=-\frac{k+1}3+\frac1{3p}$.}

		For $2<p<\infty$, {\color{blue} note that Lemma~\ref{lem:vdC}(i) and (ii) imply that
			$$
			\int_0^\infty|K_n|^p\,dx\le Cn^{-p/3}\int_0^\infty e^{-\frac{px}{2n^{1/3}}}\,dx=Cn^{-p/3}\,\frac{2n^{1/3}}p,
			\qquad
			\int_{-n^{1/3}}^0|K_n|^p\,dx\le Cn^{-p/3}\,n^{1/3},
			$$
			and by Lemma~\ref{lem:vdC}(iii) with $N=2$, $|K_n(x)|^p\le Cn^{-p/4}|x|^{-p/4}(1+|x|^{3/2}/n)^{-2p}$ for $x\le-n^{1/3}$.}  Thus, 
		$$
		\|K_n\|_p^p
		\le C_pn^{(1-p)/3}
		+
		C_pn^{-p/4}
		\int_{-\infty}^{-n^{1/3}}
		|x|^{-p/4}
		\left(1+\frac{|x|^{3/2}}n\right)^{-2p}\,dx.
		$$
		
		The substitution $y=|x|/n^{2/3}$ transforms the
		second term into
		$$
		C_pn^{2/3-5p/12}
		\int_{n^{-1/3}}^\infty
		y^{-p/4}(1+y^{3/2})^{-2p}\,dy.
		$$
		The integral over $[1,\infty)$ is bounded
		independently of $n$. On $[n^{-1/3},1]$, it is
		bounded by the integral of $y^{-p/4}$. Consequently,
		$$
		\int_{n^{-1/3}}^\infty
		y^{-p/4}(1+y^{3/2})^{-2p}\,dy
		\le C_p
		\begin{cases}
			1, & 2<p<4,\\
			\log(2+n), & p=4,\\
			n^{(p-4)/12}, & p>4.
		\end{cases}
		$$
		{\color{blue} Indeed, $\displaystyle\int_{n^{-1/3}}^1y^{-p/4}\,dy$ is bounded by $\frac4{4-p}$ for $p<4$, equals $\frac13\log n$ for $p=4$, and is bounded by $\frac4{p-4}n^{\frac{p-4}{12}}$ for $p>4$. Hence the norm is dominated by $y\sim1$ (that is, $|x|\sim n^{2/3}$) when $p<4$ and by the lower limit $y\sim n^{-1/3}$ (the Airy core $|x|\sim n^{1/3}$) when $p>4$, while all scales contribute equally when $p=4$: this is the origin of the three regimes.}
		It follows that
		$$
		\|K_n\|_p^p
		\le C_p
		\begin{cases}
			n^{2/3-5p/12}, & 2<p<4,\\
			n^{-1}\log(2+n), & p=4,\\
			n^{(1-p)/3}, & p>4.
		\end{cases}
		$$
		{\color{blue} For $p>4$, $\frac23-\frac{5p}{12}+\frac{p-4}{12}=\frac{1-p}3$; for $p\le4$, $n^{(1-p)/3}\le n^{2/3-5p/12}$. The $p$th roots are $n^{-\frac5{12}+\frac2{3p}}=n^{-\sigma_*(p)}$ for $2<p<4$, $n^{-1/4}(\log(2+n))^{1/4}$ for $p=4$, and $n^{-\frac13(1-\frac1p)}=n^{-\sigma_*(p)}$ for $p>4$.}
		Taking $p$th roots and applying the exact scaling
		in $h$ proves (ii) for $2<p<\infty$.
		For $p=\infty$, use (i).
		
		For $2<p\le\infty$, interpolate between
		$\|\partial_xK_n\|_2\le Cn^{-1/4}$,
		from \eqref{eq:L2step}, and
		$\|\partial_xK_n\|_\infty\le Cn^{-7/12}$,
		from Lemma~\ref{lem:vdC},
		$$
		\|\partial_x K_n\|_p \le \|\partial_x K_n\|_2^{2/p}\|\partial_x K_n\|_\infty^{1-2/p} \le C_p n^{-\frac1{2p}-\frac7{12}(1-\frac2p)} = C_p n^{-\frac7{12}+\frac2{3p}}.
		$$
		{\color{blue} Here $\|v\|_p^p\le\|v\|_\infty^{p-2}\|v\|_2^2$, $\|\partial_xK_n\|_2\le Cn^{-1/4}$ is \eqref{eq:L2step} with $k=1$.}
		Observe that for $1\le p\le 4$, $\sigma_*(p)+1/6 = \frac5{12}-\frac2{3p}+\frac16 = \frac7{12}-\frac2{3p}$, while for $4<p\le\infty$, $\sigma_*(p)+1/6 = \frac13-\frac1{3p}+\frac16 = \frac12-\frac1{3p} < \frac7{12}-\frac2{3p}$. Thus $\|\partial_x K_n\|_p \le C_p n^{-\sigma_*(p)-1/6}$ holds across the entire range $2<p\le\infty$, proving (iv). 
		
		\medskip\noindent\textbf{Step 5: Proof of (vi) ($k=3, n\ge2$).}
		For $1\le p\le 2$, Step 4 with $k=3$ gives $$\|\partial_x^3 K_{n,h}\|_p \le C_p h^{-\frac43+\frac1{3p}}n^{-\sigma_*(p)-1/2} \le C_p h^{-\frac43+\frac1{3p}}n^{-\sigma_*(p)-1/3}.$$ For $2<p\le\infty$, interpolating between $\|\partial_x^3 K_n\|_2 \le C n^{-7/12}$ and $\|\partial_x^3 K_n\|_\infty \le C n^{-2/3}$ gives $$\|\partial_x^3 K_n\|_p \le C_p n^{-\frac23+\frac1{6p}} \le C_p n^{-\sigma_*(p)-1/3}$$ since $\frac23-\frac1{6p}\ge \sigma_*(p)+\frac13$ for all $p\ge 2$, proving (vi). 
	\end{proof}

	{\color{blue} The following remark records the slightly stronger exponents that the same proof gives for $\partial_xK_{n,h}$ and $\partial_x^3K_{n,h}$. They are used in Section~\ref{sec:continuum}.}

		\begin{remark}
			\label{rem:stronger_derivative}
			The proof of Theorem~\ref{bounds} yields the refinements
			$$
			\|\partial_xK_{n,h}\|_p
			\le C_p h^{-2/3+1/(3p)}n^{-7/12+2/(3p)},
			\qquad 1\le p\le\infty,\quad n\ge1,
			$$
			and, for $n\ge2$,
			$$
			\|\partial_x^3K_{n,h}\|_p
			\le C_p h^{-4/3+1/(3p)}
			\begin{cases}
				n^{-\sigma_*(p)-1/2},&1\le p\le2,\\
				n^{-2/3+1/(6p)},&2\le p\le\infty.
			\end{cases}
			$$
			The first-derivative estimate agrees with
			\eqref{estder} for $p\le4$ and is strictly stronger
			for $p>4$, since
			$$
			\frac7{12}-\frac2{3p}
			-\left(\sigma_*(p)+\frac16\right)
			=
			\frac1{12}-\frac1{3p}>0.
			$$
			The third-derivative estimates also imply
			\eqref{eq:third}: for $p\le2$ the additional decay
			is immediate, while for $p\ge2$,
			$$
			\frac23-\frac1{6p}
			-\left(\sigma_*(p)+\frac13\right)
			=
			\begin{cases}
				\displaystyle\frac{6-p}{12p},&2\le p\le4,\\[1ex]
				\displaystyle\frac1{6p},&4\le p\le\infty,
			\end{cases}
			$$
			which is nonnegative, with $1/\infty=0$.
			We retain the formulations in terms of $\sigma_*(p)$
			in \textnormal{(iv)} and \textnormal{(vi)} for
			convenience in the subsequent asymptotic-profile
			estimates.
		\end{remark}

	%
	We next record the bounds available for arbitrary
	spatial derivatives. The exact Plancherel identity
	determines the leading $L^2$ constant, while
	interpolation gives general $L^p$ estimates.
	These estimates use the exponent $\sigma(p)$ and
	do not incorporate the additional oscillatory
	improvements obtained above for particular
	derivative orders.
	
	{\color{blue} Theorem~\ref{thm:higher-order} complements Theorem~\ref{bounds} for derivatives of arbitrary order; it is not used in the proofs of the main results.}
	
	\begin{theorem}[Higher-order kernel bounds and
		exact $L^2$ asymptotics]\label{thm:higher-order}
		Let $k\in\mathbb N_0$ and $h>0$.
		For every integer $n>(2k+1)/6$, the exact identity
		\eqref{eq:L2step} holds. Moreover,
		$$
		\|\partial_x^kK_{n,h}\|_2
		\sim
		\left[
		\frac{\Gamma((2k+1)/6)}{6\pi}
		\right]^{1/2}
		h^{-(2k+1)/6}n^{-(2k+1)/12}
		\qquad(n\to\infty).
		$$
		For every integer $n>(k+1)/3$ and
		$1\le p\le\infty$,
		\begin{equation}\label{eq:kLp}
			\|\partial_x^kK_{n,h}\|_p
			\le
			C_{k,p}h^{-(k+1)/3+1/(3p)}
			n^{-\sigma(p)-k/6},
		\end{equation}
		where $C_{k,p}$ is independent of $n$ and $h$.
	\end{theorem}
	
	\begin{proof}
		Set $a=(2k+1)/6$. By \eqref{eq:L2step} and the
		Gamma--Beta identity,
		$$
		\|\partial_x^kK_{n,h}\|_2^2
		=
		\frac{h^{-(2k+1)/3}}{6\pi}
		\Gamma(a)\frac{\Gamma(n-a)}{\Gamma(n)}.
		$$
		Since $k$ is fixed, Stirling's formula gives
		$$
		\frac{\Gamma(n-a)}{\Gamma(n)}\sim n^{-a}.
		$$
		Taking square roots proves the asserted	$L^2$ asymptotic formula. To prove \eqref{eq:kLp}, assume $n>(k+1)/3$.
		The endpoint estimates
		\eqref{eq:L1correct}, \eqref{eq:L2step}, and
		\eqref{eq:basic-beta} give
		$$
		\|\partial_x^kK_{n,h}\|_1
		\le C_kh^{-k/3}n^{1/4-k/6}, \quad 
		\|\partial_x^kK_{n,h}\|_2
		\le C_kh^{-(2k+1)/6}n^{-(2k+1)/12},
		$$
		and
		$$
		\|\partial_x^kK_{n,h}\|_\infty
		\le C_kh^{-(k+1)/3}n^{-(k+1)/6}.
		$$
		{\color{blue} The second estimate is the square root of \eqref{eq:L2step}. The three estimates require $n>\frac{k+1}3$, $n>\frac{2k+1}6$ and $n>\frac{k+1}3$, respectively, and $\frac{k+1}3>\frac{2k+1}6$.}
		For $1\le p\le2$, choose
		$\theta=2(1-1/p)$, so that
		$1/p=1-\theta+\theta/2$. Interpolation gives
		$$
		\|\partial_x^kK_{n,h}\|_p
		\le
		\|\partial_x^kK_{n,h}\|_1^{1-\theta}
		\|\partial_x^kK_{n,h}\|_2^\theta
		\le
		C_{k,p}h^{-(k+1)/3+1/(3p)}
		n^{-k/6-5/12+2/(3p)}.
		$$
		This is \eqref{eq:kLp}, since
		$\sigma(p)=5/12-2/(3p)$ in this range. 	For $2\le p\le\infty$, interpolation between
		$L^2$ and $L^\infty$ yields
		$$
		\|\partial_x^kK_{n,h}\|_p
		\le
		\|\partial_x^kK_{n,h}\|_2^{2/p}
		\|\partial_x^kK_{n,h}\|_\infty^{1-2/p}
		\le
		C_{k,p}h^{-(k+1)/3+1/(3p)}
		n^{-k/6-(1-1/p)/6}.
		$$
		Using $\sigma(p)=(1-1/p)/6$ completes the proof,
		with the endpoints understood directly from the
		corresponding estimates.
	\end{proof}
	
	\section{Quantitative Gamma--Airy Expansion and Exact $L^p$ Asymptotics}\label{sec:sharp}
	
	{\color{blue}The expansion below is obtained by linearizing the Airy phase in the Gamma mixing variable. Set $U_n=n^{11/16}$, slightly larger than the dissipation scale $n^{2/3}$.}
	
	\subsection{Quantitative expansion and oscillatory averaging}

	{\color{blue}We write the Gamma--Airy mixture with an auxiliary variable $T$ of density $\rho_n$, so that $\mathbb E[F(T)]=\int_0^\infty F(t)\rho_n(t)\,dt$.}

	\begin{proposition}[Uniform Gamma--Airy expansion]
		\label{prop:sp_uniform}
		Fix a constant $M_0\ge4$, independent of $n$ and $x$,
		and set $U_n=n^{11/16}$.
		There exist $C_{M_0}>0$ and an integer
		$n_0=n_0(M_0)\ge\lceil M_0^{48/17}\rceil$
		such that, for $n\ge n_0$ and
		$-U_n\le x\le-M_0n^{1/3}$,
		$$
		K_n(x)=A_0(x)\cos\theta_n(x)+R_n(x),
		$$
		where
		\begin{equation}\label{eq:A0_def}
			A_0(x)
			:=
			(3\pi^2n|x|)^{-1/4}
			e^{-|x|^3/(54n^2)},
		\end{equation}
		\begin{equation}\label{eq:A_exact}
			\theta_n(x)
			:=
			-\frac{2|x|^{3/2}}{3\sqrt{3n}}+\frac\pi4,    
		\end{equation}
		and
		\begin{equation}\label{eq:R_bound}
			|R_n(x)|
			\le
			C_{M_0}n^{-1/4}|x|^{-1/4}{\color{blue}E_n(x)},
			\qquad
			{\color{blue}E_n(x):=}
			\frac{n^{1/2}}{|x|^{3/2}}
			+n^{-1/2}
			+\frac{|x|^{3/2}}{n^{3/2}}
			+\frac{|x|^{9/2}}{n^{7/2}}.
		\end{equation}
		The estimate is uniform in the stated range and
		is additive, not relative to $A_0(x)$.
	\end{proposition}

	\begin{proof}
		
		First, the interval in the statement is nonempty
		provided
		$$
		M_0n^{1/3}\le n^{11/16},
		$$
		or equivalently,
		$$
		M_0\le n^{17/48}.
		$$
		This explains the condition
		$n_0(M_0)\ge\lceil M_0^{48/17}\rceil$.
		We increase this threshold below if necessary.
		\par

		Let $T$ have density
		$\rho_n(t)=t^{n-1}e^{-t}/\Gamma(n)$.
		We write $\mathbb E$ and
			$\mathbb P$ for expectation and probability
			with respect to this Gamma distribution.
		
		\medskip
		\noindent
		\textit{Step 1: the leading Airy term.}
		{\color{blue}  By Lemma~\ref{lem:mix} with $h=1$ and $x=-|x|$, $K_n(x)=\displaystyle\int_0^\infty\rho_n(t)\,(3t)^{-1/3}\Ai\big(-|x|/(3t)^{1/3}\big)\,dt$. In the notation $\mathbb E$,} the Gamma--Airy representation gives
		$$
			K_n(x)
			=
			\mathbb E\left[
			(3T)^{-1/3}
			\Ai\left(-\frac{|x|}{(3T)^{1/3}}\right)
			\right].
		$$
		
		By Lemma \ref{lem:airy_first_remainder}, the global first-term Airy remainder estimate is
		$$
		\left|
		\Ai(-z)
		-\pi^{-1/2}z^{-1/4}
		\cos\left(\frac23z^{3/2}-\frac\pi4\right)
		\right|
		\le Cz^{-7/4},
		\qquad z>0.
		$$
		\par
		
		The leading Airy asymptotic therefore gives
		$$
		K_n(x)
			=
			\frac{|x|^{-1/4}}{\sqrt\pi\,3^{1/4}}
			\mathbb E\left[
			T^{-1/4}
			\cos\left(
			\frac{2|x|^{3/2}}{3\sqrt{3T}}-\frac\pi4
			\right)
			\right]
			+
			O(n^{1/4}|x|^{-7/4}),
		$$
		where we have used that $t\mapsto t^{1/4}$ is concave and therefore
			$\mathbb E[T^{1/4}]\le (\mathbb{E}[T])^{1/4}= n^{1/4}$.		
		{\color{blue}Indeed, with $z=|x|/(3T)^{1/3}$, the remainder of Lemma~\ref{lem:airy_first_remainder} contributes at most $(3T)^{-1/3}\,Cz^{-7/4}=C(3T)^{1/4}|x|^{-7/4}$, and
			$$
			C|x|^{-7/4}\,\mathbb E[T^{1/4}]\le Cn^{1/4}|x|^{-7/4}.
			$$}

		\medskip
		\noindent
		\textit{Step 2: replacing the amplitude.}
		Let $A=\{n/2\le T\le2n\}$. Since $T$ has the Gamma
			distribution with shape $n$ and rate $1$,
			$$
			\mathbb ET=n,
			\qquad
			\mathbb E(T-n)^2=\operatorname{Var}(T)=n.
			$$
			Moreover, Markov's inequality and the Gamma
			Laplace-transform formula give
			$$
			\mathbb P(T<n/2)
			\le e^{n/2}\mathbb E[e^{-T}]
			=
			e^{-(\log2-1/2)n},
			$$
			and
			$$
			\mathbb P(T>2n)
			\le e^{-n}\mathbb E[e^{T/2}]
			=
			e^{-(1-\log2)n}.
			$$
			Consequently,
			$$
			\mathbb P(A^c)\le2e^{-cn},
			\qquad
			c:=\log2-\frac12>0,
			$$
			where $c$ is independent of $n$.
		
		The probability estimate follows from Chernoff's
		inequality and the moment-generating function
		$$
		\mathbb E[e^{\vartheta T}]
		=
		(1-\vartheta)^{-n},
		\qquad \vartheta<1.
		$$
		On $A$, the mean value theorem gives
		$$
		|T^{-1/4}-n^{-1/4}|
		\le Cn^{-5/4}|T-n|.
		$$
		{\color{blue} Indeed, $T^{-1/4}-n^{-1/4}=-\frac14\tau^{-5/4}(T-n)$ for some $\tau$ between $T$ and $n$, and $\tau\ge n/2$ on $A$.}
		Consequently, by Cauchy--Schwarz,
		$$
		\mathbb E\left[
		|T^{-1/4}-n^{-1/4}|\mathbf1_A
		\right]
		\le Cn^{-5/4}
		\bigl(\mathbb E(T-n)^2\bigr)^{1/2}
		\le Cn^{-3/4}.
		$$
		On $A^c$, using
		$\mathbb E[T^{-1/2}]\le Cn^{-1/2}$, we obtain
		$$
		\begin{aligned}
			&\mathbb E\left[
			|T^{-1/4}-n^{-1/4}|\mathbf1_{A^c}
			\right]\\
			&\qquad\le
			\bigl(\mathbb E[T^{-1/2}]\bigr)^{1/2}
			\mathbb P(A^c)^{1/2}
			+
			n^{-1/4}\mathbb P(A^c)
			\le Cn^{-1/4}e^{-cn}.
		\end{aligned}
		$$
		{\color{blue} Here $\mathbb E[T^{-1/2}]=\Gamma(n-\frac12)/\Gamma(n)\le Cn^{-1/2}$, the first term is the Cauchy--Schwarz inequality applied to $T^{-1/4}\mathbf 1_{A^c}$, and the constant $c$ has been halved.} 		
		Thus
		$$
		\mathbb E|T^{-1/4}-n^{-1/4}|
		\le Cn^{-3/4}.
		$$
		
		\medskip
		\noindent
		\textit{Step 3: linearizing the phase.}
		Write $S=S_n(x):=\dfrac{2|x|^{3/2}}{3\sqrt{3n}}$ and $q=S/(2n)$.

			Let $F(t)=2|x|^{3/2}/(3\sqrt{3t})$.
			Then $F(n)=S$, $F'(n)=-S/(2n)=-q$, and
			$$
			F''(t)=\frac{3S}{4n^2}\left(\frac nt\right)^{5/2}.
			$$
			Thus $\sup_{t\in[n/2,2n]}|F''(t)|\le CS/n^2$.
			Taylor's theorem around $t=n$ therefore gives, on $A$,
			$$
			F(T)=S-q(T-n)+\varepsilon(T),
			\qquad
			|\varepsilon(T)|
			\le CS\frac{(T-n)^2}{n^2}.
			$$
			We estimate
			$$
			H:=\mathbb E\left[
			T^{-1/4}\cos\left(F(T)-\frac\pi4\right)
			\right].
			$$
			Since $|\cos \theta |\le1$ for all $\theta$, and
			$\mathbb E|T^{-1/4}-n^{-1/4}|\le Cn^{-3/4}$,
			replacing the amplitude gives
			$$
			H
			=
			n^{-1/4}\operatorname{Re}\left[
			e^{-i\pi/4}\mathbb E e^{iF(T)}
			\right]
			+O(n^{-3/4}).
			$$
			
			On $A$, Taylor's theorem yields
			$$
			|F(T)-L(T)|
			\le CS\frac{(T-n)^2}{n^2}.
			$$
			{\color{blue} where $L(T):=S-q(T-n)$ is the linear part of $F$ at $t=n$, so that $F(T)-L(T)=\varepsilon(T)$.}
			Thus, using $|e^{iu}-e^{iv}|\le|u-v|$ and
			$\mathbb E(T-n)^2=n$,
			$$
			\left|
			\mathbb E\left[
			(e^{iF(T)}-e^{iL(T)})\mathbf1_A
			\right]
			\right|
			\le \frac{CS}{n}.
			$$
			{\color{blue} since $\mathbb E\big[|F(T)-L(T)|\mathbf 1_A\big]\le CSn^{-2}\,\mathbb E(T-n)^2=CS/n$.}
			On $A^c$, the bound
			$|e^{iF(T)}-e^{iL(T)}|\le2$ and Gamma concentration
			give
			$$
			\left|
			\mathbb E\left[
			(e^{iF(T)}-e^{iL(T)})\mathbf1_{A^c}
			\right]
			\right|
			\le2\mathbb P(A^c)\le Ce^{-cn}.
			$$
			Consequently,
			$$
			\mathbb E e^{iF(T)}
			=
			e^{iS}\mathbb E e^{-iq(T-n)}
			+O(S/n+e^{-cn}).
			$$
			{\color{blue} because $\mathbb E\,e^{iL(T)}=e^{iS}\,\mathbb E\,e^{-iq(T-n)}$.}
			Substituting into the expression for $H$ and
			absorbing $e^{-cn}$ into $Cn^{-1/2}$, we obtain
			$$
			H
			=
			n^{-1/4}\operatorname{Re}\left[
			e^{i(S-\pi/4)}
			\mathbb E e^{-iq(T-n)}
			\right]
			+
			O\left(
			n^{-1/4}\left(n^{-1/2}+\frac Sn\right)
			\right).
			$$
		\medskip
		\noindent
		\textit{Step 4: evaluating the
				characteristic function.}
		The characteristic function is exact:
		$$
		\mathbb E e^{-iq(T-n)}
		=
		e^{iqn}(1+iq)^{-n}.
		$$
		{\color{blue} Indeed, $\mathbb E\,e^{isT}=\int_0^\infty\rho_n(t)e^{ist}\,dt=(1-is)^{-n}$ for $s\in\R$ (the identity in the proof of Lemma~\ref{lem:mix} with $h=1$), and taking $s=-q$ gives $\mathbb E\,e^{-iq(T-n)}=e^{iqn}\,\mathbb E\,e^{-iqT}=e^{iqn}(1+iq)^{-n}$.}

		Since $|x|\le n^{11/16}$,
		$$
		|q|
		=
		\frac{|x|^{3/2}}{3\sqrt3\,n^{3/2}}
		\le Cn^{-15/32},
		\qquad
		n|q|^3\le Cn^{-13/32}.
		$$
		Thus $q\to0$ uniformly and $n|q|^3\to0$.
		Since $|q|\le1/2$ for sufficiently large $n$,
		the convergent Taylor expansion of the principal
		logarithm gives
		$$
		\log(1+iq)=iq+\frac{q^2}{2}+r(q),
		\qquad |r(q)|\le C|q|^3.
		$$
		The linear terms therefore cancel, yielding
		$$
		iqn-n\log(1+iq)
		=
		-\frac{nq^2}{2}+\delta_n,
		\qquad
		\delta_n=-nr(q),
		\quad
		|\delta_n|\le Cn|q|^3.
		$$
		Since $|\delta_n|$ is uniformly small,
		$|e^{\delta_n}-1|\le e^{|\delta_n|}|\delta_n|$.
		\par

		It follows that
		$$
		e^{iqn}(1+iq)^{-n}
		=
		e^{-nq^2/2}+O(n|q|^3).
		$$
		{\color{blue} since $e^{iqn}(1+iq)^{-n}=e^{-nq^2/2}e^{\delta_n}$ and $e^{-nq^2/2}\le1$. Note that $|(1+iq)^{-n}|=(1+q^2)^{-n/2}$: the Gaussian factor $e^{-nq^2/2}$ is the damping produced by the spread $\sqrt n$ of the mixing variable around $t=n$.}
		Here
		$$
			\frac{nq^2}{2}
			=
			\frac{|x|^3}{54n^2}.
		$$
		Hence the leading term is
		$$
			n^{-1/4}
			\exp\left(-\frac{|x|^3}{54n^2}\right)
			\cos\left(S_n(x)-\frac\pi4\right).
		$$
		
		\medskip
		\noindent
		\textit{Step 5: collecting the errors.}
		Combining the preceding steps gives the stated
		leading amplitude, since
		$$
			\frac{|x|^{-1/4}n^{-1/4}}{\sqrt\pi\,3^{1/4}}
			=
			(3\pi^2n|x|)^{-1/4}.
		$$
		Also,
		$$
			\cos\left(S_n(x)-\frac\pi4\right)
			=
			\cos\theta_n(x).
		$$

		The initial Airy remainder can be written as
		$$
		n^{1/4}|x|^{-7/4}
		=
		n^{-1/4}|x|^{-1/4}
		\frac{n^{1/2}}{|x|^{3/2}}.
		$$
		After extracting the common factor
		$n^{-1/4}|x|^{-1/4}$, the other errors are bounded by
		$$
		C\left(n^{-1/2}+\frac{S_n(x)}n+n|q|^3\right).
		$$
		Finally,
		$$
		\frac{S_n(x)}n
		=
		\frac2{3\sqrt3}
		\frac{|x|^{3/2}}{n^{3/2}},
		\qquad
		n|q|^3
		=
		\frac1{81\sqrt3}
		\frac{|x|^{9/2}}{n^{7/2}}.
		$$
		These identities give precisely the four terms
		in $E_n(x)$.	
		This shows \eqref{eq:R_bound} and completes
		the proof.
	\end{proof}

	To compute the leading contribution of the
		oscillatory kernel to its $L^p$ norm, we need to
		replace the factor $|\cos\theta_n(x)|^p$ by its
		periodic mean $\kappa_p$. The following lemma
		quantifies the error in this replacement.
		In our application, $M_0\ge4$ is a fixed constant
		separating the oscillatory region from the central
		Airy scale, while $U_n=n^{11/16}$ is the upper
		spatial cutoff used in the Gamma--Airy expansion.
		The interval endpoints $a,b$ may depend on $n$.
		The proof uses only a bounded periodic primitive
		and the monotonicity of $A_0^p/\theta_n'$.
	
	\begin{lemma}[Quantitative oscillatory averaging]
		\label{lem:averaging}
		Fix $M_0\ge4$ and set $U_n:=n^{11/16}$.
		Let $n$ be a positive integer satisfying
		$$
		n\ge\left\lceil M_0^{48/17}\right\rceil,
		$$
		so that $M_0n^{1/3}\le U_n$.
		Let $A_0$ and $\theta_n$ be defined by
		\eqref{eq:A0_def} and \eqref{eq:A_exact}.
		
		For $1\le p\le4$, put
		$$
		\kappa_p
		:=
		\frac1{2\pi}\int_0^{2\pi}|\cos\theta|^p\,d\theta
		=
		\frac{\Gamma\left(\dfrac{p+1}{2}\right)}
		{\sqrt\pi\,\Gamma(p/2+1)}.
		$$
		There exists $C_p>0$, depending only on $p$,
		such that, for every pair of real numbers $a,b$
		satisfying
		$$
		-U_n\le a\le b\le-M_0n^{1/3},
		$$
		we have
		\begin{equation}\label{eq:osc_avg}
			\left|
			\int_a^b A_0(x)^p
			\bigl(|\cos\theta_n(x)|^p-\kappa_p\bigr)\,dx
			\right|
			\le
			C_p n^{-p/4+1/2}|b|^{-p/4-1/2}.
		\end{equation}
		The constant is independent of $n$, $M_0$, $a$,
		and $b$.
	\end{lemma}
	
	\begin{proof}
		{\color{blue} We first recall the value of $\kappa_p$: by symmetry and the Beta integral $\displaystyle\int_0^{\pi/2}\cos^p\theta\,d\theta=\frac12\mathbf B\big(\frac{p+1}2,\frac12\big)$,
			$$
			\kappa_p=\frac1{2\pi}\int_0^{2\pi}|\cos\theta|^p\,d\theta=\frac2\pi\int_0^{\pi/2}\cos^p\theta\,d\theta=\frac1\pi\,\frac{\Gamma\big(\frac{p+1}2\big)\Gamma\big(\frac12\big)}{\Gamma\big(\frac p2+1\big)}=\frac{\Gamma\big(\frac{p+1}2\big)}{\sqrt\pi\,\Gamma\big(\frac p2+1\big)} ;
			$$
			for instance, $\kappa_1=\frac2\pi$, $\kappa_2=\frac12$ and $\kappa_4=\frac38$.}
		Define
		$$
		H_p(\theta):=|\cos\theta|^p-\kappa_p,
		\qquad
		P_p(\theta):=\int_0^\theta H_p(s)\,ds.
		$$
		Since $H_p$ is continuous, $2\pi$-periodic, and has
		mean zero, $P_p$ is a $2\pi$-periodic $C^1$ function.
		Moreover, $|H_p|\le1$, so
		$$
		\|P_p\|_\infty\le2\pi.
		$$
		{\color{blue} Here, $P_p(\theta+2\pi)-P_p(\theta)=\displaystyle\int_\theta^{\theta+2\pi}H_p(s)\,ds=0$ because $H_p$ has mean zero; and $-\kappa_p\le H_p\le1-\kappa_p$ with $0<\kappa_p<1$, so $|P_p(\theta)|\le\displaystyle\int_0^{2\pi}|H_p(s)|\,ds\le2\pi$ for $\theta\in[0,2\pi]$, hence for all $\theta$ by periodicity.} 	For $x<0$, the definition of the phase gives
		$$
		\theta_n'(x)=\sqrt{\frac{|x|}{3n}}>0.
		$$
		Set
		$$
		Q_{n,p}(x):=\frac{A_0(x)^p}{\theta_n'(x)}.
		$$
		Using the explicit amplitude, we obtain
		$$
		Q_{n,p}(x)
		=
		d_p n^{-p/4+1/2}
		|x|^{-p/4-1/2}
		\exp\left(-\frac{p|x|^3}{54n^2}\right),
		\qquad
		d_p:=\sqrt3\,(3\pi^2)^{-p/4}.
		$$
		{\color{blue} since $A_0(x)^p=(3\pi^2)^{-p/4}n^{-p/4}|x|^{-p/4}e^{-p|x|^3/(54n^2)}$ and $1/\theta_n'(x)=\sqrt3\,n^{1/2}|x|^{-1/2}$.}
		This function is positive and increasing on
		$(-\infty,0)$, since
		$$
		\frac{Q_{n,p}'(x)}{Q_{n,p}(x)}
		=
		\frac{p/4+1/2}{|x|}
		+
		\frac{p|x|^2}{18n^2}
		>0.
		$$
		Consequently,
		$$
		\int_a^b|Q_{n,p}'(x)|\,dx
		=
		Q_{n,p}(b)-Q_{n,p}(a).
		$$
		By the chain rule,
		$$
		\frac{d}{dx}P_p(\theta_n(x))
		=
		H_p(\theta_n(x))\theta_n'(x).
		$$
		Therefore integration by parts gives
		$$
		\begin{aligned}
			\int_a^b A_0(x)^pH_p(\theta_n(x))\,dx
			&=
			\int_a^b Q_{n,p}(x)
			\frac{d}{dx}P_p(\theta_n(x))\,dx\\
			&=
			\left[
			Q_{n,p}(x)P_p(\theta_n(x))
			\right]_a^b -
			\int_a^bQ_{n,p}'(x)P_p(\theta_n(x))\,dx.
		\end{aligned}
		$$
		{\color{blue} In the first line we used $A_0(x)^pH_p(\theta_n(x))=Q_{n,p}(x)\,H_p(\theta_n(x))\,\theta_n'(x)$.}
		Taking absolute values and using monotonicity,
		we obtain
		$$
		\begin{aligned}
			\left|
			\int_a^b A_0(x)^pH_p(\theta_n(x))\,dx
			\right|
			&\le
			\|P_p\|_\infty
			\left[
			Q_{n,p}(a)+Q_{n,p}(b)
			+\int_a^b|Q_{n,p}'(x)|\,dx
			\right]\\
			&=
			2\|P_p\|_\infty Q_{n,p}(b)\\
			&\le
			4\pi d_p n^{-p/4+1/2}|b|^{-p/4-1/2},
		\end{aligned}
		$$
		where the exponential factor was bounded by one.
		This proves \eqref{eq:osc_avg}, with the admissible
		choice
		$$
		C_p=4\pi\sqrt3\,(3\pi^2)^{-p/4}.
		$$
		In particular, the constant is independent of
		$n$, $M_0$, $a$, and $b$.
	\end{proof}

		\begin{remark}
			\label{rem:averaging_scope}
			The restrictions $1\le p\le4$ and
			$[a,b]\subset[-U_n,-M_0n^{1/3}]$ are imposed only
			for the subsequent kernel-norm asymptotics.
			They are not required by the averaging argument.
			Indeed, for every $p>0$, the function
			$|\cos\theta|^p-\kappa_p$ is continuous, periodic,
			and has mean zero, so it admits a bounded periodic
			primitive. Moreover, if
			$$
			A_0(x)
			=
			(3\pi^2n|x|)^{-1/4}
			\exp\left(-\frac{|x|^3}{54n^2}\right),
			\qquad
			\theta_n(x)
			=
			-\frac{2|x|^{3/2}}{3\sqrt{3n}}+\frac\pi4,
			$$
			are defined for all $x<0$, the same proof gives
			\eqref{eq:osc_avg} for every $n\ge1$ and every
			compact interval $[a,b]\subset(-\infty,0)$,
			with a constant depending only on $p$.
			This extension concerns the averaging estimate
			for the explicit functions $A_0$ and $\theta_n$.
			It does not extend the spatial range in which
			these functions approximate the discrete kernel.
		\end{remark}

	\subsection{Exact $L^p$ asymptotics and the $L^1$ continuum limit}
	
	{\color{blue} With Proposition~\ref{prop:sp_uniform} and Lemma~\ref{lem:averaging} at hand, we can prove Theorem~\ref{thm:main_sharp} and Corollary \ref{thm:L1_continuum}. For Theorem~\ref{thm:main_sharp} the real line is split into the Airy core $|x|\le M_0n^{1/3}$, the oscillatory region $-U_n\le x\le-M_0n^{1/3}$ and the remaining tails, and every error term is compared with the size of the main contribution.}

	\begin{proof}[{\color{blue}\normalfont\bfseries Proof of Theorem~\ref{thm:main_sharp}}]
		\textbf{Part (a).} Let $T\sim\mathrm{Gamma}(n,1)$ and $V_n=T/n$. The mixture gives the identity
		$$\widetilde K_n(z):=(3n)^{1/3}K_n((3n)^{1/3}z)
		=\mathbb E\left[V_n^{-1/3}\Ai(zV_n^{-1/3})\right].$$
		Since $\mathbb EV_n=1$, $\operatorname{Var}(V_n)=1/n$, and the required fixed negative moments of $V_n$ are bounded for large $n$, this converges to $\Ai(z)$ uniformly on every compact interval. {\color{blue}To see this,} restrict to $|V_n-1|\le\varepsilon$ and use uniform continuity there; the complement tends to zero by Cauchy--Schwarz and the negative-moment bound. {\color{blue} Put $g(v,z)=v^{-1/3}\Ai(zv^{-1/3})$, so that $g(1,z)=\Ai(z)$ and $|g(v,z)|\le\|\Ai\|_\infty v^{-1/3}$. For $|z|\le R$ and $0<\varepsilon<\frac12$,
			$$
			|\widetilde K_n(z)-\Ai(z)|\le\sup_{|v-1|\le\varepsilon,\ |z|\le R}|g(v,z)-g(1,z)|
			+\|\Ai\|_\infty\,\mathbb E\big[(V_n^{-1/3}+1)\mathbf 1_{\{|V_n-1|>\varepsilon\}}\big].
			$$
			The first term tends to $0$ as $\varepsilon\to0$, by the uniform continuity of $g$ on $[\frac12,\frac32]\times[-R,R]$. For the second one, the Cauchy--Schwarz and Chebyshev inequalities give
			$$
			\mathbb E\big[V_n^{-1/3}\mathbf 1_{\{|V_n-1|>\varepsilon\}}\big]
			\le\big(\mathbb E\,V_n^{-2/3}\big)^{1/2}\,\mathbb P(|V_n-1|>\varepsilon)^{1/2}
			\le\Big(n^{2/3}\frac{\Gamma(n-\frac23)}{\Gamma(n)}\Big)^{1/2}\Big(\frac1{n\varepsilon^2}\Big)^{1/2}\le\frac{C}{\varepsilon\sqrt n}.
			$$} Lemma~\ref{lem:vdC} also gives the $n$-independent majorants
		$$|\widetilde K_n(z)|\le Ce^{-cz}\ (z>0),\qquad
		|\widetilde K_n(z)|\le C(1+|z|)^{-1/4}\ (z\le0).$$
		For $4<p<\infty$, dominated convergence therefore gives convergence in $L^p$. For $p=\infty$, first use uniform convergence on $[-R,R]$ and then the common tail bounds, which tend to zero as $R\to\infty$. This proves convergence in $L^\infty$ separately. Rescaling gives (a). {\color{blue} Indeed, $\displaystyle\int_{-\infty}^0(1+|z|)^{-p/4}\,dz<\infty$ if and only if $p>4$: this is where the restriction $p>4$ enters. Moreover $\|\widetilde K_n\|_p=(3n)^{\frac13}(3n)^{-\frac1{3p}}\|K_n\|_p$, so $\|\widetilde K_n\|_p\to\|\Ai\|_p$ is exactly \eqref{eq:asymp_p_gt_4}.}
		
		\medskip\noindent\textbf{Integrated remainder estimates for (b)--(d).}
		Fix $M_0\ge4$, put $L_n=M_0n^{1/3}$, $U_n=n^{11/16}$, and write $I_n=[L_n,U_n]$. {\color{blue}For $x<0$ we write $X=-x=|x|>0$, and $E_n(X)$ is the quantity $E_n(x)$ defined in \eqref{eq:R_bound}.} All subsequent assertions are for sufficiently large $n$. For $1\le p\le4$, set $D_p=(1-p)/3$. The central and positive regions satisfy
		$$\int_{-L_n}^\infty |K_n(x)|^p\,dx=O(n^{D_p}).$$
		{\color{blue} Indeed, by Lemma~\ref{lem:vdC}(i), $\displaystyle\int_0^\infty|K_n|^p\,dx\le Cn^{-p/3}\displaystyle\int_0^\infty e^{-px/(2n^{1/3})}\,dx=C_pn^{(1-p)/3}$, and by \eqref{eq:sharpLinf}, $\displaystyle\int_{-L_n}^0|K_n|^p\,dx\le Cn^{-p/3}\,M_0n^{1/3}$.}
		Taking $N=12$ in Lemma~\ref{lem:vdC} gives
		\begin{align*}
			\int_{U_n}^\infty |K_n(-X)|^p\,dX
			&\le C_p n^{2/3-5p/12}
			\int_{n^{1/48}}^\infty y^{-p/4}(1+y^{3/2})^{-12p}\,dy\\
			&\le C_p n^{2/3-5p/12-(18p+p/4-1)/48}
			=O(n^{D_p}).
		\end{align*}
		The final exponent inequality holds throughout $1\le p\le4$ (its difference from $D_p$ equals $(68-89p)/192<0$). 
		On $I_n$, $E_n(X)$ from \eqref{eq:R_bound} is uniformly bounded. Since $A_0(-X)\le Cn^{-1/4}X^{-1/4}$, the elementary power-difference inequality yields
		$$\int_{I_n}\left||K_n(-X)|^p-A_0(-X)^p|\cos\theta_n(-X)|^p\right|\,dX
		\le C_p n^{-p/4}\int_{L_n}^{U_n}X^{-p/4}E_n(X)\,dX
		=O(n^{D_p}).$$
		{\color{blue} The power-difference inequality is $\big||a|^p-|b|^p\big|\le p\,|a-b|\,(|a|+|b|)^{p-1}$, applied with $a=K_n(-X)$ and $b=A_0(-X)\cos\theta_n(-X)$: by Proposition~\ref{prop:sp_uniform}, $|a-b|=|R_n(-X)|\le Cn^{-1/4}X^{-1/4}E_n(X)$, while $|a|+|b|\le Cn^{-1/4}X^{-1/4}$.}
		Here the four terms of $E_n$ are controlled explicitly as follows. The Airy remainder term has order $n^{D_p}$. For $p<4$ the other three terms are bounded by constant multiples of
		$$n^{-p/4-1/2}U_n^{1-p/4},\qquad
		n^{-p/4-3/2}U_n^{5/2-p/4},\qquad
		n^{-p/4-7/2}U_n^{11/2-p/4},$$
		respectively, all of order $O(n^{D_p})$ for $1\le p\le4$. At $p=4$ replace the first of these by $n^{-3/2}\log(U_n/L_n)=O(n^{-1})$. The assertions for the other two follow from the same displayed formulas.  Lemma~\ref{lem:averaging} adds another $O(n^{D_p})$ error.  Consequently
		\begin{equation}\label{eq:integrated_reduction}
			\|K_n\|_p^p=\kappa_p\int_{L_n}^{U_n}A_0(-X)^p\,dX+O(n^{D_p}),\qquad 1\le p\le4.
		\end{equation}
		
		\medskip\noindent\textbf{Part (b).}
		Since $\kappa_4=3/8$, substitution $u=2X^3/(27n^2)$ yields
		$$\frac38\int_{L_n}^{U_n}A_0(-X)^4\,dX
		=\frac1{24\pi^2n}\int_{2M_0^3/(27n)}^{(2/27)n^{1/16}}e^{-u}\frac{du}{u}
		=\frac{\log n}{24\pi^2n}+O(n^{-1}).$$
		Together with \eqref{eq:integrated_reduction}, this proves (b).
		
		\medskip\noindent\textbf{Parts (c) and (d).}
		For $1\le p<4$, extending the main integral in \eqref{eq:integrated_reduction} to $(0,\infty)$ costs $O(n^{D_p})$: the lower extension is a direct power integral and the upper extension has exponentially small damping. {\color{blue} Indeed, for $p<4$,
			$$
			\int_0^{L_n}A_0(-X)^p\,dX\le(3\pi^2n)^{-p/4}\int_0^{L_n}X^{-p/4}\,dX=C_pn^{-\frac p4}L_n^{1-\frac p4}=C_{p,M_0}\,n^{-\frac p4+\frac13-\frac p{12}}=C_{p,M_0}\,n^{\frac{1-p}3},
			$$
			and for $X\ge U_n$ we have $X^3/n^2\ge n^{1/16}$, so $e^{-pX^3/(54n^2)}\le e^{-pn^{1/16}/108}\,e^{-pX^3/(108n^2)}$.} Substitution $X=3n^{2/3}y^2$ gives
		\begin{align*}
			\kappa_p\int_0^\infty A_0(-X)^p\,dX
			&=6\kappa_p(3\pi)^{-p/2}n^{2/3-5p/12}
			\int_0^\infty y^{1-p/2}e^{-py^6/2}\,dy\\
			&=C_p n^{2/3-5p/12}.
		\end{align*}
		Thus, in fact,
		$$\|K_n\|_p^p=C_p n^{2/3-5p/12}+O(n^{(1-p)/3}),\qquad 1\le p<4.$$
		The main exponent exceeds the error exponent by $(4-p)/12>0$, proving (c). At $p=1$ the error is $O(1)$ and $C_1=c_1$, proving (d). Scaling in $h$ is exact by \eqref{eq:escala}. 
	\end{proof}

	\begin{proof}[{\color{blue}\normalfont\bfseries Proof of Corollary~\ref{thm:L1_continuum}}]
		It follows from Theorem~\ref{thm:main_sharp}(d) and Theorem \ref{thm:continuum} (ii). 
	\end{proof}
	
	\section{Decay Estimates and Large-Time Asymptotic Profiles}\label{sec:profiles}
	
	{\color{blue} In this section we prove Theorems~\ref{thm:homdecay}--\ref{thm:forcedprofile} and Corollary~\ref{cor:totalmass}.}
	
	By Duhamel's principle, the solution of the forced discrete problem \eqref{eqdis} is given by
	\begin{equation}\label{sol}
		u(nh,x)=u_c(nh,x)+u_p(nh,x),\qquad
		u_c(nh)=K_{n,h}*f,\qquad
		u_p(nh)=h\sum_{j=1}^n K_{n-j+1,h}*g_j,
	\end{equation}
	where $g_j:=g(jh,\cdot)$. Whenever $f\in L^1(\R)$ and $g_j\in L^1(\R)$, Proposition~\ref{estimates}(i) and Fubini's theorem imply the exact discrete mass balance $\int_{\R}u(nh,x)\,dx=\int_{\R}f(x)\,dx+h\sum_{j=1}^n\int_{\R}g_j(x)\,dx$.
	
	\subsection{$L^q$--$L^p$ estimates for the homogeneous and forced evolutions}

	\begin{proof}[{\color{blue}\normalfont\bfseries Proof of Theorem~\ref{thm:homdecay}}]
		By Young's inequality ($1+1/p=1/r+1/q$), $$\|u_c(nh)\|_p\le\|K_{n,h}\|_r\|f\|_q, \|\partial_x u_c(nh)\|_p\le\|\partial_x K_{n,h}\|_r\|f\|_q,$$ and $$\|u_c(nh)-u_c((n-1)h)\|_p\le h\|\partial_x^3 K_{n,h}\|_r\|f\|_q \quad \text{for $n\ge 2$},$$ by Proposition~\ref{estimates}(ii). Applying Theorem~\ref{bounds}(ii), (iv), and (vi) yields the stated bounds. 
	\end{proof}
	\begin{remark}
	    The rate in Theorem~\ref{thm:homdecay} is optimal uniquely for $q=1$.
	\end{remark}
	\begin{proof}[{\color{blue}\normalfont\bfseries Proof of Theorem~\ref{thm:forceddecay}}]
		With $1/r=1-\delta$ and $a=\rho_*(\delta)\in[-1/4,1/3]$, notice that $a<1$ across the entire range $0\le\delta\le 1$ (including when $a<0$). By Young's inequality and Theorem~\ref{bounds}(ii),
		$$
		\|u_p(nh)\|_p \le h\sum_{j=1}^n\|K_{n-j+1,h}\|_r\|g_j\|_q \le C h^{1-\delta/3}\|g\|_{\gamma,q}\sum_{j=1}^n(n-j+1)^{-a}\ell_*(n-j+1,r)j^{-\gamma}.
		$$
		Applying Proposition~\ref{sumaserie2} (which holds for all $a<1$, whether positive or negative, and with $\beta=1/4$ when $r=4$, i.e., $\delta=3/4$) yields (i) and (ii).
	\end{proof}
	
	\subsection{Large-time asymptotic profiles across $1\le p\le\infty$}
	
	Fix $h>0$. For every $1\le p\le\infty$, we define the optimal normalizing weight
	\begin{equation}\label{eq:weights}
		b_p=\frac13\left(1-\frac1p\right),\qquad
		a_p=\sigma_*(p),\qquad
		W_{n,h,p}^*=h^{b_p}n^{a_p}\big(\ell_*(n,p)\big)^{-1}.
	\end{equation}
	By Theorem~\ref{thm:main_sharp}, $0<\inf_n W_{n,h,p}^*\|K_{n,h}\|_p \le \sup_n W_{n,h,p}^*\|K_{n,h}\|_p < \infty$ for all $1\le p\le\infty$. 

	\begin{proof}[{\color{blue}\normalfont\bfseries Proof of Theorem~\ref{thm:homprofile}}]
		
		\medskip\noindent\textbf{Step 1 (Data with finite first moment).} Suppose $|x|f\in L^1(\R)$. By Lemma~\ref{lem:decomposition_1d}, $$f=M_c\delta_0+\partial_xF\quad \text{with $\|F\|_1\le\||x|f\|_1$},$$ so $u_c(nh)-M_cK_{n,h}=(\partial_xK_{n,h})*F$.  Applying Young's inequality and the improved derivative bound \eqref{estder} of Theorem~\ref{bounds}(iv) gives, for \emph{every} $1\le p\le\infty$,
		$$
		\|u_c(nh)-M_cK_{n,h}\|_p \le \|\partial_x K_{n,h}\|_p\|F\|_1 \le C_p\||x|f\|_1 h^{-\frac23+\frac1{3p}}n^{-\sigma_*(p)-1/6},
		$$
		which is \eqref{normaest}. Multiplying by $W_{n,h,p}^*=h^{\frac13(1-\frac1p)}n^{\sigma_*(p)}(\ell_*(n,p))^{-1}$ cancels $n^{\sigma_*(p)}$ identically for all $1\le p\le\infty$ (including $p=\infty$) and yields \eqref{eq:momentweighted}. 
		
		\medskip\noindent\textbf{Step 2 (General $f\in L^1(\R)$).} Given $f\in L^1(\R)$, choose $\phi_m\in C_c^\infty(\R)$ with $\phi_m\to f$ in $L^1(\R)$, fix $\psi\in C_c^\infty(\R)$ with $\displaystyle\int_{\R}\psi=1$, and set $$\eta_m=\phi_m+(M_c-\int_{\R}\phi_m)\psi\in C_c^\infty(\R).$$ Then $\displaystyle\int_{\R}\eta_m=M_c$, $|x|\eta_m\in L^1(\R)$, and $\|f-\eta_m\|_1\le(1+\|\psi\|_1)\|f-\phi_m\|_1\to 0$.  Using $W_{n,h,p}^*\|K_{n,h}\|_p\le C_p$ from Theorem~\ref{bounds}(ii), we have
		$$
		W_{n,h,p}^*\|u_c(nh)-M_cK_{n,h}\|_p
		\le C_p\|f-\eta_m\|_1 + W_{n,h,p}^*\|K_{n,h}*\eta_m-M_cK_{n,h}\|_p.
		$$
		{\color{blue} Here $u_c(nh)-M_cK_{n,h}=K_{n,h}*(f-\eta_m)+\big(K_{n,h}*\eta_m-M_cK_{n,h}\big)$, and by Young's inequality,
			$$
			W_{n,h,p}^*\|K_{n,h}*(f-\eta_m)\|_p\le W_{n,h,p}^*\|K_{n,h}\|_p\,\|f-\eta_m\|_1\le C_p\|f-\eta_m\|_1 ,
			$$
			since, by \eqref{estK}, $W_{n,h,p}^*\|K_{n,h}\|_p\le h^{b_p}n^{\sigma_*(p)}\ell_*^{-1}\cdot C_ph^{-b_p}n^{-\sigma_*(p)}\ell_*=C_p$.}
		By Step 1, for each fixed $m$, the second term is bounded by $C_p\||x|\eta_m\|_1 h^{-1/3}n^{-1/6}\to 0$ as $n\to\infty$. Thus $$\limsup_{n\to\infty}W_{n,h,p}^*\|u_c(nh)-M_cK_{n,h}\|_p\le C_p\|f-\eta_m\|_1.$$ Letting $m\to\infty$ proves \eqref{eq:homprofile}. 
	\end{proof}

	\begin{proof}[{\color{blue}\normalfont\bfseries Proof of Theorem~\ref{thm:forcedprofile}}]
		Fix $1\le p\le\infty$ and set $a=\sigma_*(p)\in[-1/4,1/3]$, $b=\frac13(1-\frac1p)$, and $W_n^*=W_{n,h,p}^*=h^b n^a(\ell_*(n,p))^{-1}$.  First, note the uniform comparability property of $W_n^*$:
		\begin{itemize}
			\item For fixed $j\ge 1$ and $m=n-j+1$, as $n\to\infty$ we have $n/m\to 1$ and $\log(2+n)/\log(2+m)\to 1$, so $W_n^*/W_m^*\to 1$.
			\item For all $1\le j\le\lfloor n/2\rfloor$, we have $n/2\le m\le n$, so $(n/m)^a\le \max\{1,2^a\}\le 2^{1/3}$ (valid both when $a\ge 0$ and when $a\in[-1/4,0)$) and $\ell_*(m,p)/\ell_*(n,p)\le 1$. Thus $W_n^*/W_m^*\le 2$ uniformly for all $1\le j\le\lfloor n/2\rfloor$ and all $1\le p\le\infty$.
		\end{itemize}
		Decompose $u_p(nh)-MK_{n,h} = h\sum_{j=1}^n R_{n,j} - hK_{n,h}\sum_{j>n}G_j$, where $m=n-j+1$ and
		$$
		R_{n,j}:=K_{m,h}*g_j-G_jK_{n,h} = \big(K_{m,h}*g_j-G_jK_{m,h}\big) + G_j\big(K_{m,h}-K_{n,h}\big).
		$$
		
		\medskip\noindent\textbf{Step 1 (Convergence for each fixed $j$).} Fix $j\ge1$. By Theorem~\ref{thm:homprofile} applied to $g_j\in L^1(\R)$ and $W_n^*/W_m^*\to 1$, we have $W_n^*\|K_{m,h}*g_j-G_jK_{m,h}\|_p\to 0$. For the time-shift term, Proposition~\ref{estimates}(ii) and Theorem~\ref{bounds}(vi) give, for $\ell\ge 2$, $\|K_{\ell,h}-K_{\ell-1,h}\|_p = h\|\partial_x^3 K_{\ell,h}\|_p \le C_p h^{-b}\ell^{-a-1/3}$. Telescoping over $\ell\in\{m+1,\ldots,n\}$ (where $\ell\ge n/2$ for $n\ge 2j$) yields
		$$
		W_n^*\|K_{m,h}-K_{n,h}\|_p \le C_p(j-1)n^{-1/3}\big(\ell_*(n,p)\big)^{-1}\longrightarrow 0.
		$$
		{\color{blue} Indeed, $K_{m,h}-K_{n,h}=-\sum_{\ell=m+1}^n(K_{\ell,h}-K_{\ell-1,h})$ has $n-m=j-1$ terms; $h\cdot h^{-\frac43+\frac1{3p}}=h^{-b}$; and for $\ell\ge n/2$, $\ell^{-a-\frac13}\le2^{a+\frac13}n^{-a-\frac13}$ because $a+\frac13\ge\frac1{12}>0$. Therefore
			$$
			W_n^*\|K_{m,h}-K_{n,h}\|_p\le h^bn^a\big(\ell_*(n,p)\big)^{-1}\,(j-1)\,C_ph^{-b}n^{-a-\frac13}.
			$$} Hence $W_n^*\|R_{n,j}\|_p\to 0$ as $n\to\infty$ for each fixed $j$.
		
		\medskip\noindent\textbf{Step 2 (Early source indices $1\le j\le \lfloor n/2\rfloor$).} By Theorem~\ref{bounds}(ii), $W_k^*\|K_{k,h}\|_p\le C_p$ for all $k\ge 1$. Using $W_n^*/W_m^*\le 2$ for $1\le j\le\lfloor n/2\rfloor$, we obtain
		$$
		W_n^*\|R_{n,j}\|_p \le (W_n^*/W_m^*)W_m^*\|K_{m,h}\|_p\|g_j\|_1 + |G_j|W_n^*\|K_{n,h}\|_p \le 3C_p\|g_j\|_1.
		$$
		For any fixed $J\ge1$ and $n\ge 2J$, $\limsup_{n\to\infty}hW_n^*\|\sum_{j=1}^{\lfloor n/2\rfloor}R_{n,j}\|_p \le 3C_ph\sum_{j>J}\|g_j\|_1$, which tends to $0$ as $J\to\infty$. {\color{blue} Indeed, for $n\ge2J$,
			$$
			hW_n^*\Big\|\sum_{j=1}^{\lfloor n/2\rfloor}R_{n,j}\Big\|_p\le h\sum_{j=1}^{J}W_n^*\|R_{n,j}\|_p+3C_ph\sum_{j=J+1}^{\lfloor n/2\rfloor}\|g_j\|_1 .
			$$
			The first sum has $J$ terms, each of which tends to $0$ as $n\to\infty$ by Step~1, and the second one is bounded by $3C_pC_0h\sum_{j>J}j^{-\gamma}$, uniformly in $n$. This is the dominated convergence theorem for series.}
		
		\medskip\noindent\textbf{Step 3 (Late source indices $\lfloor n/2\rfloor < j \le n$ and tail $j>n$).} For $j>\lfloor n/2\rfloor$, $\|g_j\|_1\le 2^\gamma C_0 n^{-\gamma}$. {\color{blue} (because $j\ge\frac{n+1}2>\frac n2$).} With $k=n-j+1\in\{1,\ldots,n\}$, Theorem~\ref{bounds}(ii) and $\ell_*(k,p)/\ell_*(n,p)\le 1$ give
		$$
		hW_n^*\sum_{j=\lfloor n/2\rfloor+1}^n\|K_{n-j+1,h}*g_j\|_p
		\le C h n^a n^{-\gamma}\sum_{k=1}^n k^{-a}\frac{\ell_*(k,p)}{\ell_*(n,p)}
		\le C h n^a n^{-\gamma}\sum_{k=1}^n k^{-a}
		\le C h n^{1-\gamma}\longrightarrow 0,
		$$
		where we used \eqref{eq:aux_sum_a} (valid since $a\le 1/3<1$, including $a=-1/4$ at $p=1$) and $\gamma>1$. Finally, $hW_n^*\|K_{n,h}\|_p\sum_{j>\lfloor n/2\rfloor}|G_j| \le C_p h\sum_{j>n/2}j^{-\gamma}\le C h n^{1-\gamma}\to 0$.  This completes the proof.
	\end{proof}

	{\color{blue} Corollary~\ref{cor:totalmass} follows by adding \eqref{eq:homprofile} and \eqref{eq:forcedprofile_lim}, since $u(nh)=u_c(nh)+u_p(nh)$.}

	\begingroup
	\color{blue}
	\section{The Continuum Limit}\label{sec:continuum}
	
	In this section we prove Theorem~\ref{thm:continuum} and Corollary~\ref{cor:continuum}. Throughout, $t>0$ is fixed and $h=t/n$. Table~\ref{tab:disc_cont} summarizes the properties of the continuous kernel $K_t$ and of the discrete kernel $K_{n,h}$ that are compared.
	
	\begin{center}
		\makeatletter\def\@captype{table}\makeatother
		\renewcommand{\arraystretch}{1.7}
		\small
		\begin{tabular}{@{}lll@{}}
			\toprule
			& \textbf{Continuous: $K_t$} & \textbf{Discrete: $K_{n,h}$, \ $t=nh$}\\
			\midrule
			Symbol & $e^{it\xi^3}$ & $(1-ih\xi^3)^{-n}$\\
			Modulus of the symbol & $1$ & $(1+h^2\xi^6)^{-n/2}$\\
			$K\in L^p(\R)$ & $4<p\le\infty$ & $1\le p\le\infty$\\
			$\partial_xK\in L^p(\R)$ & for no $p$ & $1\le p\le\infty$\\
			Oscillatory tail, $x\to-\infty$ & $|x|^{-1/4}$, no cut-off & $|x|^{-1/4}$, cut-off at $|x|\sim t^{1/3}n^{1/3}$\\
			$L^1\to L^p$ decay and profile & $4<p\le\infty$ & $1\le p\le\infty$\\
			\bottomrule
		\end{tabular}
		\caption{{\color{blue}Continuous versus time-discrete Airy kernel.}}\label{tab:disc_cont}
	\end{center}
	
	\begin{remark}\label{rem:continuum}
		The bound \eqref{eq:cl_disp} depends only on $t=nh$. For $2\le p<8$ it improves the rate of Theorem~\ref{thm:homdecay} with $q=p'$: there $\delta=1-\frac2p<\frac34$ and $\rho_*(\delta)=\frac{2\delta}3-\frac14<\frac\delta3$.
	\end{remark}
	
	\begin{proof}[\normalfont\bfseries Proof of Theorem~\ref{thm:continuum}]
Write $K_1^{\mathrm{Ai}}:=K_t|_{t=1}$ for the continuous
Airy kernel at time one, to distinguish it from the discrete
kernel $K_1=K_{1,1}$. For part~\textnormal{(i)}, set
$D_n=K_{n,1/n}-K_1^{\mathrm{Ai}}$. By \eqref{eq:escala} and
the scaling of the continuous Airy kernel,
\begin{equation*}
K_{n,t/n}(x)-K_t(x)
=
t^{-1/3}D_n(x/t^{1/3}),
\qquad
\|K_{n,t/n}-K_t\|_p
=
t^{-\frac13(1-\frac1p)}\|D_n\|_p.
\end{equation*}
Thus it suffices to prove the two-sided estimate for $D_n$.

\medskip
\noindent\textbf{Step 1: Upper bound for $4<p\le\infty$.}
Let $T_n$ be a Gamma random variable with shape $n$ and scale
$1/n$, so that its density is $\rho_{n,1/n}$. By the
Gamma--Airy representation \eqref{eq:gammamix},
\begin{equation*}
D_n(x)
=
\mathbb E\bigl[K_{T_n}(x)-K_1^{\mathrm{Ai}}(x)\bigr].
\end{equation*}
Since $\mathbb E[T_n]=1$ and $\operatorname{Var}(T_n)=1/n$,
Chebyshev's inequality gives $\mathbb P(B_n^c)\le4/n$ for
$B_n=\{1/2\le T_n\le2\}$. We will use the negative moments
\begin{equation*}
\mathbb E[T_n^{-a}]
=
n^a\frac{\Gamma(n-a)}{\Gamma(n)},
\qquad n>a.
\end{equation*}
For $a\in\{1/4,2/3\}$ these moments are finite for every
$n\ge1$ and uniformly bounded in $n$: Stirling's formula
gives the bound for large $n$, and the remaining finitely
many values are absorbed into the constant.

For $s\in[1/2,2]$, write $z=x/(3s)^{1/3}$. Since
\begin{equation*}
\frac{\mathrm{d}}{\mathrm{d}s}(3s)^{-1/3}
=-(3s)^{-4/3}
=-\frac{(3s)^{-1/3}}{3s},
\qquad
\partial_s z=-\frac{z}{3s},
\end{equation*}
the product and chain rules give
\begin{equation*}
\partial_s K_s(x)
=
-\frac{(3s)^{-1/3}}{3s}
\bigl[\Ai(z)+z\Ai'(z)\bigr].
\end{equation*}
For $z\le0$, the oscillatory Airy bounds in
Appendix~\ref{app:airy} imply
$|\Ai(z)+z\Ai'(z)|\le C(1+|z|)^{5/4}$.
For $z\ge0$, the same bound follows from the exponential
decay of $\Ai$ and $\Ai'$ as $z\to+\infty$
\cite[(9.7.5)--(9.7.6)]{DLMF} and from continuity on
bounded intervals. The prefactor is bounded and
$|z|\asymp|x|$ uniformly for $s\in[1/2,2]$. Therefore,
\begin{equation*}
|\partial_sK_s(x)|
\le C(1+|x|)^{5/4},
\qquad s\in[1/2,2],\quad x\in\R.
\end{equation*}
On $B_n$, the segment joining $1$ and $T_n$ lies in
$[1/2,2]$. The mean value theorem and Cauchy--Schwarz give
\begin{equation*}
\mathbb E\left[
|K_{T_n}(x)-K_1^{\mathrm{Ai}}(x)|\mathbf 1_{B_n}
\right]
\le C(1+|x|)^{5/4}\mathbb E|T_n-1|
\le Cn^{-1/2}(1+|x|)^{5/4}.
\end{equation*}
On $B_n^c$, using $\|K_s\|_\infty\le Cs^{-1/3}$ and
Cauchy--Schwarz, we obtain
\begin{equation*}
\mathbb E\left[
|K_{T_n}(x)-K_1^{\mathrm{Ai}}(x)|\mathbf 1_{B_n^c}
\right]
\le
C\bigl(\mathbb E[(T_n^{-1/3}+1)^2]\bigr)^{1/2}
\mathbb P(B_n^c)^{1/2}
\le Cn^{-1/2}.
\end{equation*}
Here the second moment is uniformly bounded because
$(T_n^{-1/3}+1)^2\le2T_n^{-2/3}+2$. Combining the two
estimates gives $|D_n(x)|\le Cn^{-1/2}(1+|x|)^{5/4}$.
In particular, if $|x|\le n^{1/3}$, then
$1+|x|\le2n^{1/3}$ and $|D_n(x)|\le Cn^{-1/12}$.

On the other hand, the bound
$\sup_{z\in\R}|z|^{1/4}|\Ai(z)|<\infty$ implies
$|K_s(x)|\le C(3s)^{-1/4}|x|^{-1/4}$ for $x\ne0$.
Taking the Gamma average and using
$\mathbb E[T_n^{-1/4}]\le C$ gives
$|D_n(x)|\le C|x|^{-1/4}$ on both half-lines.
Thus, for $|x|>n^{1/3}$, we also have
$|D_n(x)|\le Cn^{-1/12}$, proving the $L^\infty$ upper
bound. For $4<p<\infty$, integrating over the central
region and both tails yields
\begin{align*}
\|D_n\|_p^p
&\le C_p\left(
2n^{1/3}n^{-p/12}
+2\int_{n^{1/3}}^\infty x^{-p/4}\,\mathrm{d}x
\right)\\
&\le C_p n^{(4-p)/12},
\end{align*}
since the tail integral is finite for $p>4$ and equals
$\frac{4}{p-4}n^{(4-p)/12}$. Taking the $p$th root gives
the upper bound for finite $p$.

\medskip
\noindent\textbf{Step 2: Lower bound for $4<p\le\infty$.}
Let $A\ge1$ and set $J_n=[-2An^{1/3},-An^{1/3}]$. By \eqref{eq:escala} with $h=1/n$,
$K_{n,1/n}(x)=n^{1/3}K_n(n^{1/3}x)$.

Since $x\in J_n$ implies $n^{1/3}x\le -n^{1/3}$,
Lemma~\ref{lem:vdC}(iii) with $N=1$ gives
\begin{align*}
|K_{n,1/n}(x)|
&=n^{1/3}|K_n(n^{1/3}x)|\\
&\le C n^{1/3-1/4-1/12}|x|^{-1/4}
\left(1+\frac{n^{1/2}|x|^{3/2}}{n}\right)^{-1}\\
&=C|x|^{-1/4}
\left(1+\frac{|x|^{3/2}}{n^{1/2}}\right)^{-1}.
\end{align*}
Since $|x|\ge An^{1/3}$ on $J_n$, the last factor is at
most $A^{-3/2}$. Here $C$ is independent of $n$ and $A$.

By the Airy expansion in Appendix~\ref{app:airy},
\begin{equation*}
K_1^{\mathrm{Ai}}(x)
=
c_{\mathrm{Ai}}|x|^{-1/4}
\left[\sin\left(\zeta(x)+\frac\pi4\right)+r(x)\right],
\qquad
c_{\mathrm{Ai}}=\frac{1}{3^{1/4}\sqrt\pi},
\qquad
\zeta(x)=\frac{2}{3\sqrt3}|x|^{3/2},
\end{equation*}
where $r(x)=O(|x|^{-3/2})$ as $x\to-\infty$.
First fix $A$ so large that $CA^{-3/2}\le c_{\mathrm{Ai}}/8$.
Then choose $n_0=n_0(A)$ so that, for every $n\ge n_0$,
$|r|\le1/4$ on $J_n$ and $L_n:=|\zeta(J_n)|\ge4\pi$.
Such a choice is possible because $\sup_{J_n}|r|\to0$
and $L_n\asymp A^{3/2}n^{1/2}$.

Define
\begin{equation*}
G_n=
\left\{x\in J_n:
\left|\sin\left(\zeta(x)+\frac\pi4\right)\right|
\ge\frac12\right\}.
\end{equation*}
For $x\in G_n$, the reverse triangle inequality gives
\begin{align*}
|D_n(x)|
&\ge |K_1^{\mathrm{Ai}}(x)|-|K_{n,1/n}(x)|\\
&\ge c_{\mathrm{Ai}}|x|^{-1/4}
\left(\frac12-\frac14-\frac18\right)
\ge c_A n^{-1/12},
\end{align*}
where $c_A=(c_{\mathrm{Ai}}/8)(2A)^{-1/4}$.

To estimate $|G_n|$, write $\zeta(J_n)=[a_n,a_n+L_n]$.
Starting at $a_n$, partition this interval into
$\lfloor L_n/\pi\rfloor$ consecutive subintervals of length
$\pi$ and a remainder of length less than $\pi$.
By periodicity, the set where $|\sin(\theta+\pi/4)|\ge1/2$
has measure $2\pi/3$ in each such subinterval, regardless
of its left endpoint. Therefore,
\begin{equation*}
|\zeta(G_n)|
\ge \frac{2\pi}{3}\left\lfloor\frac{L_n}{\pi}\right\rfloor
\ge \frac23(L_n-\pi)
\ge \frac{L_n}{2}.
\end{equation*}
The phase is monotone on $J_n$ and
$\sup_{J_n}|\zeta'|=(2A)^{1/2}n^{1/6}/\sqrt3$.
Changing variables from $\theta$ back to $x$ yields
\begin{equation*}
|G_n|
\ge\frac{|\zeta(G_n)|}{\sup_{J_n}|\zeta'|}
\ge c_A' n^{1/3}.
\end{equation*}
The pointwise lower bound on $G_n$ thus gives
$\|D_n\|_\infty\ge c_A n^{-1/12}$ and, for
$4<p<\infty$,
\begin{equation*}
\|D_n\|_p^p\ge c_A'c_A^p n^{(4-p)/12}.
\end{equation*}
Taking the $p$th root for finite $p$ and restoring the
scaling in $t$ completes the proof of \textnormal{(i)}.
The constants and $n_0$ are independent of $t$.

\medskip
\noindent\textbf{Step 3: Blow-up for $1\le p\le4$.}
With $h=t/n$, the scaling law gives
$\|K_{n,t/n}\|_p=(t/n)^{-\frac13(1-\frac1p)}\|K_n\|_p$.
For $p=4$, Theorem~\ref{thm:main_sharp}(b) yields
\begin{equation*}
\|K_{n,t/n}\|_4^4
=
\frac nt\left(\frac{\log n}{24\pi^2n}+O(n^{-1})\right)
=
\frac{\log n}{24\pi^2t}+O(t^{-1}).
\end{equation*}
For $1\le p<4$, Theorem~\ref{thm:main_sharp}(c)--(d) gives
$\|K_n\|_p\sim c_p n^{-\sigma_*(p)}$. Hence
\begin{equation*}
\|K_{n,t/n}\|_p
=
(t/n)^{-\frac13(1-\frac1p)}\|K_n\|_p
\sim
c_p t^{-\frac13(1-\frac1p)}
n^{\frac13(1-\frac1p)-\sigma_*(p)}
=
c_p t^{-\frac13(1-\frac1p)}
n^{\frac{4-p}{12p}}.
\end{equation*}
This proves \textnormal{(ii)}.

\medskip
\noindent\textbf{Step 4: Derivative estimates.}
The first-derivative estimate in
Remark~\ref{rem:stronger_derivative}, with $h=t/n$, gives
\begin{equation*}
\|\partial_xK_{n,t/n}\|_p
\le C_p(t/n)^{-\frac23+\frac1{3p}}
n^{-\frac7{12}+\frac2{3p}}
=
C_p t^{-\frac23+\frac1{3p}}
n^{\frac1{12}+\frac1{3p}}.
\end{equation*}
Finally, \eqref{eq:L2step} with $k=1$ and $h=t/n$ yields
\begin{equation*}
\|\partial_xK_{n,t/n}\|_2^2
=
\frac{n}{6\pi t}\,\mathbf B\left(\frac12,n-\frac12\right)
\sim \frac{n^{1/2}}{6\sqrt\pi\,t},
\end{equation*}
where we have used \ref{B2}:
$\mathbf B(\frac12,n-\frac12)
=\sqrt\pi\,\Gamma(n-\frac12)/\Gamma(n)
\sim\sqrt\pi\,n^{-1/2}$.
This proves \textnormal{(iii)}.
\end{proof}

	\begin{proof}[{\color{blue}\normalfont\bfseries Proof of Corollary~\ref{cor:continuum}}]
		(i) By Young's inequality, $\|K_{n,t/n}*f-K_t*f\|_p\le\|K_{n,t/n}-K_t\|_p\|f\|_1$, and \eqref{eq:cl_rate} applies.

		(ii) Let $T_n$ have density $\rho_{n,1/n}$. The Gamma
representation of the multiplier gives
\begin{equation*}
(1-it\xi^3/n)^{-n}
=
\mathbb E\left[e^{it\xi^3T_n}\right].
\end{equation*}

Since $\mathbb E[T_n-1]=0$ and $\mathbb E[(T_n-1)^2]=1/n$, writing
$(1-it\xi^3/n)^{-n}-e^{it\xi^3}
=e^{it\xi^3}\,\mathbb E\big[e^{it\xi^3(T_n-1)}-1-it\xi^3(T_n-1)\big]$
and applying $|e^{iy}-1-iy|\le y^2/2$ yield
\begin{equation}\label{eq:cl_symbol}
\big|(1-it\xi^3/n)^{-n}-e^{it\xi^3}\big|
\le \frac{t^2|\xi|^6}{2n}.
\end{equation}
Plancherel's theorem now gives
\begin{equation*}
\|K_{n,t/n}*f-U(t)f\|_2
\le \frac{t^2}{2n}\|\partial_x^6 f\|_2.
\end{equation*}

		(iii) The operator $T_{n,h}f:=K_{n,h}*f$ satisfies $\|T_{n,h}f\|_\infty\le\|K_{n,h}\|_\infty\|f\|_1\le C_0(nh)^{-1/3}\|f\|_1$ by Theorem~\ref{bounds}(i), and $\|T_{n,h}f\|_2\le\|f\|_2$ because $|(1-ih\xi^3)^{-n}|\le1$. By the Riesz--Thorin interpolation theorem \cite[{\color{blue}Theorem~2.1}]{LinaresPonce2015} with $\frac1p=\frac{1-\vartheta}2$, that is, $\vartheta=1-\frac2p$,
		$$
		\|T_{n,h}f\|_p\le\big(C_0(nh)^{-1/3}\big)^{\vartheta}\,\|f\|_{p'}\le\max\{1,C_0\}\,(nh)^{-\frac13(1-\frac2p)}\|f\|_{p'} .
		$$
		Finally, let $f\in L^2(\R)\cap L^{p'}(\R)$ and $h=t/n$. By \eqref{eq:cl_symbol} the symbols converge pointwise and are bounded by $1$, so $K_{n,t/n}*f\to U(t)f$ in $L^2(\R)$ by dominated convergence, and almost everywhere along a subsequence. Fatou's lemma and \eqref{eq:cl_disp} give $\|U(t)f\|_p\le\liminf_{n}\|K_{n,t/n}*f\|_p\le C\,t^{-\frac13(1-\frac2p)}\|f\|_{p'}$ (for $p=\infty$, directly from the almost everywhere convergence).
	\end{proof}
	\endgroup

	\begingroup
	\color{blue}
	
    \section{Concluding remarks}\label{sec:conclusions}

\noindent\textbf{The time-discrete Airy kernel.}
The Gamma--Airy representation in Lemma~\ref{lem:mix}
expresses $K_{n,h}$ as an average of continuous Airy kernels
over a mixing time with mean $nh$ and standard deviation
$\sqrt n\,h$. This representation is the starting point for
the sharp kernel bounds and the analysis of the continuum limit.

Theorem~\ref{thm:main_sharp} determines the leading constants
in the large-$n$ asymptotics of the kernel norms. In particular,
\begin{equation*}
\|K_{n,h}\|_p
\simeq
h^{-\frac13(1-\frac1p)}
n^{-\sigma_*(p)}\ell_*(n,p),
\qquad 1\le p\le\infty.
\end{equation*}
For $p>4$, the leading contribution comes from the Airy core
$|x|\lesssim(nh)^{1/3}$. For $p<4$, it comes from the
oscillatory tail on the negative half-line, at the larger scale
$|x|\asymp h^{1/3}n^{2/3}$. At $p=4$, integration between these
two scales produces the logarithmic correction. For $h=1$,
the factor $e^{-|x|^3/(54n^2)}$ in
Proposition~\ref{prop:sp_uniform} describes the damping of the
leading oscillatory term in the range of that expansion; it is
not a global exponential bound for the kernel.

At the $L^1$ endpoint,
\begin{equation*}
\big\|(I+h\partial_x^3)^{-n}\big\|_{L^1\to L^1}
=
\|K_{n,h}\|_1
=
c_1n^{1/4}+O(1),
\end{equation*}
with a remainder independent of $h$. In contrast, the
resolvent powers are contractions on $L^2(\R)$. Young's
inequality bounds the $L^\infty$ operator norm by
$\|K_{n,h}\|_1$, and interpolation gives
\begin{equation*}
\big\|(I+h\partial_x^3)^{-n}\big\|_{L^p\to L^p}
\le Cn^{\frac14|1-\frac2p|},
\qquad 1\le p\le\infty.
\end{equation*}
This exponent agrees with that obtained by Brenner and
Thom\'ee \cite[Theorem~4.2]{BrennerThomee1970} for periodic
characteristic functions with $r=3$ and $s=6$, where $r$
is the order of the leading nonlinear term in the phase
and $s$ is the order of the leading damping term.
For the continuous spatial multiplier considered here,
interpolation gives an upper bound, not a matching lower
bound for intermediate $p$.

The kernel bounds also yield $L^q$--$L^p$ estimates for
the homogeneous and forced evolutions. For fixed $h>0$,
initial data $f\in L^1(\R)$, and a source satisfying
$\|g_j\|_1\le Cj^{-\gamma}$ with $\gamma>1$, the leading
profile is $(M_c+M)K_{n,h}$ in the normalized $L^p$ norms
for every $1\le p\le\infty$
(Theorems~\ref{thm:homprofile} and~\ref{thm:forcedprofile}
and Corollary~\ref{cor:totalmass}). The condition $\gamma>1$
ensures absolute convergence of the total source mass.

\medskip
\noindent\textbf{The limit at fixed physical time.}
Fix $t>0$ and let $h=t/n$. By Theorem~\ref{thm:continuum},
\begin{equation*}
\|K_{n,t/n}-K_t\|_p
\simeq
t^{-\frac13(1-\frac1p)}n^{-\frac{p-4}{12p}},
\qquad 4<p<\infty.
\end{equation*}
At $p=\infty$, the corresponding rate is
$\|K_{n,t/n}-K_t\|_\infty\simeq t^{-1/3}n^{-1/12}$.
The $L^2$ contraction and the dispersive bound
\eqref{eq:cl_disp} give the corresponding bounds for the
continuous Airy group in the limit. The pointwise estimates
\begin{equation*}
|K_{n,h}(x)|\le C(nh)^{-1/3},
\qquad
|K_{n,h}(x)|\le C(nh)^{-1/4}|x|^{-1/4}\quad(x\ne0)
\end{equation*}
are also uniform at fixed $nh$. They follow from
\eqref{eq:gammamix} and the Gamma moments of orders
$-1/3$ and $-1/4$, respectively.

Corollary~\ref{cor:continuum} gives convergence of the
homogeneous evolution in $L^p$ for $f\in L^1(\R)$ and
$4<p\le\infty$. For $f\in H^6(\R)$, it gives an $L^2$
error bounded by $\frac{th}{2}\|\partial_x^6f\|_2$,
which is $O(h)$ at fixed physical time $t=nh$.

By contrast, membership of $K_{n,h}$ in $L^p(\R)$ for
$p\le4$, and of $\partial_xK_{n,h}$ in $L^p(\R)$ for
$1\le p\le\infty$, is gained through time discretization
and is not shared by the corresponding continuous kernels.
At fixed $t$, the norms $\|K_{n,t/n}\|_p$ for $p\le4$ and
$\|\partial_xK_{n,t/n}\|_2$ diverge as $n\to\infty$
(Theorem~\ref{thm:continuum}(ii)--(iii)). The homogeneous
space--time bounds below express a different form of
uniformity: they are transferred from the continuous group
to the discrete evolution on the entire positive time axis.

\medskip
\noindent\textbf{Other dispersive generators.}
Let $\omega:\R\to\R$ be continuous, and let $A$ be the
Fourier multiplier on $L^2(\R)$ with symbol $i\omega(\xi)$
and domain $\{f\in L^2(\R):\omega\widehat f\in L^2(\R)\}$.
The unitary group $e^{tA}$ has symbol $e^{it\omega(\xi)}$.
For the Airy group, $\omega(\xi)=\xi^3$. The Gamma identity
for the multiplier gives
\begin{equation}\label{eq:concl_mix}
(I-hA)^{-n}f
=
\int_0^\infty\rho_{n,h}(t)e^{tA}f\,\mathrm{d}t,
\qquad f\in L^2(\R),
\end{equation}
where the integral is taken in $L^2(\R)$. This is the
classical representation of powers of a semigroup resolvent
\cite{Pazy1983,BrennerThomee1979}. The following consequences
do not require a specific dispersion relation.

\begin{enumerate}[label=\textnormal{(\alph*)}]
    \item \emph{Transfer of decay.}
    Suppose that for some $1\le p,q\le\infty$ and
    $\alpha\ge0$,
    \begin{equation*}
    \|e^{tA}f\|_p\le C_0t^{-\alpha}\|f\|_q,
    \qquad t>0,\quad f\in L^2(\R)\cap L^q(\R).
    \end{equation*}
    Testing \eqref{eq:concl_mix} against functions in
    $L^2(\R)\cap L^{p'}(\R)$ and using H\"older's inequality
    yields, for $h>0$ and integers $n>\alpha$,
    \begin{equation*}
    \|(I-hA)^{-n}f\|_p
    \le C_0 h^{-\alpha}
    \frac{\Gamma(n-\alpha)}{\Gamma(n)}\|f\|_q
    \le C_0C_\alpha(nh)^{-\alpha}\|f\|_q.
    \end{equation*}
    The $L^p$ norm is obtained by taking the supremum over
    these test functions with $L^{p'}$ norm at most one,
    including $p=\infty$, for which one tests against
    $L^1\cap L^2$. The condition $n>\alpha$ ensures that
    the negative Gamma moment is finite. For fixed
    $\alpha$, Stirling's formula bounds
    $n^\alpha\Gamma(n-\alpha)/\Gamma(n)$ for large $n$,
    and the finitely many remaining admissible integers
    are absorbed into $C_\alpha$. Taking $q=1$,
    $p=\infty$, and $\alpha=1/3$ recovers the Airy
    dispersive bound associated with \eqref{eq:sharpLinf}.

    \item \emph{Consistency.}
    The mixing time has mean $nh$ and variance $nh^2$.
    The centered characteristic-function argument of
    \eqref{eq:cl_symbol} therefore gives
    \begin{equation*}
    \big|(1-ih\omega(\xi))^{-n}-e^{inh\omega(\xi)}\big|
    \le \frac{nh^2}{2}|\omega(\xi)|^2.
    \end{equation*}
    By Plancherel's theorem, for $f\in D(A^2)$,
    \begin{equation*}
    \|(I-hA)^{-n}f-e^{nhA}f\|_2
    \le\frac{nh^2}{2}\|A^2f\|_2.
    \end{equation*}
    At fixed physical time $t=nh$, the right-hand side is
    $\frac{th}{2}\|A^2f\|_2$, giving the $O(h)$ estimate
    in Corollary~\ref{cor:continuum}(ii) for the Airy group.
    The analogous $O(nh^2)$ bound for generators of bounded
    $C_0$-semigroups on Banach spaces is classical
    \cite{HershKato1979,BrennerThomee1979}.

    \item \emph{Transfer of homogeneous space--time estimates.}
    Write $v(t)=e^{tA}f$ and $v_n=(I-hA)^{-n}f$.
    The strong continuity of the group on $L^2$ allows
    $v(t,x)$ to be chosen jointly measurable. For each $n$,
    the pointwise Gamma average is finite for almost every
    $x$ and represents the $L^2$ integral in
    \eqref{eq:concl_mix}. This follows from Fubini's theorem
    on bounded spatial intervals and
    $\|e^{tA}f\|_2=\|f\|_2$. Since the time grid is
    countable, these identities hold simultaneously for
    all $n$ outside a single null set.

    Each $\rho_{n,h}$ is a probability density, and
    $h\sum_{n\ge1}\rho_{n,h}(t)=1$ for $t>0$.
    Jensen's inequality at fixed $x$, followed by Tonelli's
    theorem, gives
    \begin{equation*}
    h\sum_{n\ge1}|v_n(x)|^q
    \le\int_0^\infty |v(t,x)|^q\,\mathrm{d}t,
    \qquad 1\le q<\infty.
    \end{equation*}
    For $q=\infty$, the probability-average formula gives
    \begin{equation*}
    \sup_{n\ge1}|v_n(x)|
    \le\operatorname*{ess\,sup}_{t>0}|v(t,x)|.
    \end{equation*}
    Taking a spatial norm after these bounds controls mixed
    norms of the form $L_x^pL_t^q$. For $L_t^qL_x^p$, one
    first uses Minkowski's inequality to bound $\|v_n\|_p$
    by the Gamma average of $\|v(t)\|_p$. For $q<\infty$,
    one then applies Jensen's inequality and sums over $n$
    with weight $h$. For $q=\infty$, each average is bounded
    by $\operatorname*{ess\,sup}_{t>0}\|v(t)\|_p$, and one
    takes the supremum over $n$.

    A spatial Fourier multiplier may be commuted with both
    propagators, first on regular data. For instance, the
    Airy smoothing estimate in $L_x^\infty L_t^2$ transfers
    by applying the pointwise inequality with $q=2$ to
    $\partial_x e^{tA}f$ and then taking the essential
    supremum over $x$. The resulting estimate extends to
    $L^2$ data by density. In this way, the global
    homogeneous Strichartz, smoothing, and maximal-function
    estimates transfer with the same constants and without
    a frequency cutoff.
\end{enumerate}

The Gamma representation transfers bounds for the continuous
evolution, but it does not by itself determine the sharp
$L^p$ asymptotics of the discrete kernel. In the Airy case,
these asymptotics use the oscillatory expansion of the
continuous kernel and the linearization of its phase at the
mean mixing time $nh$. If $\vartheta$ is the slope of the
linearized phase, the corresponding centered Gamma
characteristic function has modulus
$(1+h^2\vartheta^2)^{-n/2}$. For $h=1$ and $x<0$, the
oscillatory Airy phase
$\Phi(s,x)=2|x|^{3/2}/(3\sqrt{3s})$ has slope
\begin{equation*}
\vartheta=\partial_s\Phi(n,x)
=-\frac{|x|^{3/2}}{3\sqrt3\,n^{3/2}}.
\end{equation*}
The Gaussian approximation to the characteristic function
therefore gives
\begin{equation*}
e^{-n\vartheta^2/2}=e^{-|x|^3/(54n^2)},
\end{equation*}
the damping factor in the leading term of
Proposition~\ref{prop:sp_uniform}. For other dispersive
symbols, the relevant phase and spatial scales must be
determined separately.

	\endgroup
	
	\appendix
	\section{The Continuous Airy Kernel}\label{app:airy}
	
	The solution operator of \eqref{airy} is $U(t)f=K_t*f$, where $K_t(x)=\frac1{(3t)^{1/3}}\Ai\big(\frac{x}{(3t)^{1/3}}\big)$ ($t>0$). {\color{blue}With $\zeta=\frac23z^{3/2}$, the Airy function satisfies, as $z\to+\infty$,
		$$
		\Ai(z)=\frac{e^{-\zeta}}{2\sqrt\pi\,z^{1/4}}\big(1+O(\zeta^{-1})\big),\qquad
		\Ai(-z)=\frac{1}{\sqrt\pi\,z^{1/4}}\Big(\sin\Big(\zeta+\frac\pi4\Big)+O(\zeta^{-1})\Big);
		$$
		see \cite[(9.7.5), (9.7.9)]{DLMF}, where the second expansion is written with $\cos(\zeta-\frac\pi4)=\sin(\zeta+\frac\pi4)$. In particular $\sup_{z\in\R}|z|^{1/4}|\Ai(z)|<\infty$.} Thus $K_t\in L^p(\R)$ if and only if $4<p\le\infty$, with $\|K_t\|_p = 3^{-\frac13(1-\frac1p)}\|\Ai\|_p\,t^{-\frac13(1-\frac1p)}$.

	\subsection*{Airy functions, series representations,
		and oscillatory symbols}
	
	The Airy functions $\Ai$ and $\operatorname{Bi}$
	are the entire solutions of
	$$
	y''(z)=zy(z)
	$$
	determined by the initial conditions
	$$
	\Ai(0)=\frac{1}{3^{2/3}\Gamma(2/3)},
	\qquad
	\Ai'(0)=-\frac{1}{3^{1/3}\Gamma(1/3)},
	$$
	$$
	\operatorname{Bi}(0)
	=\frac{1}{3^{1/6}\Gamma(2/3)},
	\qquad
	\operatorname{Bi}'(0)
	=\frac{3^{1/6}}{\Gamma(1/3)}.
	$$
	Thus $\operatorname{Bi}$ is the standard Airy
	function of the second kind, linearly independent
	of $\Ai$.
	
	\paragraph{Convergent power series.}
	Define
	$$
	F(z)=
	\sum_{m=0}^\infty
	\frac{z^{3m}}{9^m m!(2/3)_m},
	\qquad
	G(z)=
	\sum_{m=0}^\infty
	\frac{z^{3m+1}}{9^m m!(4/3)_m},
	$$
	where $(a)_m=\Gamma(a+m)/\Gamma(a)$ and
	$(a)_0=1$.
	Both series converge for every $z\in\mathbb C$.
	The Airy functions are represented by
	$$
	\Ai(z)
	=
	\frac{F(z)}{3^{2/3}\Gamma(2/3)}
	-
	\frac{G(z)}{3^{1/3}\Gamma(1/3)},
	$$
	$$
	\operatorname{Bi}(z)
	=
	\frac{F(z)}{3^{1/6}\Gamma(2/3)}
	+
	\frac{3^{1/6}G(z)}{\Gamma(1/3)}.
	$$
	Termwise differentiation gives
	$$
	\Ai'(z)
	=
	\frac{1}{3^{2/3}\Gamma(2/3)}
	\sum_{m=1}^\infty
	\frac{3m\,z^{3m-1}}{9^m m!(2/3)_m}
	-
	\frac{1}{3^{1/3}\Gamma(1/3)}
	\sum_{m=0}^\infty
	\frac{(3m+1)z^{3m}}{9^m m!(4/3)_m}.
	$$
	The termwise differentiation is justified by
	locally uniform convergence of the power series.
	These formulas also follow directly by substituting
	a power series into the Airy equation, which gives
	the coefficient recurrence
	$$
	a_2=0,
	\qquad
	a_{r+3}=\frac{a_r}{(r+3)(r+2)},
	\qquad r\ge0.
	$$
	
	\paragraph{Oscillatory asymptotic expansions.}
	For $z>0$, put
	$$
	\zeta=\frac23z^{3/2},
	\qquad
	\theta=\zeta+\frac\pi4.
	$$
	Define the coefficients
	$$
	u_0=v_0=1,
	\qquad
	u_{m+1}
	=
	\frac{(6m+1)(6m+5)}{72(m+1)}u_m,
	$$
	$$
	v_m=\frac{6m+1}{1-6m}u_m,
	\qquad m\ge0.
	$$
	For an integer $M\ge1$, write
	$$
	U_{\mathrm e,M}(\zeta)
	=
	\sum_{m=0}^{M-1}
	(-1)^m u_{2m}\zeta^{-2m},
	\qquad
	U_{\mathrm o,M}(\zeta)
	=
	\sum_{m=0}^{M-1}
	(-1)^m u_{2m+1}\zeta^{-2m-1},
	$$
	$$
	V_{\mathrm e,M}(\zeta)
	=
	\sum_{m=0}^{M-1}
	(-1)^m v_{2m}\zeta^{-2m},
	\qquad
	V_{\mathrm o,M}(\zeta)
	=
	\sum_{m=0}^{M-1}
	(-1)^m v_{2m+1}\zeta^{-2m-1}.
	$$
	Then, as $z\to+\infty$,
	$$
	\Ai(-z)
	=
	\frac{z^{-1/4}}{\sqrt\pi}
	\left[
	\sin\theta\,U_{\mathrm e,M}(\zeta)
	-
	\cos\theta\,U_{\mathrm o,M}(\zeta)
	+
	O(\zeta^{-2M})
	\right],
	$$
	$$
	\Ai'(-z)
	=
	-\frac{z^{1/4}}{\sqrt\pi}
	\left[
	\cos\theta\,V_{\mathrm e,M}(\zeta)
	+
	\sin\theta\,V_{\mathrm o,M}(\zeta)
	+
	O(\zeta^{-2M})
	\right].
	$$
	These are asymptotic expansions, not assertions
	of convergence of the corresponding infinite
	series. In particular,
	$$
	u_1=\frac5{72},
	\qquad
	v_1=-\frac7{72}.
	$$
	The first terms yield
	$$
	\Ai(-z)
	=
	\frac{z^{-1/4}}{\sqrt\pi}
	\left[
	\sin\left(\frac23z^{3/2}+\frac\pi4\right)
	+O(z^{-3/2})
	\right],
	$$
	$$
	\Ai'(-z)
	=
	-\frac{z^{1/4}}{\sqrt\pi}
	\left[
	\cos\left(\frac23z^{3/2}+\frac\pi4\right)
	+O(z^{-3/2})
	\right].
	$$
	
	\paragraph{Exact oscillatory symbols.}
	To obtain exact decompositions rather than
	truncated asymptotic formulas, define, for $z\ge1$,
	$$
	b_{0,+}(z)
	=
	\frac12z^{1/4}e^{-i\zeta}
	\left[\Ai(-z)-i\operatorname{Bi}(-z)\right],
	$$
	$$
	b_{1,+}(z)
	=
	\frac12z^{-1/4}e^{-i\zeta}
	\left[\Ai'(-z)-i\operatorname{Bi}'(-z)\right],
	$$
	and set $b_{k,-}(z)=\overline{b_{k,+}(z)}$.
	These definitions give
	$$
	\Ai(-z)
	=
	z^{-1/4}\sum_{\pm}
	e^{\pm i\zeta}b_{0,\pm}(z),
	\qquad
	\Ai'(-z)
	=
	z^{1/4}\sum_{\pm}
	e^{\pm i\zeta}b_{1,\pm}(z).
	$$
	
\paragraph{Derivative bounds for the oscillatory symbols.}
Let $H_\nu^{(1)}$ denote the Hankel function of the first kind
of order $\nu$ \cite[\S10.2]{DLMF}.
For $z>0$, let $\zeta=\frac23 z^{3/2}$. The Airy--Bessel
connection formulas \cite[\S9.6]{DLMF} give
\begin{align*}
\Ai(-z)-i\operatorname{Bi}(-z)
&=e^{i\pi/6}\sqrt{\frac z3}\,
  H_{1/3}^{(1)}(\zeta),\\
\Ai'(-z)-i\operatorname{Bi}'(-z)
&=e^{-i\pi/6}\frac{z}{\sqrt3}\,
  H_{2/3}^{(1)}(\zeta).
\end{align*}
The second identity follows by differentiating the first with
respect to $z$. Indeed, $z^{1/2}=(3\zeta/2)^{1/3}$ and
$\zeta'(z)=z^{1/2}$, so the identity
$(w^\nu H_\nu^{(1)}(w))'=w^\nu H_{\nu-1}^{(1)}(w)$
produces $H_{-2/3}^{(1)}(\zeta)$. Using
$H_{-2/3}^{(1)}=e^{2\pi i/3}H_{2/3}^{(1)}$ and the minus sign
from differentiating the argument $-z$, the phase factor becomes
$-e^{i\pi/6}e^{2\pi i/3}=e^{-i\pi/6}$.

Let $Q_\nu(w)=w^{1/2}e^{-iw}H_\nu^{(1)}(w)$, where
$w^{1/2}$ is the principal square root. For $z\ge1$, the
definitions of the symbols and the preceding identities give
\begin{equation*}
b_{0,+}(z)=\frac{e^{i\pi/6}}{2\sqrt2}\,Q_{1/3}(\zeta),
\qquad
b_{1,+}(z)=\frac{e^{-i\pi/6}}{2\sqrt2}\,Q_{2/3}(\zeta),
\end{equation*}
with $b_{k,-}(z)=\overline{b_{k,+}(z)}$.

The large-argument expansion of $H_\nu^{(1)}$
\cite[\S10.17]{DLMF} gives
\begin{equation*}
Q_\nu(w)=q_\nu+R_\nu(w),
\qquad
q_\nu=\left(\frac2\pi\right)^{1/2}
e^{-i(\pi\nu/2+\pi/4)},
\qquad
|R_\nu(w)|\le C_\nu |w|^{-1},
\end{equation*}
uniformly for large $|w|$ in a fixed closed sector about
the positive real axis. Fix $\delta\in(0,1)$ sufficiently
small so that, for real $w>0$, the disk $|u-w|\le\delta w$
lies in the interior of this sector. On the disk,
$|u|\ge(1-\delta)w$. Hence, for sufficiently large $w$,
the remainder $R_\nu$ is holomorphic on a neighborhood
of the disk and satisfies $|R_\nu(u)|\le C'_\nu w^{-1}$
there. Cauchy's derivative estimates therefore yield
\begin{equation*}
|R_\nu^{(j)}(w)|\le C_{j,\nu}w^{-1-j},
\qquad j\ge0.
\end{equation*}

Substituting $w=\zeta(z)$ gives
$b_{k,\pm}(z)=c_{k,\pm}+r_{k,\pm}(z)$, where
\begin{equation*}
c_{0,\pm}=\frac{e^{\mp i\pi/4}}{2\sqrt\pi},
\qquad
c_{1,\pm}=\frac{e^{\mp3i\pi/4}}{2\sqrt\pi}.
\end{equation*}
To estimate the derivatives of the remainders, note that
$\zeta^{(\ell)}(z)=O(z^{3/2-\ell})$ for $\ell\ge1$.
For $j\ge1$, each term in the $j$th derivative of
$R_\nu(\zeta(z))$ is a constant multiple of
\begin{equation*}
R_\nu^{(m)}(\zeta(z))
\prod_{a=1}^m\zeta^{(\ell_a)}(z),
\qquad
1\le m\le j,\quad \ell_a\ge1,\quad
\ell_1+\cdots+\ell_m=j.
\end{equation*}
Its magnitude is
$O(z^{-3(1+m)/2}z^{3m/2-j})=O(z^{-3/2-j})$.
The case $j=0$ follows directly from $R_\nu(w)=O(w^{-1})$,
and complex conjugation gives the same bounds for the
minus symbols. Consequently, for sufficiently large $z$,
\begin{equation*}
|\partial_z^j r_{k,\pm}(z)|
\le C_{j,k}z^{-3/2-j},
\qquad j\ge0,\quad k=0,1.
\end{equation*}
In particular, the symbols are bounded for large $z$, and
their derivatives of order $j\ge1$ satisfy the desired
decay. Smoothness on the remaining compact interval gives
\begin{equation*}
|\partial_z^j b_{k,\pm}(z)|
\le C_{j,k}z^{-j},
\qquad z\ge1,\quad j\ge0,\quad k=0,1.
\end{equation*}

	\begin{lemma}[Global first-term Airy remainder]
		\label{lem:airy_first_remainder}
		There exists an absolute constant $C>0$ such that
		$$
		\left|
		\Ai(-z)
		-\pi^{-1/2}z^{-1/4}
		\cos\left(\frac23z^{3/2}-\frac\pi4\right)
		\right|
		\le Cz^{-7/4},
		\qquad z>0.
		$$
	\end{lemma}
	
	\begin{proof}
		Set $w = \frac{2}{3}z^{3/2} > 0$. By the Bessel representation of the Airy function {\color{blue}\cite[(9.6.6)]{DLMF}}, we have
		\[
		\Ai(-z) = \frac{1}{3}\sqrt{z}\Big[ J_{1/3}(w) + J_{-1/3}(w) \Big].
		\]
		Recall that $J_{\nu}(w) = \operatorname{Re} H_{\nu}^{(1)}(w)$ {\color{blue}for real $\nu$ and $w>0$ \cite[(10.4.3)]{DLMF}}. Applying Hankel's asymptotic expansion {\color{blue}\cite[(10.17.5)]{DLMF} truncated after its first term and taking real parts}, for $\nu = \pm 1/3$ and $w > 0$ we obtain
		\[
		J_{\pm 1/3}(w) = \sqrt{\frac{2}{\pi w}}\left[ \cos\left(w \mp \frac{\pi}{6} - \frac{\pi}{4}\right) + E_{\pm}(w) \right],
		\]
		where the remainder $E_{\pm}(w)$ satisfies the global bound {\color{blue}\cite[\S10.17(iii)]{DLMF}}
		\[
		|E_{\pm}(w)| \le {\color{blue}\frac{|a_1(\pm\frac13)|}{w}} = \frac{5}{72\,w}, \qquad \forall w > 0,{\color{blue}\qquad a_1(\nu)=\frac{4\nu^2-1}{8},}
		\]
		{\color{blue}since for $\nu>-\frac12$ and $w>0$ the remainder of \cite[(10.17.5)]{DLMF} after $\ell\ge\max(\nu-\frac12,1)$ terms is bounded in absolute value by the first neglected term, and here $\nu=\pm\frac13$ and $\ell=1$.} 
		
		Using the trigonometric identity $\cos\big(w - \frac{\pi}{4} - \frac{\pi}{6}\big) + \cos\big(w - \frac{\pi}{4} + \frac{\pi}{6}\big) = \sqrt{3}\cos\big(w - \frac{\pi}{4}\big)$ and noting that $\frac{1}{3}\sqrt{z}\sqrt{\frac{2}{\pi w}} = (3\pi)^{-1/2}z^{-1/4}$, we arrive at
		\[
		\left| \Ai(-z) - \pi^{-1/2}z^{-1/4}\cos\left(\frac{2}{3}z^{3/2} - \frac{\pi}{4}\right) \right|
		\le (3\pi)^{-1/2}z^{-1/4}\Big( |E_{+}(w)| + |E_{-}(w)| \Big).
		\]
		Substituting $w = \frac{2}{3}z^{3/2}$ into the remainder bound yields
		\[
		\left| \Ai(-z) - \pi^{-1/2}z^{-1/4}\cos\left(\frac{2}{3}z^{3/2} - \frac{\pi}{4}\right) \right|
		\le (3\pi)^{-1/2}z^{-1/4} \cdot \frac{5}{36\left(\frac{2}{3}z^{3/2}\right)}
		= \frac{5}{24\sqrt{3\pi}}\,z^{-7/4},
		\]
		which holds for all $z > 0$ with $C = \frac{5}{24\sqrt{3\pi}}$.
	\end{proof}
	
For more information,
	see \cite[Chapters 3 and 6]{GradshteynRyzhik}.
	
\begin{lemma}[Weighted derivatives and tails of Gamma densities]
\label{lem:gamma_weighted}
For each integer $n\ge1$, let
$$
\rho_n(t)=\frac{t^{n-1}e^{-t}}{\Gamma(n)},
\qquad t>0.
$$
For every fixed $d\in\R$ and integer $j\ge0$, there exist
$C_{d,j}>0$ and an integer $n_0(d,j)$ such that
\begin{equation}\label{eq:gamma_weighted_derivatives}
\int_0^\infty t^d|\rho_n^{(j)}(t)|\,dt
\le C_{d,j}n^{d-j/2},
\qquad n\ge n_0(d,j).
\end{equation}
Moreover, for each fixed $d\in\R$ and all sufficiently
large $n$,
\begin{align}
\int_{(0,n/2)\cup(2n,\infty)}t^d\rho_n(t)\,dt
&\le C_dn^de^{-cn},
\label{eq:gamma_fixed_tails}\\
\int_R^\infty t^d\rho_n(t)\,dt
&\le C_dn^de^{-cR},
\qquad R\ge\tfrac83 n.
\label{eq:gamma_moving_tail}
\end{align}
Here $c>0$ is an absolute constant, and $C_d$ is
independent of $n$ and $R$.
\end{lemma}

\begin{proof}
\emph{Weighted tail estimates.}
For a fixed real $s$, take $n$ sufficiently large that
$n+s>0$. A change of variables in the Gamma integral
gives, for $\theta<1$,
$$
\int_0^\infty t^s e^{\theta t}\rho_n(t)\,dt
=
\frac{\Gamma(n+s)}{\Gamma(n)}
(1-\theta)^{-n-s}.
$$
By Stirling's formula, the Gamma ratio is bounded by
$C_sn^s$. On $0<t\le n/2$, use $1\le e^{n/2-t}$.
On $t\ge R$, use $1\le e^{(t-R)/4}$. The resulting
bounds are
$$
\int_0^{n/2}t^s\rho_n(t)\,dt
\le C_sn^s e^{-(\log 2-1/2)n}
$$
and
$$
\int_R^\infty t^s\rho_n(t)\,dt
\le C_sn^s e^{-R/4+n\log(4/3)}.
$$
Taking $R=2n$ in the second bound proves
\eqref{eq:gamma_fixed_tails} with $s=d$.
For $R\ge(8/3)n$, we have $n\le3R/8$, and hence
$$
-\frac R4+n\log(4/3)
\le
-\left(\frac14-\frac38\log(4/3)\right)R.
$$
The coefficient in parentheses is positive, which
proves \eqref{eq:gamma_moving_tail}.

\medskip
\noindent\emph{Derivative estimate on $[n/2,2n]$.}
Set $\ell(t)=\log\rho_n(t)$ and $Z(t)=(t-n)/\sqrt n$.
On this interval,
$$
|\ell'(t)|
=
\left|\frac{n-1-t}{t}\right|
\le Cn^{-1/2}(1+|Z(t)|),
$$
and, for $r\ge2$,
$$
|\ell^{(r)}(t)|
=
(r-1)!(n-1)t^{-r}
\le C_rn^{1-r}
\le C_rn^{-r/2}.
$$
Repeated differentiation of $\rho_n=e^\ell$ expresses
$\rho_n^{(j)}/\rho_n$ as a sum of products of derivatives
of $\ell$. In each product the derivative orders add
up to $j$. Therefore
$$
|\rho_n^{(j)}(t)|
\le C_jn^{-j/2}(1+|Z(t)|)^j\rho_n(t).
$$

To control the last factor, let $T$ have density
$\rho_n$. For $|u|<1$,
$$
\mathbb E e^{u(T-n)}
=
\exp\left(n\sum_{r=2}^\infty\frac{u^r}{r}\right).
$$
In the coefficient of $u^{2m}$, at most $m$ factors
from the series in the exponent can occur, since
each starts at degree two. Thus
$\mathbb E|T-n|^{2m}\le C_mn^m$ for every fixed integer
$m\ge1$. Taking $2m\ge j$ gives
$\mathbb E(1+|Z(T)|)^j\le C_j$.
Since $t^d\le C_dn^d$ on $[n/2,2n]$, we conclude that
$$
\int_{n/2}^{2n}t^d|\rho_n^{(j)}(t)|\,dt
\le C_{d,j}n^{d-j/2}.
$$

\medskip
\noindent\emph{Derivative estimate on the tails.}
For $n\ge j+1$, Leibniz's formula gives
$$
\rho_n^{(j)}(t)
=
\rho_n(t)\sum_{r=0}^j
\binom jr(-1)^{j-r}(n-1)_{\underline r}\,t^{-r},
$$
where $(n-1)_{\underline r}$ is the falling factorial,
with $(n-1)_{\underline 0}=1$. Since
$|(n-1)_{\underline r}|\le n^r$, the integral over
$D_n=(0,n/2)\cup(2n,\infty)$ satisfies
\begin{align*}
\int_{D_n}t^d|\rho_n^{(j)}(t)|\,dt
&\le C_j\sum_{r=0}^j n^r
       \int_{D_n}t^{d-r}\rho_n(t)\,dt\\
&\le C_{d,j}\sum_{r=0}^j n^r n^{d-r}e^{-cn}\\
&\le C_{d,j}n^{d-j/2}.
\end{align*}
The second inequality uses \eqref{eq:gamma_fixed_tails}
with the finitely many weights $d-r$. The last one
uses boundedness of $n^{j/2}e^{-cn}$.
Choose $n_0(d,j)$ large enough that all these weighted
moments exist and all the tail estimates apply.
Combining the central and tail contributions proves
\eqref{eq:gamma_weighted_derivatives}.
\end{proof}

		{\color{blue}
        
\section*{Funding}
The second author Gallego is partially supported by the Hermes UNAL project
	no. 66433, and Minciencias Project no. 110992/contract number 112721-052-2025. The third author is supported by grant PID2022-139449NB-I00, funded by MCIN/AEI/10.13039/501100011033/FEDER, UE.

\section*{Declaration of competing interest}
The authors declare that they have no known competing financial interests or personal relationships that could have appeared to influence the work reported in this paper.

\section*{Data availability}
No data was used for the research described in the article.

\section*{Declaration of generative AI and AI-assisted technologies in the manuscript preparation process}
		The problem, the questions addressed and the overall strategy of this paper are due to the authors, as are the results of Sections~\ref{sec:kernel}--\ref{sec:profiles}. During the preparation of the paper we used a large language model ([Claude, Anthropic; Fable 5.2]) as an assistant, under our direction: to recompute and cross-check the calculations in the statements and proofs, including numerical checks by fast Fourier transform that are not used in any proof; to explore, at our request, the continuum limit $h=t/n\to0$ and to produce first versions of the estimates of Section~\ref{sec:continuum}, which we then verified step by step; and to locate related literature and edit the text. The authors verified every statement and proof and take full responsibility for the content of the paper.
	}


\begin{thebibliography}{99}
		\bibitem{AbadiasAlvarez2022} L. Abadias and E. Alvarez, Asymptotic behavior for the discrete in time heat equation, \emph{Mathematics} \textbf{10} (2022), 3128.
		\bibitem{AmorimFigueira2013} P. Amorim and M. Figueira, Convergence of a finite difference method for the KdV and modified KdV equations with $L^2$ data, \emph{Portugaliae Mathematica} \textbf{70} (2013), 23--50.
		\bibitem{Audiard2013} C. Audiard, Dispersive schemes for the critical Korteweg--de Vries equation, \emph{Mathematical Models and Methods in Applied Sciences} \textbf{23} (2013), 2603--2646.
		\bibitem{Bourgain1993} J. Bourgain, Fourier transform restriction phenomena for certain lattice subsets and applications to nonlinear evolution equations. II. The KdV-equation, \emph{Geometric and Functional Analysis} \textbf{3} (1993), 209--262.
		\bibitem{BrennerThomee1970} P. Brenner and V. Thom\'ee, Stability and convergence rates in $L_p$ for certain difference schemes, \emph{Mathematica Scandinavica} \textbf{27} (1970), 5--23.
		\bibitem{BrennerThomee1979} P. Brenner and V. Thom\'ee, On rational approximations of semigroups, \emph{SIAM Journal on Numerical Analysis} \textbf{16} (1979), 683--694.
		\bibitem{BrennerThomeeWahlbin1975} P. Brenner, V. Thom\'ee, and L. B. Wahlbin, \emph{Besov Spaces and Applications to Difference Methods for Initial Value Problems}, Lecture Notes in Mathematics \textbf{434}, Springer, Berlin, 1975.
		\bibitem{Coulombel2022} J.-F. Coulombel, The Green's function of the Lax--Wendroff and Beam--Warming schemes, \emph{Annales Math\'ematiques Blaise Pascal} \textbf{29} (2022), 247--294.
		\bibitem{CoulombelFaye2024} J.-F. Coulombel and G. Faye, Local limit theorems for complex valued sequences: old \& new, \emph{Journ\'ees \'equations aux d\'eriv\'ees partielles} (2024), Expos\'e no.~V, 15 pp.
		\bibitem{CoxMatthews2002} S. M. Cox and P. C. Matthews, Exponential time differencing for stiff systems, \emph{Journal of Computational Physics} \textbf{176} (2002), 430--455.
		\bibitem{DrazinJohnson1989} P. G. Drazin and R. S. Johnson, \emph{Solitons: An Introduction}, Cambridge University Press, Cambridge, 1989.
		\bibitem{FornbergWhitham1978} B. Fornberg and G. B. Whitham, A numerical and theoretical study of certain nonlinear wave phenomena, \emph{Philosophical Transactions of the Royal Society of London. Series A} \textbf{289} (1978), 373--404.
\bibitem{GradshteynRyzhik} I.~S.~Gradshteyn and I.~M.~Ryzhik, \emph{Table of Integrals, Series, and Products}, 7th~ed., edited by A.~Jeffrey and D.~Zwillinger, Academic Press, Elsevier, Amsterdam, 2007.
		\bibitem{HairerWanner1996} E. Hairer and G. Wanner, \emph{Solving Ordinary Differential Equations II: Stiff and Differential-Algebraic Problems}, 2nd ed., Springer, Berlin, 1996.
		\bibitem{Hedstrom1965} G. W. Hedstrom, The near-stability of the Lax--Wendroff method, \emph{Numerische Mathematik} \textbf{7} (1965), 73--77.
		\bibitem{Hedstrom1966} G. W. Hedstrom, Norms of powers of absolutely convergent Fourier series, \emph{Michigan Mathematical Journal} \textbf{13} (1966), 393--416.
		\bibitem{HershKato1979} R. Hersh and T. Kato, High-accuracy stable difference schemes for well-posed initial-value problems, \emph{SIAM Journal on Numerical Analysis} \textbf{16} (1979), 670--682.
		\bibitem{HoldenKoleyRisebro2015} H. Holden, U. Koley, and N. H. Risebro, Convergence of a fully discrete finite difference scheme for the Korteweg--de Vries equation, \emph{IMA Journal of Numerical Analysis} \textbf{35} (2015), 1047--1077.
		\bibitem{Hormander1960} L. H\"ormander, Estimates for translation invariant operators in $L^p$ spaces, \emph{Acta Mathematica} \textbf{104} (1960), 93--140.
		\bibitem{Ignat2007} L. I. Ignat, Fully discrete schemes for the Schr\"odinger equation: dispersive properties, \emph{Mathematical Models and Methods in Applied Sciences} \textbf{17} (2007), 567--591.
		\bibitem{Ignat2011} L. I. Ignat, A splitting method for the nonlinear Schr\"odinger equation, \emph{Journal of Differential Equations} \textbf{250} (2011), 3022--3046.
		\bibitem{IgnatZuazua2005} L. I. Ignat and E. Zuazua, Dispersive properties of a viscous numerical scheme for the Schr\"odinger equation, \emph{Comptes Rendus Math\'ematique. Acad\'emie des Sciences. Paris} \textbf{340} (2005), 529--534.
		\bibitem{IgnatZuazua2009} L. I. Ignat and E. Zuazua, Numerical dispersive schemes for the nonlinear Schr\"odinger equation, \emph{SIAM Journal on Numerical Analysis} \textbf{47} (2009), 1366--1390.
		\bibitem{IgnatZuazua2012} L. I. Ignat and E. Zuazua, Convergence rates for dispersive approximation schemes to nonlinear Schr\"odinger equations, \emph{Journal de Math\'ematiques Pures et Appliqu\'ees} \textbf{98} (2012), 479--517.
		\bibitem{KassamTrefethen2005} A.-K. Kassam and L. N. Trefethen, Fourth-order time-stepping for stiff PDEs, \emph{SIAM Journal on Scientific Computing} \textbf{26} (2005), 1214--1233.
		\bibitem{Kato1983} T. Kato, On the Cauchy problem for the (generalized) Korteweg--de Vries equation, in \emph{Studies in Applied Mathematics}, Advances in Mathematics Supplementary Studies, vol.~8, Academic Press, New York, 1983, pp.~93--128.
		\bibitem{KenigPonceVega1991} C. E. Kenig, G. Ponce, and L. Vega, Oscillatory integrals and regularity of dispersive equations, \emph{Indiana University Mathematics Journal} \textbf{40} (1991), 33--69.
		\bibitem{KenigPonceVega1993} C. E. Kenig, G. Ponce, and L. Vega, Well-posedness and scattering results for the generalized Korteweg--de Vries equation via the contraction principle, \emph{Communications on Pure and Applied Mathematics} \textbf{46} (1993), 527--620.
		\bibitem{KenigPonceVega1996} C. E. Kenig, G. Ponce, and L. Vega, A bilinear estimate with applications to the KdV equation, \emph{Journal of the American Mathematical Society} \textbf{9} (1996), 573--603.
		\bibitem{LinaresPonce2015} F. Linares and G. Ponce, \emph{Introduction to Nonlinear Dispersive Equations}, 2nd ed., Springer, New York, 2015.
		\bibitem{LubichOstermann1995} C. Lubich and A. Ostermann, Linearly implicit time discretization of non-linear parabolic equations, \emph{IMA Journal of Numerical Analysis} \textbf{15} (1995), 555--583.
		\bibitem{DLMF} \emph{NIST Digital Library of Mathematical Functions}, \url{https://dlmf.nist.gov/}, Release 1.2.4 of 2025-03-15. F.~W.~J. Olver, A.~B. Olde Daalhuis, D.~W. Lozier, B.~I. Schneider, R.~F. Boisvert, C.~W. Clark, B.~R. Miller, B.~V. Saunders, H.~S. Cohl, and M.~A. McClain, eds.
		\bibitem{Nixon2003} M. Nixon, The discretized generalized Korteweg--de Vries equation with fourth order nonlinearity, \emph{Journal of Computational Analysis and Applications} \textbf{5} (2003), 369--397.
		\bibitem{OstermannRoussetSchratz2021} A. Ostermann, F. Rousset, and K. Schratz, Error estimates of a Fourier integrator for the cubic Schr\"odinger equation at low regularity, \emph{Foundations of Computational Mathematics} \textbf{21} (2021), 725--765.
		\bibitem{OstermannRoussetSchratz2023} A. Ostermann, F. Rousset, and K. Schratz, Fourier integrator for periodic NLS: low regularity estimates via discrete Bourgain spaces, \emph{Journal of the European Mathematical Society} \textbf{25} (2023), 3913--3952.
		\bibitem{Pazy1983} A. Pazy, \emph{Semigroups of Linear Operators and Applications to Partial Differential Equations}, Springer, New York, 1983.
		\bibitem{RandlesSaloffCoste2015} E. Randles and L. Saloff-Coste, On the convolution powers of complex functions on $\mathbb Z$, \emph{Journal of Fourier Analysis and Applications} \textbf{21} (2015), 754--798; arXiv:1212.4700.
		\bibitem{RoussetSchratz2022} F. Rousset and K. Schratz, Convergence error estimates at low regularity for time discretizations of KdV, \emph{Pure and Applied Analysis} \textbf{4} (2022), 127--152.
		\bibitem{Stein1993} E. M. Stein, \emph{Harmonic Analysis: Real-Variable Methods, Orthogonality, and Oscillatory Integrals}, Princeton University Press, Princeton, NJ, 1993.
		\bibitem{Tao2006} T. Tao, \emph{Nonlinear Dispersive Equations: Local and Global Analysis}, American Mathematical Society, Providence, RI, 2006.
		\bibitem{Thomee2006} V. Thom\'ee, \emph{Galerkin Finite Element Methods for Parabolic Problems}, 2nd ed., Springer, Berlin, 2006.
		\bibitem{Trefethen2000} L. N. Trefethen, \emph{Spectral Methods in MATLAB}, SIAM, Philadelphia, 2000.
		\bibitem{Whitham1974} G. B. Whitham, \emph{Linear and Nonlinear Waves}, Wiley, New York, 1974.
	\end{thebibliography}
\end{document}